\documentclass[twoside,11pt]{article}

\usepackage{xspace}
\usepackage[
    a4paper,
    left=3cm,
    right=3cm,
    top=3cm,
    bottom=3cm
]{geometry}

\usepackage{booktabs}
\usepackage{tabularx}
\usepackage[T1]{fontenc}
\usepackage[utf8]{inputenc}
\usepackage[tt=false]{libertine} % Libertine como fuente principal (igual que antes)
\usepackage[scaled=0.85]{zi4}    % Fuente monoespaciada limpia y proporcionada

\usepackage{xcolor}
\definecolor{linkblue}{RGB}{15,85,160}
\definecolor{lightlinkblue}{RGB}{60,130,200}

\usepackage[
    colorlinks=true,
    bookmarksopen=true,
    linkcolor=lightlinkblue,
    citecolor=linkblue,
    urlcolor=linkblue
]{hyperref}
\usepackage{makecell}
\usepackage{bbm}
\usepackage{enumitem}
\setlist{topsep=5pt plus 2pt minus 2pt, partopsep=0pt}
\usepackage{mathrsfs}
\usepackage{amssymb}
\usepackage{amsmath}
\usepackage{upgreek}
\usepackage{mathtools}
\usepackage{multirow,multicol}
\usepackage{amsthm}
\usepackage{anyfontsize}
\usepackage{comment}
\usepackage[font=small,labelfont=bf]{caption}
\usepackage[nameinlink]{cleveref}
\theoremstyle{plain}
\newtheorem{theorem}{Theorem}[section]
\newtheorem{definition}[theorem]{Definition}
\newtheorem{proposition}[theorem]{Proposition}
\newtheorem{lemma}[theorem]{Lemma}
\newtheorem{corollary}[theorem]{Corollary}
\newtheorem{assumption}[theorem]{Assumption}

\theoremstyle{definition}
\newtheorem{example}[theorem]{Example}
\newtheorem{remark}[theorem]{Remark}

\usepackage{graphicx}
\usepackage{tikz}
\usetikzlibrary{arrows.meta,calc}
\providecolor{condGreen}{HTML}{2E8B57}
\providecolor{condBlue}{HTML}{1979A9}
\providecolor{condPink}{HTML}{BE4082}
\usepackage{quoting}
\usepackage{subcaption}
\usepackage[numbers,sort&compress]{natbib}

\usepackage{lineno}
\def\R{\mathbb R}
\def\E{\mathbb E}

\newcommand{\diff}{\mathrm{d}}
\newcommand{\dd}{\,\mathrm{d}}
\newcommand{\Rminus}{\mathbb{R}_{-}}
\newcommand{\eps}{\varepsilon}
\newcommand{\Cspace}{\mathcal{C}}
\newcommand{\Cbspace}{\mathcal{C}_{\mathrm{b}}}
\newcommand{\Conespace}{\mathcal{C}^1}

\newcommand{\U}{\mathcal{U}}

\newcommand{\Sols}{\mathcal{S}}
\newcommand{\KML}{\mathcal{K}_{M,L}}
\newcommand{\Kpast}{\mathcal{K}^{-}_{M,L}}
\newcommand{\UM}{\mathcal{U}_M}
\newcommand{\Upast}{\mathcal{U}^{-}}
\newcommand{\Filter}{\mathrm{N}}
\newcommand{\StateMap}{\mathrm{H}}
\newcommand{\Flow}{\Phi}

\newcommand{\Func}{\mathrm{F}}
\newcommand{\Hist}{\mathrm{I}}
\newcommand{\Tras}{\mathrm{S}}
\newcommand{\Tang}{\mathsf{T}}

\DeclareMathOperator*{\Lip}{Lip}
\DeclareMathOperator*{\argmin}{argmin}
\DeclareMathOperator*{\esssup}{ess\,sup}

\usepackage{pifont}

\newcommand{\id}{\operatorname{id}}

\newcommand{\Xpast}{\mathcal X_-}
\newcommand{\FFM}{\mathfrak F_{\mathrm{FM}}}

\newcommand{\defterm}[1]{\emph{\textbf{#1}}}

\usepackage{tocloft}
\title{Echo states, synchronization, and universality for continuous-time recurrent neural networks}

\author{
Antonio Álvarez-López, Juan-Pablo Ortega, and Florian Rossmannek\\[0.5em]
\scriptsize Division of Mathematical Sciences,  School of Physical and Mathematical Sciences,\\
\scriptsize Nanyang Technological University, Singapore
}

\date{\vspace{-1cm}}

\begin{document}

\maketitle

\renewcommand{\thefootnote}{\arabic{footnote}}

\begin{abstract}
In reservoir computing, the echo state property (ESP) requires the state of a discrete-time state-space system to be uniquely determined by its input history. We formulate a continuous-time counterpart as the existence of a unique bounded past solution for each bounded continuous input, and show that a uniform bound on these solutions ensures continuity of the input-to-state map in the compact-open topology (i.e., fading memory), without requiring contraction. Under dissipativity, this notion of ESP is equivalent to pullback attraction, which strengthens to uniform pullback and forward attraction on compact history spaces. For inputs generated by an observed flow on a compact smooth $n$-manifold $\mathcal M$, the input-to-state map induces a generalized synchronization (GS) map. We study its attraction and regularity, characterize via backward observability conditions when $\mathcal M$ admits a $\mathcal C^1$ embedding into $\R^{2n+1}$ by a sufficiently contracting continuous-time recurrent neural network (CTRNN), and derive quantitative state-reconstruction bounds. For flows with finitely many equilibria, each with simple spectrum, we establish a Kalman-type criterion under which fixed linear reservoirs embed $\mathcal M$ for generic observations, implying generic existence of CTRNN embeddings. Finally, we prove that CTRNNs with affine readouts, any globally Lipschitz non-affine activation, and any prescribed contraction rate uniformly approximate every fading-memory filter on compact history~spaces.
\end{abstract}

\setcounter{tocdepth}{2}
\vspace{-1.5em}
{\small
\renewcommand{\contentsname}{\large Contents}
\tableofcontents}

\section{Introduction}\label{sec:intro}

%{\color{purple}(To be written.) Motivate for the ML community, neural ODEs, why is this important for ML models, not only for the control community. Utiidad para Mamba, deltanet etc q parten de una formulacion continuous-time . Why working in continuous-time? Motivate notion of ESP, which lacks in continuous-time setting. Why caring about synchronization? Importance of universality results to give theoretical guarantees for recurrent networks}

%Sequential machine learning relies on a simple principle: a recurrent architecture compresses an input stream into a finite-dimensional latent state, transforming temporal dependencies into geometric features from which task outputs can be read out. Understanding how recurrent dynamics build these representations is difficult when all weights are trained end-to-end. Reservoir computing isolates this mechanism by fixing the dynamics, the \emph{reservoir}, and training only a static, typically affine readout \cite{Jaeger2001,MaassNatschlaegerMarkram2002}. Beyond offering fast, convex training for time-series modeling, reservoir computing provides a mathematical framework for understanding how recurrent dynamics encode memory, synchronize with input sources, and approximate temporal operators.

Sequential machine learning relies on a simple principle: a recurrent system compresses an input stream into a finite-dimensional latent state, encoding temporal dependencies as geometric features from which task outputs can be read out. Designing reliable sequence models requires knowing how this state depends on the input history, what information it retains, and which input--output operators it can approximate. Reservoir computing provides a framework for studying these questions by fixing the recurrent dynamics, called the \emph{reservoir}, and training only a static, typically affine readout \cite{Jaeger2001,MaassNatschlaegerMarkram2002}. Although our focus is analytical rather than algorithmic, we partly adopt the perspective and terminology of this framework.

Continuous-time recurrent neural networks (CTRNNs) have a long history in computational neuroscience and robotics \cite{BeerGallagher1992,Beer1995,SongYangWang2016}, and underlie echo state networks with leaky-integrator neurons \cite{Jaeger2007,Lukosevicius2012}. More recently, differential-equation-based architectures have become prominent in sequence modeling. Because their latent dynamics are specified independently of the observation grid, they handle irregularly sampled time series and continuous physical processes naturally \cite{ChenEtAl2018,RubanovaEtAl2019,KidgerEtAl2020,HasaniEtAl2021}. Continuous-time formulations also underpin the discretized state-space dynamics of modern sequence models such as S4 and Mamba \cite{GuGoelRe2021S4,GuDao2023Mamba}.

Despite these advances, the theory of echo states and their relation to fading memory has been developed primarily in discrete time \cite{GrigoryevaOrtega2018,OrtegaRossmannek2026Echoes}. % While classical recurrent and echo state networks (RNNs) were formulated in discrete time, continuous-time state-space systems of the form $\dot x(t)=f(x(t),u(t))$ have become central to modern sequential modeling. They naturally handle irregularly sampled observations and physical processes, and they underpin neural ODEs \cite{ChenEtAl2018}, liquid time-constant networks \cite{HasaniEtAl2021}, and structured state-space models such as S4 and Mamba \cite{GuGoelRe2021S4,GuDao2023Mamba}, which discretize continuous-time latent dynamics. Despite this empirical prominence, most of the foundational theory of reservoir computing has been developed in discrete time \cite{GrigoryevaOrtega2018,OrtegaRossmannek2026Echoes}.
Moving to continuous time is more than a change of clock. To define a causal input--output map from an ODE, the current state must be determined by the past input history, which amounts to selecting a unique past state trajectory for that history. In a complete ODE, however, every candidate current state generates such a trajectory. State selection therefore requires a criterion for which solutions are admissible, formalized by the \emph{echo state property} (ESP). In the well-understood contracting regime, uniqueness of the selected state, continuous dependence on the input history (the \emph{fading memory property}, FMP), and the forgetting of initial data all hold together. Outside this regime, they are distinct properties whose relations are not immediate. This motivates our first question:

\begin{enumerate}[label=(\textbf{Q\arabic*}),leftmargin=*]
\item \textbf{Echo state property.}
\emph{Which class of past state trajectories should be admitted, and when does the input history uniquely determine the current state? How does this state selection relate to fading memory, pullback attraction, and forward attraction outside the contracting regime?}
\end{enumerate}
%When the input is generated by observing an autonomous dynamical system, the reservoir provides a representation of the underlying source dynamics. A fundamental question is whether this representation preserves enough information to recover the source state, even when individual observations are not informative enough. This problem is central to delay-coordinate reconstruction, as established by Takens' theorem \cite, and to nonlinear observer theory \cite. Rather than storing a finite collection of past observations explicitly, a reservoir encodes the input history through its own dynamics. Generalized synchronization describes the resulting dependence of the reservoir state on the source state, while embedding properties determine whether this representation allows state reconstruction.
Once the input history uniquely determines the reservoir state, a natural question is what information this representation preserves. This is particularly relevant when the input is generated by observing a dynamical system whose state is not fully accessible. Classical delay-coordinate reconstruction, going back to Takens' theorem \cite{Takens1981}, shows that finitely many past observations can carry enough information to recover the observed state. Rather than storing them explicitly, a reservoir encodes this history through its own dynamics. When this encoding yields an invariant map from observed to reservoir states, the system exhibits \emph{generalized synchronization} (GS). If this GS map is an embedding, the observed state can be recovered from the synchronized reservoir state, much like Kazantzis--Kravaris--Luenberger observers in nonlinear control \cite{KazantzisKravaris1998}.

\begin{enumerate}[label=(\textbf{Q\arabic*}),leftmargin=*,resume]
\item \textbf{Synchronization.}
\emph{When does a reservoir synchronize with an observed autonomous dynamical system, and when is the resulting GS map attracting? Under what conditions is it a $\Conespace$ embedding of the underlying manifold? Can such embeddings be obtained generically?}
\end{enumerate}
Beyond reconstructing the state of an observed system, we are interested in the range of input--output operators that reservoirs can approximate. Contraction guarantees the ESP, the FMP, and attracting synchronization, yet forgetting state perturbations rapidly might seem to limit the reservoir's ability to approximate filters with long memory. This leads to our final question:

\begin{enumerate}[label=(\textbf{Q\arabic*}),leftmargin=*,resume]
\item \textbf{Universality.}
\emph{Can CTRNNs approximate arbitrary fading-memory filters uniformly on compact history spaces while satisfying any prescribed contraction rate $\mu>0$?}
\end{enumerate}

\subsection*{Our contributions}
We build a framework for continuous-time reservoirs addressing \textup{(\textbf{Q1})}--\textup{(\textbf{Q3})} across Sections~\ref{sec:preliminaries}--\ref{sec:universality}:

\begin{enumerate}[label=\textup{(\textbf{A\arabic*})},leftmargin=2.2em]
\item \emph{(Sections~\ref{sec:preliminaries} and~\ref{sec:selection-stability}).}
For shift-invariant classes of uniformly bounded continuous inputs, we formulate the bounded-past ESP as the existence of a unique bounded solution on $(-\infty,0]$ for each input history, ensuring a causal, time-invariant filter realization. We show that a uniform bound on these selected solutions implies the FMP without requiring contraction. Under radial dissipativity or uniform absorption, we prove that the bounded-past ESP is equivalent to pullback attraction, which strengthens to uniform pullback and forward attraction when the history space is compact. Explicit counterexamples separate these notions, with their logical relations summarized in Figure~\ref{fig:implications}, and we specialize the resulting criteria to linear and state-affine reservoirs, as well as CTRNNs.

%\item \emph{(Sections~\ref{sec:preliminaries} and~\ref{sec:selection-stability}).}
%We formulate the bounded-past ESP as the existence of a unique bounded solution on $(-\infty,0]$ for each input history, and show that a uniform bound on these solutions implies the FMP without contraction. Under radial dissipativity or uniform absorption, we prove that this property is equivalent to pullback attraction, and strengthens to uniform pullback and forward attraction when the history space is compact. Explicit counterexamples separate these notions, and Figure~\ref{fig:implications} summarizes their logical relations.

\item \emph{(Section~\ref{sec:sync}).}
For inputs generated by an autonomous flow on a compact $n$-manifold $\mathcal M$, dissipativity and the bounded-past ESP yield a unique GS map $\Psi$ attracting uniformly on bounded sets of initial states. We prove that $\Psi$ is $\Conespace$ whenever the reservoir contraction rate exceeds the backward expansion rate of the observed flow. In this regime, we identify via backward observability (pointwise and infinitesimal distinguishability) when $\mathcal M$ admits a $\Conespace$ embedding into $\R^{2n+1}$ by a contracting CTRNN, and derive quantitative state-reconstruction bounds under initialization and measurement errors. We characterize such observability via finite-delay embeddings and, imposing finiteness and simple spectra at equilibria (but no restriction on periodic orbits), give a Kalman reachability criterion for a fixed linear reservoir to yield embeddings on an open dense set of observations. This implies generic existence of CTRNN embeddings with observation-dependent parameters.

\item \emph{(Section~\ref{sec:universality}).}
We prove that every fading-memory filter on a compact input-history space can be uniformly approximated by a CTRNN with an affine readout, any globally Lipschitz non-affine activation, and any prescribed contraction rate $\mu>0$. The approximating CTRNN retains the bounded-past ESP and the FMP on all bounded continuous inputs.

\end{enumerate}

\subsection*{Related work}
\noindent\textbf{Selection, memory, and attraction.}
The ESP was introduced for discrete-time echo state networks in \cite{Jaeger2001}. Subsequent work established sufficient algebraic conditions \cite{BuehnerYoung2006,Jaeger2007}, showed that a spectral-radius bound alone is insufficient \cite{YildizJaegerKiebel2012}, and highlighted its dependence on the input class \cite{ManjunathJaeger2013}. Topological properties and differentiability of the resulting filters were analyzed in \cite{GrigoryevaOrtega2018,GrigoryevaOrtega2019}, while compactness arguments linking unique input-driven states to continuous dependence on input histories were developed in \cite{manjunath2020,OrtegaRossmannek2026Stochastic}. More recently, a unified discrete-time framework distinguishing echo states, state and input forgetting, and fading memory was presented in \cite{OrtegaRossmannek2026Echoes}.

In continuous time, the ESP has been studied in connection with asymptotic stability and synchronization \cite{KomatsuYaguchiNakajima2021,Hart2024,Parlitz2024} and formulated via existence and uniqueness of complete trajectories in a compact state space \cite{SugiuraEtAl2024NSP}. Closely related notions of unique, attracting bounded solutions have a longer history in the theory of convergent systems \cite{PavlovEtAl2004,PavlovEtAl2007} and nonautonomous dissipative systems \cite{Cheban2015}. In parallel, continuous-time fading memory has been extensively studied from an operator perspective \cite{BoydChua1985,Sandberg2003} and links to state-space stability have been explored in \cite{BainierChailletSepulchreFranci2026}.

Stability also plays a central role in the design of recurrent models beyond reservoir computing. In discrete time, the effect of contraction on the expressivity and trainability of RNNs was examined in \cite{MillerHardt2019}, while stability-enforcing parametrizations were developed in \cite{RevayManchester2020,RevayWangManchester2024}. Related continuous-time approaches include input-to-state stable neural ODEs with learned Lyapunov functions \cite{YangEtAl2022} and dissipative and contracting neural ODEs \cite{MartinelliEtAl2023}. For the CTRNNs we consider, sufficient contraction conditions based on matrix and logarithmic norms were derived in \cite{WongMartinEckhardt2024}.

\smallskip

\noindent\textbf{Synchronization and observer theory.}
Generalized synchronization originated in coupled dynamical systems \cite{RulkovEtAl1995,KocarevParlitz1996}, where the state of a driven system becomes a function of the driving state. Existence, attraction, and regularity of such invariant graphs for contracting forced systems were studied in \cite{Stark1997,Stark1999}. Whether the GS map retains enough information to recover the driving state is closely related to delay-coordinate reconstruction. For an $n$-manifold, Takens' theorem gives an embedding by $2n+1$ scalar delay coordinates for generic pairs of vector fields and observations \cite[Theorem~2]{Takens1981}. Driven recurrent systems replace delay coordinates with a dynamical encoding of past observations. In discrete time, differentiable synchronization and embedding theorems were established in \cite{HartHookDawes2020,ctesnGSGrigoryevaHartOrtega2021}, followed by generic embeddings in the observation map for linear reservoirs \cite{GrigoryevaHartOrtega2023} and in the network parameters for RNNs driven by observations that are themselves embeddings \cite{HaraKokubu2026}. In continuous time, differentiability and embeddings at isolated equilibria of the driving flow were studied in \cite{Hart2024}.

In parallel, state reconstruction developed within nonlinear control through Kazantzis--Kravaris--Luenberger (KKL) observer theory. KKL observers extend linear Luenberger observers \cite{Luenberger1964,Luenberger1966} to local \cite{KazantzisKravaris1998} and global or semi-global nonlinear settings \cite{KreisselmeierEngel2003,AndrieuPraly2006} by feeding measured outputs into a stable auxiliary system whose state asymptotically tracks a transformation of the observed state. Under backward distinguishability, suitable linear observer dynamics make this map injective \cite{AndrieuPraly2006}. Combined with infinitesimal distinguishability, this yields embeddings and exponential convergence of the state estimate \cite{Andrieu2014}. Subsequent work broadened the admissible linear observer dynamics \cite{BrivadisAndrieuBernardSerres2023} and introduced nonlinear contracting observers \cite{PachyEtAl2024}. The connection between GS maps and KKL observers has recently been made explicit in \cite{BizyaevaCastanosMoreno2026,SaqibPadoan2026}. In our embedding results, the order in which the observation map $\omega$ and the reservoir are selected differs across settings. Lemma~\ref{lem:diagonal-embedding} fixes $\omega$ and varies the diagonal reservoir, Theorem~\ref{thm:kalman-generic} fixes a linear reservoir and varies $\omega$, and Corollary~\ref{cor:generic-ctrnn} allows the CTRNN to depend on $\omega$.

\smallskip

\noindent\textbf{Approximation of filters and dynamical systems.}
Universal approximation results for recurrent models address two distinct problems, namely approximating trajectories of dynamical systems and approximating causal input--output operators (see \cite{JiangEtAl2023} for a survey). Approximation by CTRNNs was established on finite time intervals for autonomous \cite{FunahashiNakamura1993} and input-driven systems \cite{ChowLi2000}, and extended to infinite forward time horizons under stability assumptions on the target dynamics \cite{HansonRaginsky2020}. More general causal operators on finite time intervals can be approximated by oscillator-based architectures \cite{LanthalerRuschMishra2023,RuschRus2025}.

The approximation of fading-memory filters goes back to \cite{BoydChua1985}, which used Volterra series and stable linear systems with polynomial readouts. In continuous time, further universality results were obtained for neural networks with dynamic synapses \cite{MaassSontag2000} and separating families of fading-memory filters with nonlinear universal readouts \cite{MaassNatschlaegerMarkram2002,MaassMarkram2004}, while the relation between memory decay and approximation rates for linear filters was analyzed in \cite{LiHanELi2022}. In discrete time, following early neural approximations \cite{Matthews1992,Matthews1993}, universality with linear readouts was established for state-affine systems \cite{GrigoryevaOrtega2018SAS} and RNNs \cite{GrigoryevaOrtega2018,GononOrtega2021}, including $L^p$ approximation for stochastic inputs \cite{GononOrtega2020}. Subsequent work has studied the expressive power of structured linear recurrences combined with nonlinear static maps \cite{WangXue2023,OrvietoEtAl2024,LiFongTino2024}, approximation bounds for random reservoirs \cite{GononGrigoryevaOrtega2023,GononGrigoryevaOrtega2024,LiYang2025}, strong universality with target-independent reservoirs \cite{CuchieroEtAl2022,YasumotoTanaka2025}, and universal reservoir kernels \cite{GononGrigoryevaOrtega2026}. Universality of a fixed reservoir with polynomial readouts, even when the reservoir itself lacks fading memory, was examined in \cite{SugiuraEtAl2024NSP,SugiuraEtAl2024,SugiuraEtAl2025}.

A complementary continuous-time approach establishes universality via path signatures and linear controlled differential equations (CDEs). On finite intervals, linear readouts of the time-augmented signature approximate continuous functionals uniformly on sets of paths with a fixed initial point that are compact in the $1$-variation topology \cite[Theorem~B.6]{KidgerEtAl2020}, with extensions to stopped c\`adl\`ag rough paths uniformly over observation times \cite{CuchieroPrimaveraSvalutoFerro2025} and, on a semi-infinite past, to exponentially fading-memory signatures in an exponentially weighted rough-path topology \cite[Theorem~4.10]{AbiJaberSotnikov2025}. %(see also \cite{GrigoryevaLimOrtegaRKHS} for a unified RKHS view of Volterra series and signatures). 
For linear CDEs, the functionals approximable for given input gates are characterized in \cite[Theorems~4.1 and~4.2]{MucaCironeEtAl2024}, where random reservoirs admit linear readouts attaining any prescribed accuracy with probability tending to one as the width grows.

Despite this literature, a gap remains for CTRNNs. Existing CTRNN results target dynamical systems rather than causal fading-memory filters and do not enforce the ESP, the FMP, or global contraction. Conversely, continuous-time filter universality relies on the signature- and CDE-based frameworks above or on filter banks with nonlinear readouts, whereas RNN universality with linear readouts and ESP/FMP guarantees is known only in discrete time. Section~\ref{sec:universality} closes this gap for CTRNNs with affine readouts and any prescribed contraction rate.

\subsection*{Notation}
We write $\Rminus=(-\infty,0]$ and $[n]=\{1,\ldots,n\}$. We denote by $I_d$ the $d\times d$ identity matrix and by $\mathbf 1_d=(1,\ldots,1)^\top\in\R^d$ the all-ones vector. Unless specified otherwise, vector norms are Euclidean and matrix norms are the corresponding induced operator norms. For metric spaces $X$ and $Y$, $\Cspace(X;Y)$ denotes the space of continuous maps from $X$ to $Y$; when $Y\subseteq\R^q$, $\Cbspace(X;Y)$ denotes bounded continuous maps, and when $X$ is an interval or smooth manifold, $\mathcal C^k(X;Y)$ denotes $k$-times continuously differentiable maps. The supremum norm is $\|g\|_\infty=\sup_x\|g(x)\|$, and $\Lip(g)=\sup_{x\ne y}\|g(x)-g(y)\|/\|x-y\|$ denotes the Lipschitz constant. For symmetric matrices, $Q\succ0$ indicates that $Q$ is positive definite, and $P\preceq Q$ means that $Q-P$ is positive semidefinite; $\lambda_{\min}$ and $\lambda_{\max}$ denote the smallest and largest eigenvalues, respectively. The time-shift operator is defined by $\Tras_\tau u(s)=u(s-\tau)$.

\section{Mathematical framework}\label{sec:preliminaries}

In this section, we introduce the relevant spaces of input histories and filters, define fading memory, and formulate state selection and incremental stability for continuous-time reservoirs.

\subsection{Input histories and filters}

Fix input and output dimensions $m,p\ge1$ and an amplitude bound $M>0$. We consider the space of continuous inputs bounded by $M$,
\begin{equation}\label{eq:UM}
 \UM=\{u\in\Cspace(\R;\R^m):\|u\|_\infty\le M\},
\end{equation}
and fix a nonempty shift-invariant input class $\U\subseteq\UM$, meaning that $\Tras_\tau\U=\U$ for all $\tau\in\R$. For any $u\in\U$ and $t\in\R$, we define the \defterm{input history} up to time $t$ by
\begin{equation}\label{eq:history}
 u_t(s)=u(t+s)\qquad \text{for all } s\le0,
\end{equation}
and denote the associated space of admissible histories by
\begin{equation}\label{eq:Upast}
 \Upast=\{u|_{\Rminus}:u\in\U\}.
\end{equation}
Shift invariance ensures that $u_t\in\Upast$ for every $u\in\U$ and $t\in\R$. We equip $\Upast$ with the topology of uniform convergence on compact intervals (the compact-open topology).

An important example for our approximation results in Section~\ref{sec:universality} is the class of $L$-Lipschitz inputs (for a fixed $L>0$) considered in \cite{BoydChua1985},
\begin{equation}\label{eq:KML}
 \KML=\{u\in\UM:\|u(t)-u(s)\|\le L|t-s|
                \text{ for all }s,t\in\R\},
\end{equation}
along with the corresponding history space $\Kpast=\{u|_{\Rminus}:u\in\KML\}$.

\begin{remark}[Compact input histories]
Unlike in discrete time, where the space of uniformly bounded histories on $\mathbb Z_-$ is compact in the product topology, $\UM^-=\{u|_{\Rminus}:u\in\UM\}$ is not compact in the compact-open topology (e.g., $u_n(t)=M\sin(nt)e_1$ has no uniformly convergent subsequence on $[-1,0]$). By contrast, $\Kpast$ is compact by the Arzel\`a--Ascoli theorem, as is the subclass of $\UM^-$ defined by any fixed modulus of continuity (e.g., a uniform H\"older bound).
\end{remark}

\begin{definition}\label{def:causal-ti}
A map $\Filter:\U\to\Cspace(\R;\R^p)$ is called a \defterm{filter}. It is:
\begin{itemize}[leftmargin=2em]
\item \defterm{causal} if, for all $u,v\in\U$ and $t\in\R$, $u(s)=v(s)$ for all $s\le t$ implies $\Filter(u)(t)=\Filter(v)(t)$;
\item \defterm{time-invariant} (TI) if $\Tras_\tau\Filter(u)=\Filter(\Tras_\tau u)$ for all $u\in\U$ and $\tau\in\R$.
\end{itemize}
\end{definition}

Because a causal, TI filter is completely determined by its action at $t=0$, it can be represented by a functional on input histories.

\begin{definition}\label{def:past-to-present}
Let $\Filter:\U\to\Cspace(\R;\R^p)$ be a causal filter. Its \defterm{past-to-present functional} is
\begin{equation}\label{eq:filter-functional}
 \Func_{\Filter}:\Upast\to\R^p,\qquad
 \Func_{\Filter}(u_-)=\Filter(\widetilde u)(0),
\end{equation}
where $\widetilde u\in\U$ is any extension of $u_-$ to $\R$. By causality, this value does not depend on the choice~of~$\widetilde u$.
\end{definition}

If $\Filter$ is also TI, then $\Filter(u)(t)=\Func_{\Filter}(u_t)$ for all $u\in\U$ and $t\in\R$. Conversely, given a functional $\Func:\Upast\to\R^p$ such that $t\mapsto\Func(u_t)$ is continuous for every $u\in\U$, setting
\begin{equation}\label{eq:filter-reconstruction}
 \Filter_{\Func}(u)(t)=\Func(u_t)
\end{equation}
defines a causal, TI filter whose past-to-present functional is precisely $\Func$. Although input--output behavior in systems and control theory is usually described in terms of filters, the one-to-one correspondence in \eqref{eq:filter-functional}--\eqref{eq:filter-reconstruction} allows us to work equivalently with past-to-present functionals, which is particularly convenient for continuity and approximation.

\subsection{Fading memory}\label{sec:FMP}

Intuitively, a filter has fading memory if inputs from the distant past have a diminishing influence on the present output. On uniformly bounded input histories, this is captured by continuity in the compact-open topology.

\begin{definition}\label{def:fmp}
A causal, TI filter $\Filter:\U\to\Cspace(\R;\R^p)$ has the \defterm{fading memory property} (FMP) on $\U$ if its past-to-present functional $\Func_{\Filter}$ is continuous on $\Upast$. We denote this class of filters by~$\FFM(\U)$.
\end{definition}

Under the FMP, the correspondence in \eqref{eq:filter-functional}--\eqref{eq:filter-reconstruction} restricts to a bijection
\begin{equation}\label{eq:fmp-bijection}
 \FFM(\U) \rightleftarrows \Cspace(\Upast;\R^p), \qquad
 \Filter \longmapsto \Func_{\Filter}, \quad \Func \longmapsto \Filter_{\Func}.
\end{equation}
Indeed, $\Func_{\Filter}\in\Cspace(\Upast;\R^p)$ for every $\Filter\in\FFM(\U)$ by Definition~\ref{def:fmp}. Conversely, for any $\Func\in\Cspace(\Upast;\R^p)$ and $u\in\U$, uniform continuity of $u$ on compact intervals ensures that $t\mapsto u_t$ is continuous from $\R$ into $\Upast$; hence $t\mapsto\Func(u_t)$ is continuous and $\Filter_{\Func}\in\FFM(\U)$. By \eqref{eq:filter-functional}--\eqref{eq:filter-reconstruction}, the two assignments are mutual inverses. 

The bijection in \eqref{eq:fmp-bijection} also preserves uniform distances. We have $\{u_t:u\in\U,\ t\in\R\}=\Upast$ by shift invariance of $\U$, so for any $\Filter_1,\Filter_2\in\FFM(\U)$,
\begin{equation}\label{eq:io-distance}
 d_{\mathrm{io}}(\Filter_1,\Filter_2)
 \coloneqq\sup_{u\in\U}\sup_{t\in\R}
       \|\Filter_1(u)(t)-\Filter_2(u)(t)\|
 =\sup_{u_-\in\Upast}
       \|\Func_{\Filter_1}(u_-)-\Func_{\Filter_2}(u_-)\|.
\end{equation}
In general, these suprema may be infinite because continuity on a noncompact $\Upast$ does not~imply boundedness. When $\Upast$ is compact, however, every $\Func\in\Cspace(\Upast;\R^p)$ is bounded, so $d_{\mathrm{io}}$ is a finite metric on $\FFM(\U)$ and \eqref{eq:fmp-bijection} is an isometry onto $\Cspace(\Upast;\R^p)$ equipped with the supremum norm.

To derive quantitative estimates, it is useful to metrize the compact-open topology by weighted norms, following the classical work \cite{BoydChua1985}. A \defterm{fading weight} is a non-increasing function $w:[0,\infty)\to(0,1]$ with $\lim_{r\to\infty}w(r)=0$. It defines a norm on $\Cbspace(\Rminus;\R^m)$ by
\begin{equation}\label{eq:weighted-norm}
 \|u_-\|_w\coloneqq\sup_{r\ge0}w(r)\|u_-(-r)\|.
\end{equation}
Since $\U\subseteq\UM$ is uniformly bounded by $M$, for every $T>0$ and $u_-,v_-\in\Upast$ we have
\begin{equation*}
 w(T)\sup_{s\in[-T,0]}\|u_-(s)-v_-(s)\|
 \le \|u_--v_-\|_w
 \le \sup_{s\in[-T,0]}\|u_-(s)-v_-(s)\|+2Mw(T).
\end{equation*}
Consequently, the topology induced by $\|\cdot\|_w$ on $\Upast$ is independent of $w$ and coincides with the compact-open topology. Different weights can give different quantitative continuity estimates, as in Remark~\ref{rem:realization-fmp} and Proposition~\ref{prop:contraction}.

%When $\Upast$ is compact, this identifies $\FFM(\U)$ isometrically with $\Cspace(\Upast;\R^p)$ equipped with the supremum norm. In general, the equality in \eqref{eq:io-distance} still holds, although the supremum may be infinite.

\subsection{Reservoir realizations and echo states}\label{sec:admissibility}

While a filter specifies an input--output map, a reservoir provides a dynamic realization in which an internal state summarizes the input history and a static readout produces the output. We consider systems of the form
\begin{equation}\label{eq:general-reservoir}
\dot x(t)=f(x(t),u(t)), \qquad y(t)=h(x(t)),
\end{equation}
governed by a \defterm{reservoir equation} $\dot x=f(x,u)$ and a continuous \defterm{readout} $h$, where
\begin{equation*}
f:\R^d\times\R^m\to\R^d,
\qquad h:\R^d\to\R^p.
\end{equation*}
The vector field has no explicit time dependence beyond the input $u(t)$. Throughout, we assume that $f$ is continuous and locally Lipschitz in $x$, uniformly on bounded state--input sets: for every $R,M'>0$, there exists $L_{R,M'}<\infty$ such that
\begin{equation*}
 \|f(x,v)-f(z,v)\|\le L_{R,M'}\|x-z\|
 \qquad \text{whenever } \|x\|,\|z\|\le R\text{ and }\|v\|\le M'.
\end{equation*}
Given an interval $J\subseteq\R$ and an input $u\in\Cspace(J;\R^m)$, a \defterm{(classical) solution} or \defterm{response} on $J$ is a curve $x\in\Conespace(J;\R^d)$ satisfying the reservoir equation for all $t\in J$ (with one-sided derivatives at any included endpoints), producing the \defterm{output} $y=h\circ x\in\Cspace(J;\R^p)$. The regularity of $f$ guarantees local existence and uniqueness of solutions for the initial-value problem
\begin{equation}\label{eq:ivp}
\dot x(t)=f(x(t),u(t)), \qquad x(s)=\xi.
\end{equation}
We write $\Flow^u_{s,t}(\xi)$ for the state at time $t$ of the solution to \eqref{eq:ivp}, whenever it is defined. The reservoir equation is \defterm{forward complete} on $\U$ if $\Flow^u_{s,t}(\xi)$ exists for all $t\ge s$, and \defterm{complete} on $\U$ if it exists for all $t\in\R$, for every $u\in\U$, $s\in\R$, and $\xi\in\R^d$. For inputs in $\U\subseteq\UM$, a sufficient condition for completeness on $\R$ is the affine growth bound
\begin{equation}\label{eq:linear-growth}
\|f(x,v)\| \le a_M+b_M\|x\| \qquad \text{for all }x\in\R^d \text{ and }\|v\|\le M,
\end{equation}
for some $a_M,b_M\ge0$. Indeed, Gronwall's inequality yields $\|x(t)\|\le(\|\xi\|+a_M|t-s|)e^{b_M|t-s|}$, which rules out finite-time blow-up of \eqref{eq:ivp} in both time directions.

Completeness of \eqref{eq:ivp} guarantees a unique trajectory for each initial state $\xi\in\R^d$, but does not determine a response from the input alone. To obtain a well-defined filter, each $u_-\in\Upast$ must select a unique trajectory within a chosen class of admissible state histories $\Xpast\subset\Cspace(\Rminus;\R^d)$. For each $u_-\in\Upast$, define
\begin{equation}\label{eq:solution-set}
 \Sols_f(u_-)=\left\{x_-\in\Xpast:
 \dot x_-(t)=f\left(x_-(t),u_-(t)\right)
 \text{ for all } t\le0\right\}.
\end{equation}

\begin{definition}\label{def:esp}
The reservoir has the \defterm{echo state property} (ESP) on $\Upast$ relative to $\Xpast$ if $\vert\Sols_f(u_-)\vert=1$ for every $u_-\in\Upast$. Writing $x^{u_-}$ for the unique element of $\Sols_f(u_-)$, called the \defterm{selected past solution}, we define the \defterm{state past-to-present functional} by
\begin{equation}\label{eq:state-functional}
\StateMap_f:\Upast\to\R^d, \qquad \StateMap_f(u_-)=x^{u_-}(0).
\end{equation}
\end{definition}

\begin{lemma}[Consistency of the selected response]\label{lem:consistency}
Assume that the reservoir has the ESP on $\Upast$ relative to $\Xpast$ and that $\Xpast$ is invariant under backward time shifts:
\begin{equation}\label{eq:history-compatibility}
 \Tras_\tau \Xpast \subseteq \Xpast
 \qquad \text{for all } \tau \ge 0,
\end{equation}
where $(\Tras_\tau x_-)(r) = x_-(r-\tau)$ for $r \le 0$. Then, for all $u \in \U$,
\begin{equation*}
 x^{u_t}(r) = \StateMap_f(u_{t+r}) \quad \text{for all } t \in \R,\ r \le 0,
 \qquad\text{and}\qquad
 \StateMap_f(u_t) = \Flow^u_{s,t}(\StateMap_f(u_s)) \quad \text{for all } s \le t.
\end{equation*}
Consequently, $x^u(t)\coloneqq\StateMap_f(u_t)$ solves \eqref{eq:general-reservoir} on $\R$, and
\begin{equation}\label{eq:reservoir-filter}
 \Filter_{f,h}(u)(t)=h(\StateMap_f(u_t)),\qquad
 \Func_{f,h}=h\circ\StateMap_f,
\end{equation}
defines a causal, TI filter, said to be \defterm{realized} by $(f,h)$ (with $h=\id$ giving the \defterm{state filter} $\Filter_{f,\id}$).
\end{lemma}

\begin{proof}
Fix $u\in\U$, $t\in\R$, and $\tau\ge0$. By \eqref{eq:history-compatibility}, we have $\Tras_\tau x^{u_t}\in\Xpast$. Then $\Tras_\tau x^{u_t}\in\Sols_f(u_{t-\tau})$ since
\begin{equation*}
    \frac{\diff (\Tras_\tau x^{u_t})(r)}{\diff r}=f\left(\Tras_\tau x^{u_t}(r),u(t+r-\tau)\right)=f\left(\Tras_\tau x^{u_t}(r),u_{t-\tau}(r)\right)\qquad\text{for all }r\le0.
\end{equation*}
Uniqueness gives $\Tras_\tau x^{u_t}=x^{u_{t-\tau}}$, and evaluating at $r=0$ yields $x^{u_t}(-\tau)=\StateMap_f(u_{t-\tau})$. Thus, for every $b\in\R$, $x^u(t)=x^{u_b}(t-b)$ holds for all $t\le b$, which implies that $x^u$ solves \eqref{eq:general-reservoir} on $\R$ and $\StateMap_f(u_t)=\Flow^u_{s,t}(\StateMap_f(u_s))$ for all $s\le t$. By continuity of $x^u$ and $h$, \eqref{eq:reservoir-filter} defines a causal, TI filter via \eqref{eq:filter-reconstruction}.
\end{proof}

Hereafter, we take the class of bounded past trajectories,
\begin{equation}\label{eq:bounded-histories}
 \Xpast=\Cbspace(\Rminus;\R^d),
\end{equation}
which satisfies \eqref{eq:history-compatibility}, and refer to the associated ESP as the \defterm{bounded-past ESP}. In contrast to the ESP as formulated in \cite[Definition~3]{SugiuraEtAl2024NSP}, %which requires a unique complete trajectory in a fixed compact state set for each input on $\R$, 
\eqref{eq:bounded-histories} restricts admissibility to the past and does not impose a uniform bound across input histories. The restriction to $\Rminus$ rather than all of $\R$ is essential to preserve causality, as the following example shows.

\begin{example}[Two-sided boundedness can be noncausal]
\label{ex:two-sided-noncausal}
Consider $\dot x=x+u(t)$ on $\R$ with $u\in\UM$. Its general solution is
\begin{equation*}
 x_c(t)=ce^t-\int_t^\infty e^{t-s}u(s)\dd s\qquad \text{for any }c\in\R,
\end{equation*}
where the integral is bounded by $M$. As $t\to\infty$, the term $ce^t$ diverges unless $c=0$, and therefore $x_0(t)=-\int_t^\infty e^{t-s}u(s)\dd s$ is the unique solution bounded on all of $\R$. To see that this selection is noncausal, take $u\equiv0$ and a nonnegative, nonzero $v\in\UM$ supported in $(0,1)$. They have the same history at zero, yet $x_0(0)=0$ for $u$ whereas $x_0(0)<0$ for $v$. On $\Rminus$, by contrast, $ce^t\to0$ as $t\to-\infty$ for every $c\in\R$, so every $x_c$ is bounded and the bounded-past ESP fails.
\end{example}

\subsection{Forward forgetting and pullback attraction}\label{sec:state-fmp}

The ESP selects a trajectory on $\Rminus$. The stability notions below describe the behavior of trajectories started at finite times.

\begin{definition}\label{def:incremental-stability}
A forward-complete reservoir has the \defterm{forward state-forgetting} property on $\U$ if
\begin{equation*}
 \lim_{t\to\infty}\|\Flow^u_{s,t}(\xi)-\Flow^u_{s,t}(\eta)\|=0
 \qquad \text{for all } u\in\U,\ s\in\R,\text{ and } \xi,\eta\in\R^d.
\end{equation*}
It is \defterm{uniformly exponentially incrementally stable} on $\U$ if there exist $K\ge1$ and $\lambda>0$ with
\begin{equation}\label{eq:exponential-incremental}
 \|\Flow^u_{s,t}(\xi)-\Flow^u_{s,t}(\eta)\|
 \le K e^{-\lambda(t-s)}\|\xi-\eta\|
 \qquad \text{for all } u\in\U,\ s\le t,\text{ and } \xi,\eta\in\R^d,
\end{equation}
and \defterm{contracting} (with rate $\lambda$) when $K=1$.
\end{definition}

Forward state forgetting fixes the initialization time $s$ and sends $t\to\infty$. By contrast, pullback attraction fixes $t\le0$ and sends $s\to-\infty$, requiring convergence toward a past trajectory.

\begin{definition}\label{def:pullback}
Fix $u_-\in\Upast$ and assume that $\Flow^{u_-}_{s,t}(\xi)$ is defined for all $s\le t\le0$ and $\xi\in\R^d$. A past solution $x_*^{u_-}$ on $\Rminus$ for $u_-$ is \defterm{pullback attracting} if, for every nonempty bounded set $B\subset\R^d$,
\begin{equation}\label{eq:pullback-definition}
 \lim_{s\to-\infty}\sup_{\xi\in B}
 \|\Flow^{u_-}_{s,t}(\xi)-x_*^{u_-}(t)\|=0\qquad\text{for all }t\le0.
\end{equation}
\end{definition}
A pullback-attracting solution is necessarily unique, since taking $B=\{0\}$ in \eqref{eq:pullback-definition} determines $x_*^{u_-}(t)$ for each $t\le0$. If $x_*^{u_-}$ is bounded on $\Rminus$, it is also the unique bounded past solution. Indeed, any other solution $z\in\Cbspace(\Rminus;\R^d)$ satisfies $z(t)=\Flow^{u_-}_{s,t}(z(s))$, so taking $B=z(\Rminus)$ in \eqref{eq:pullback-definition} gives $z=x_*^{u_-}$. However, a unique bounded past solution need not be pullback attracting (Example~\ref{ex:esp-no-pullback}), and conversely, a pullback-attracting solution can blow up on $\Rminus$ (Example~\ref{ex:forgetting-unbounded}).

% For a realization with ESP, FMP concerns continuity of the selected output functional $h\circ\StateMap_f$; for the state filter, it concerns $\StateMap_f$ itself. Neither definition controls trajectories initialized at arbitrary states. Section~\ref{sec:selection-stability} explains how this differs from a fading-memory estimate for initialized trajectories.

% For a realization with ESP, FMP concerns continuity of the selected output functional $h\circ\StateMap_f$; for the state filter, it concerns $\StateMap_f$ itself. Neither definition controls trajectories initialized at arbitrary states. Section~\ref{sec:selection-stability} explains how this differs from a fading-memory estimate for initialized trajectories.

\section{Criteria for echo state selection and attraction}\label{sec:selection-stability}

%In this section, we relate the bounded-past ESP to fading memory and state attraction, present counterexamples showing that our assumptions cannot be dropped, and apply the resulting criteria to linear, state-affine, and leaky recurrent reservoirs.

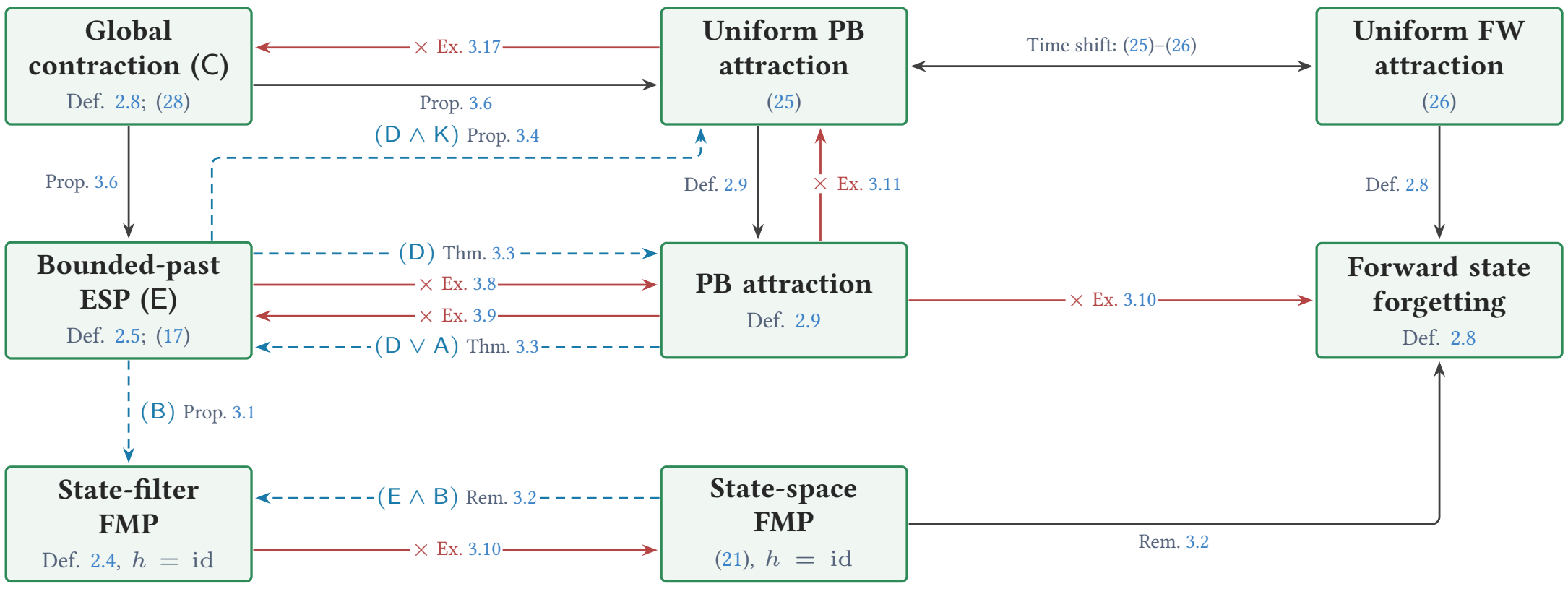
\begin{figure}[tbp]
\centering
\begingroup
\setbox0=\hbox{%
% Preamble: \usepackage{amsmath,tikz}
%           \usetikzlibrary{arrows.meta,calc}
\begingroup
\providecolor{condGreen}{HTML}{2E8B57}
\providecolor{figref}{HTML}{526078}
\providecolor{impRed}{HTML}{B54545}
\providecolor{condBlue}{HTML}{466A89}
\newcommand{\impSource}[1]{{\normalfont\unboldmath\fontsize{6.2}{7.4}\selectfont\textcolor{figref}{#1}}}
\newcommand{\impArrowSource}[1]{{\normalfont\unboldmath\fontsize{5.6}{6.7}\selectfont\textcolor{figref}{#1}}}
\pgfmathsetlengthmacro{\impXUnit}{(\linewidth-2.4cm)/8.2}
\begin{tikzpicture}[x=\impXUnit,y=1cm,
 box/.style={draw=condGreen,fill=condGreen!7,line width=.65pt,
  rounded corners=1.4pt,text width=2.15cm,minimum height=1.10cm,
  align=center,inner xsep=3pt,inner ysep=3pt,outer sep=.5pt,
  font=\fontsize{8}{9.4}\selectfont\bfseries,text=black!85},
 imp/.style={draw=black!75,line width=.55pt,rounded corners=2pt,
  -{Stealth[length=1.5mm,width=1.1mm]},shorten >=.5pt},
 eqv/.style={imp,{Stealth[length=1.5mm,width=1.1mm]}-{Stealth[length=1.5mm,width=1.1mm]},shorten <=.5pt},
 cond/.style={imp,draw=condBlue,dash pattern=on 2.6pt off 1.7pt},
 noimp/.style={imp,draw=impRed,solid},
 lbl/.style={font=\fontsize{5.6}{6.7}\selectfont,text=figref,
  align=center,inner sep=.6pt,fill=white},
 hyp/.style={lbl,font=\fontsize{6.2}{7.4}\selectfont,text=condBlue},
 failtag/.style={lbl,text=impRed,inner sep=.4pt}]

% Boxes
\node[box] (C) at (0,0)
 {Global\\contraction ($\mathsf{C}$)\\
  \impSource{Def.~\ref{def:incremental-stability}; \eqref{eq:one-sided-contraction}}};
\node[box] (U) at (4.1,0)
 {Uniform PB\\attraction\\\impSource{\eqref{eq:uniform-pullback-histories}}};
\node[box] (V) at (8.2,0)
 {Uniform FW\\attraction\\\impSource{\eqref{eq:uniform-forward-histories}}};
\node[box] (E) at (0,-2.25)
 {\mbox{Bounded-past}\\ESP ($\mathsf{E}$)\\\impSource{Def.~\ref{def:esp}; \eqref{eq:bounded-histories}}};
\node[box] (P) at (4.1,-2.25)
 {PB attraction\\\impSource{Def.~\ref{def:pullback}}};
\node[box] (F) at (8.2,-2.25)
 {Forward state\\forgetting\\\impSource{Def.~\ref{def:incremental-stability}}};
\node[box] (M) at (0,-4.4)
 {\mbox{State-filter}\\FMP\\\impSource{Def.~\ref{def:fmp}, $h=\id$}};
\node[box] (S) at (4.1,-4.4)
 {\mbox{State-space}\\FMP\\\impSource{\eqref{eq:state-space-fmp}, $h=\id$}};

% Direct implications and equivalence
\draw[imp] ([yshift=-1.8mm]C.east) --
 node[lbl,below=2pt] {Prop.~\ref{prop:contraction}}
 ([yshift=-1.8mm]U.west);
\draw[eqv] (U.east) --
 node[lbl,above=2pt] {Time shift: \eqref{eq:uniform-pullback-histories}--\eqref{eq:uniform-forward-histories}}
 (V.west);
\draw[imp] ([xshift=-2.5mm]U.south) --
 node[lbl,left=2pt,pos=.5] {Def.~\ref{def:pullback}}
 ([xshift=-2.5mm]P.north);
\draw[imp] (V.south) --
 node[lbl,left=2pt] {Def.~\ref{def:incremental-stability}} (F.north);
\draw[imp] (S.east) --
 node[lbl,below=2pt,midway] {Rem.~\ref{rem:realization-fmp}}
 (8.2,-4.4) -- (F.south);
\draw[imp] (C.south) --
 node[lbl,midway,left=2pt] {Prop.~\ref{prop:contraction}} (E.north);

% Conditional arrows
\coordinate (upturn) at ([xshift=-8mm]U.south);
\coordinate (upleft) at ([xshift=8mm]E.north);
\coordinate (upstart) at (upleft |- 0,-.88);
\coordinate (upend) at (upturn |- 0,-.88);
\draw[cond] (upleft) -- (upstart) --
 node[hyp,midway,above=2pt]
 {$(\mathsf{D}\wedge \mathsf{K})$\;\impArrowSource{Prop.~\ref{prop:compact-uniform-attraction}}}
 (upend) -- (upturn);
\draw[cond] ([yshift=4.5mm]E.east) --
 node[hyp] {$(\mathsf{D})$\;\impArrowSource{Thm.~\ref{thm:dissipative-pullback}}}
 ([yshift=4.5mm]P.west);
\draw[cond] ([yshift=-4.5mm]P.west) --
 node[hyp] {$(\mathsf{D}\vee \mathsf{A})$\;\impArrowSource{Thm.~\ref{thm:dissipative-pullback}}}
 ([yshift=-4.5mm]E.east);
\draw[cond] (E.south) --
 node[hyp,right=2pt] {$(\mathsf{B})$\;\impArrowSource{Prop.~\ref{prop:esp-fmp}}} (M.north);
 \draw[cond] ([yshift=2.5mm]S.west) --
 node[hyp] {$(\mathsf{E}\wedge\mathsf{B})$\;\impArrowSource{Rem.~\ref{rem:realization-fmp}}}
 ([yshift=2.5mm]M.east);

% Non-implications
\draw[noimp] ([yshift=1.8mm]U.west) -- node[failtag,midway] {$\times$\;Ex.~\ref{ex:nonexponential}} ([yshift=1.8mm]C.east);
\draw[noimp] ([xshift=3.5mm]P.north) -- node[failtag,pos=.5] {$\times$}
 node[failtag,right=4pt,pos=.5] {Ex.~\ref{ex:noncompact-uniformity}} ([xshift=3.5mm]U.south);
\draw[noimp] (P.east) -- node[failtag,midway] {$\times$\;Ex.~\ref{ex:past-not-future}} (F.west);
\draw[noimp] ([yshift=1.5mm]E.east) -- node[failtag,midway] {$\times$\;Ex.~\ref{ex:esp-no-pullback}} ([yshift=1.5mm]P.west);
\draw[noimp] ([yshift=-1.5mm]P.west) -- node[failtag,midway] {$\times$\;Ex.~\ref{ex:forgetting-unbounded}} ([yshift=-1.5mm]E.east);
\draw[noimp] ([yshift=-2.5mm]M.east) -- node[failtag,midway] {$\times$\;Ex.~\ref{ex:past-not-future}} ([yshift=-2.5mm]S.west);
\end{tikzpicture}
\endgroup%
}
\ifdim\wd0>\linewidth
  \resizebox{\linewidth}{!}{\box0}%
\else
  \box0%
\fi
\endgroup
\caption{Relations among state selection, attraction, and the fading memory property, analyzed in Sections~\ref{sec:preliminaries} and~\ref{sec:selection-stability} (PB: pullback; FW: forward; $h=\id$ denotes the identity readout). Solid black arrows denote direct implications, dashed blue arrows require the stated hypotheses ($\wedge$: and; $\vee$: or), and crossed red arrows denote counterexamples. Hypotheses:
$\mathsf{D}$, radial dissipativity~\eqref{eq:radial-dissipativity} (or a uniformly absorbing ball~\eqref{eq:uniform-absorption}, Remark~\ref{rem:absorbing-balls});
$\mathsf{K}$, compactness of $\Upast$;
$\mathsf{B}$, uniform boundedness~\eqref{eq:uniform-state-bound} of the selected past solutions;
$\mathsf{A}$, boundedness of the pullback-attracting past solution.
Note that $\mathsf{C}\Rightarrow \mathsf{D}$ and $\mathsf{D}\wedge \mathsf{E}\Rightarrow \mathsf{B}$. Condition $\mathsf{D}$ guarantees the existence and a uniform bound for bounded past solutions, but not uniqueness $\mathsf{E}$ (Theorem~\ref{thm:dissipative-pullback}).}
\label{fig:implications}
\end{figure}

In this section, we study the relations among the bounded-past ESP, the FMP, and state attraction, summarized in Figure~\ref{fig:implications}. Some of the underlying arguments are classical in the theory of nonautonomous systems and pullback attractors \cite{ChebanKloedenSchmalfuss2002,Cheban2015}. We formulate them in terms of the ESP and include proofs where useful for completeness. Counterexamples clarify which implications require additional assumptions, and we then specialize the criteria to standard reservoir classes.

\subsection{Continuity of the echo states}

If the selected past solutions share a uniform bound, as in \cite{SugiuraEtAl2024NSP}, compactness on finite intervals converts their uniqueness into continuity of the selected state.

%By definition, the bounded-past ESP selects a unique state trajectory on $\Rminus$ for each input history. When these selected trajectories are uniformly bounded across the input class, compactness guarantees that the present state depends continuously on the input history.

\begin{proposition}[Continuity of the selected response]\label{prop:esp-fmp}
Assume that the reservoir has the bounded-past ESP on $\Upast$ and that there exists $R_0<\infty$ such that
\begin{equation}\label{eq:uniform-state-bound}
 \sup_{u_-\in\Upast}\sup_{t\le0}\|x^{u_-}(t)\|\le R_0.
\end{equation}
Then the state functional $\StateMap_f:\Upast\to\R^d$ is continuous in the compact-open topology. Consequently, every continuous readout $h$ yields a fading-memory filter $\Filter_{f,h}\in\FFM(\U)$.
\end{proposition}

\begin{proof}
Let $(u_{-,n})_{n\ge1}\subset\Upast$ converge to $u_-\in\Upast$ uniformly on compact subsets of $\Rminus$, and write $x_n\coloneqq x^{u_{-,n}}$. Since $\U\subseteq\UM$ and \eqref{eq:uniform-state-bound} holds, the continuity of $f$ implies that the trajectories $x_n$ and their derivatives $\dot x_n=f(x_n,u_{-,n})$ are uniformly bounded on $\Rminus$. By the Arzel\`a--Ascoli theorem and diagonal extraction, every subsequence of $(x_n)_{n\ge1}$ has a further subsequence converging locally uniformly on $\Rminus$ to some $z\in\Cbspace(\Rminus;\R^d)$ with $\|z\|_\infty\le R_0$. Passing to the limit along this subsequence in the integral equation
\begin{equation*}
 x_n(t)=x_n(0)+\int_0^t f\left(x_n(s),u_{-,n}(s)\right)\dd s
 \qquad \text{for all } t\le0,
\end{equation*}
using the continuity of $f$ and local uniform convergence of $x_n$ and $u_{-,n}$, shows that $\dot z=f(z,u_-)$ on $\Rminus$. By the bounded-past ESP, $z=x^{u_-}$. Because every subsequence of $(x_n)_{n\ge1}$ has a further subsequence converging locally uniformly to $x^{u_-}$, the full sequence $(x_n)_{n\ge1}$ converges locally uniformly to $x^{u_-}$. Evaluating at $t=0$ gives $\StateMap_f(u_{-,n})\to\StateMap_f(u_-)$, and the conclusion for $\Filter_{f,h}$ follows from Lemma~\ref{lem:consistency}.
\end{proof}

%The proof relies on a general mechanism that will recur several times below: local precompactness of approximating trajectories combined with uniqueness of the limit solution implies convergence of the full sequence. Notably, Proposition~\ref{prop:esp-fmp} deduces the FMP from a purely dynamical uniqueness hypothesis and a uniform state bound, without requiring an explicit input-sensitivity estimate (paralleling the discrete-time result in \cite{OrtegaRossmannek2026Echoes}). When $\Upast$ is compact (for example, when $\U=\KML$), continuity of $\StateMap_f$ strengthens to uniform continuity. In particular, if $\rho$ is a modulus of continuity for $\StateMap_f$ with respect to $\|\cdot\|_w$, any two histories $u_-,v_-\in\Upast$ that agree on $[-T,0]$ satisfy

The proof illustrates a general mechanism used repeatedly below: local precompactness of trajectories, together with uniqueness of the limit solution, yields convergence without requiring contraction. This parallels the discrete-time arguments in \cite{manjunath2020,OrtegaRossmannek2026Stochastic}.

\begin{comment}
  When $\Upast$ is compact (e.g., $\U=\KML$), continuity of $\StateMap_f$ strengthens to uniform continuity: if $\rho$ is a modulus of continuity for $\StateMap_f$ under $\|\cdot\|_w$, any $u_-,v_-\in\Upast$ that agree on $[-T,0]$ satisfy
\begin{equation}\label{eq:qualitative-forgetting}
 \|\StateMap_f(u_-)-\StateMap_f(v_-)\|\le\rho(\|u_--v_-\|_w)
 \le \rho(2Mw(T))\to0\qquad\text{as } T\to\infty.
\end{equation}  
\end{comment}

\begin{remark}[Input--output vs.\ state-space FMP]\label{rem:realization-fmp}
Our notion of FMP (Definition~\ref{def:fmp}) only concerns the continuity of the input--output filter $\Func_{f,h}=h\circ\StateMap_f$ with respect to input histories. By contrast, the state-space FMP of \cite[Definitions~2--3]{BainierChailletSepulchreFranci2026} also requires forward trajectories from arbitrary initial states $\xi,\eta\in\R^d$ to forget their initialization, imposing
\begin{equation}\label{eq:state-space-fmp}
 \|h(\Flow^u_{s,t}(\xi))-h(\Flow^v_{s,t}(\eta))\|
 \le \beta(\|\xi-\eta\|,t-s)
 +\gamma\left(\sup_{s\le r\le t}w(t-r)\|u(r)-v(r)\|\right)
\end{equation}
for all $u,v\in\U$ and $s\le t$, where $\gamma\in\mathcal K_\infty$ (continuous, strictly increasing from $0$ to $\infty$) and $\beta\in\mathcal{KL}$ (continuous, strictly increasing from $0$ in the first argument and decreasing to $0$ in the second). Setting $u=v$ with $h=\id$ in \eqref{eq:state-space-fmp} gives forward state forgetting. Moreover, under the bounded-past ESP and \eqref{eq:uniform-state-bound}, taking $t=0$ with $(\xi,\eta)=(x^{u_-}(s),x^{v_-}(s))$ and letting $s\to-\infty$ yields
\begin{equation*}
 \|\Func_{f,h}(u_-)-\Func_{f,h}(v_-)\| \le \gamma(\|u_--v_-\|_w),
\end{equation*}
since $\beta(\|x^{u_-}(s)-x^{v_-}(s)\|,-s)\le\beta(2R_0,-s)\to0$.
Thus, \eqref{eq:state-space-fmp} implies uniform continuity of $\Func_{f,h}$ with respect to $\|\cdot\|_w$, and hence the FMP in Definition~\ref{def:fmp}. The converse fails, as shown in Example~\ref{ex:past-not-future} below. Therein, $\StateMap_f\equiv0$ is uniformly continuous, yet forward trajectories from nonzero initial states diverge, violating \eqref{eq:state-space-fmp} for $h=\id$. Recovering \eqref{eq:state-space-fmp} from Definition~\ref{def:fmp} requires additional conditions linking arbitrary initial states to input histories \cite[Proposition~8]{BainierChailletSepulchreFranci2026}.
\end{remark}

\subsection{Dissipativity and contraction}\label{sec:dissipativity}

Unlike condition \eqref{eq:uniform-state-bound}, which only controls the selected past responses, dissipativity controls arbitrary trajectories. This allows us to establish the existence of bounded past solutions and to relate their uniqueness to pullback attraction without requiring incremental stability (cf.\ \cite{Cheban2015}).

\begin{theorem}[Dissipative state selection]\label{thm:dissipative-pullback}
Suppose that there exist $\kappa>0$ and $c_0\ge0$ such that
\begin{equation}\label{eq:radial-dissipativity}
 \langle x,f(x,v)\rangle\le-\kappa\|x\|^2+c_0\|x\|
 \qquad \text{for all } x\in\R^d \text{ and } \|v\|\le M.
\end{equation}
Then the reservoir is forward complete on $\U$, and every $u_-\in\Upast$ admits at least one bounded past solution, with every bounded past solution $x$ satisfying
\begin{equation}\label{eq:dissipative-past-bound}
 \sup_{t\le0}\|x(t)\|\le \frac{c_0}{\kappa}.
\end{equation}
Moreover, for each $u_-\in\Upast$, a past solution is pullback attracting if and only if it is the unique bounded past solution. Consequently, if the bounded-past ESP holds on $\Upast$, then $\Filter_{f,h}\in\FFM(\U)$ for every continuous readout $h$ (including the state filter $h=\id$).
\end{theorem}

\begin{proof}
Let $u\in\U$ and let $x$ be a solution of $\dot x=f(x,u)$ with $x(s)=\xi$, defined on an interval containing $[s,t]$. For $\eps>0$, set $r_\eps(\tau)\coloneqq\sqrt{\|x(\tau)\|^2+\eps^2}$. By \eqref{eq:radial-dissipativity}, since $\|x\|,\eps\le r_\eps$,
\begin{equation*}
 \dot r_\eps(\tau)
 =\frac{\langle x(\tau),f(x(\tau),u(\tau))\rangle}{r_\eps(\tau)}
 \le -\kappa r_\eps(\tau)+\kappa\eps+c_0.
\end{equation*}
Multiplying by $e^{\kappa\tau}$ and integrating from $s$ to $t$ yields
\begin{equation*}
 r_\eps(t)
 \le e^{-\kappa(t-s)}r_\eps(s)
 +\left(\eps+\frac{c_0}{\kappa}\right)\left(1-e^{-\kappa(t-s)}\right),
\end{equation*}
and letting $\eps\downarrow0$ gives
\begin{equation}\label{eq:dissipative-bound}
 \|\Flow^u_{s,t}(\xi)\|
 \le e^{-\kappa(t-s)}\|\xi\|
 +\frac{c_0}{\kappa}\left(1-e^{-\kappa(t-s)}\right)
 \qquad \text{for all } s\le t.
\end{equation}
This rules out finite-time blow-up in forward time and establishes forward completeness on $\U$. Applying \eqref{eq:dissipative-bound} to any $z\in\Sols_f(u_-)$ via $z(t)=\Flow^{u_-}_{s,t}(z(s))$ and letting $s\to-\infty$ gives \eqref{eq:dissipative-past-bound}.

Fix $u_-\in\Upast$. For any bounded sequence $(\xi_n)_{n\ge1}\subset\R^d$ and any $s_n\to-\infty$, \eqref{eq:dissipative-bound} and the continuity of $f$ uniformly bound the trajectories $x_n(\tau)\coloneqq\Flow^{u_-}_{s_n,\tau}(\xi_n)$ and their derivatives on every compact subinterval of $\Rminus$ (for $n$ large enough). By the Arzel\`a--Ascoli theorem and diagonal extraction (as in Proposition~\ref{prop:esp-fmp}), every subsequence of $(x_n)_{n\ge1}$ has a further subsequence converging locally uniformly on $\Rminus$ to some $x\in\Sols_f(u_-)$. Taking $\xi_n=0$ immediately yields existence. Moreover, if $\Sols_f(u_-)=\{x^{u_-}\}$ is a singleton, every subsequence of $(x_n)_{n\ge1}$ has a further subsequence converging to $x^{u_-}$, so $\Flow^{u_-}_{s_n,t}(\xi_n)\to x^{u_-}(t)$ for every $t\le0$. This yields \eqref{eq:pullback-definition}, since otherwise there would exist a nonempty bounded set $B\subset\R^d$, a time $t\le0$, and sequences $s_n\to-\infty$ and $\xi_n\in B$ for which $\Flow^{u_-}_{s_n,t}(\xi_n)$ does not converge to $x^{u_-}(t)$.

Conversely, if $x$ is a pullback-attracting past solution for $u_-$, taking $B=\{0\}$ in \eqref{eq:pullback-definition} and letting $s\to-\infty$ in \eqref{eq:dissipative-bound} with $\xi=0$ shows that $x$ satisfies \eqref{eq:dissipative-past-bound} and is thus bounded. As noted after Definition~\ref{def:pullback}, it is then the unique bounded past solution. Finally, Proposition~\ref{prop:esp-fmp} with $R_0=c_0/\kappa$ yields $\Filter_{f,h}\in\FFM(\U)$.
\end{proof}

Under dissipativity and the bounded-past ESP, compactness of $\Upast$ strengthens Theorem~\ref{thm:dissipative-pullback} by making pullback attraction uniform across both $\Upast$ and bounded sets of initial states (a classical argument; see also \cite[Theorem~5.3]{ChebanKloedenSchmalfuss2002}). By shift invariance, this further yields uniform forward attraction toward the selected state response.

\begin{proposition}[Uniform attraction on compact history spaces]
\label{prop:compact-uniform-attraction}
Assume \eqref{eq:radial-dissipativity}, the bounded-past ESP on $\Upast$, and compactness of $\Upast$ in the compact-open topology. Then, for every $R>0$, pullback attraction is uniform over $\Upast$ and bounded sets of initial states:
\begin{equation}\label{eq:uniform-pullback-histories}
 \lim_{T\to\infty} \sup_{u_-\in\Upast}\sup_{\|\xi\|\le R}
 \|\Flow^{u_-}_{-T,0}(\xi)-\StateMap_f(u_-)\|=0.
\end{equation}
Equivalently, forward attraction is uniform over $\U$, initial times, and bounded sets of initial states:
\begin{equation}\label{eq:uniform-forward-histories}
 \lim_{T\to\infty} \sup_{u\in\U}\sup_{s\in\R}\sup_{\|\xi\|\le R}
 \|\Flow^u_{s,s+T}(\xi)-\StateMap_f(u_{s+T})\|=0.
\end{equation}
In particular, forward state forgetting holds uniformly over $u\in\U$, $s\in\R$, and $\|\xi\|,\|\eta\|\le R$.
\end{proposition}

\begin{proof}
Suppose \eqref{eq:uniform-pullback-histories} fails for some $R>0$. Then there exist $\eps>0$, $T_n\to\infty$, $u_{-,n}\in\Upast$, and $\|\xi_n\|\le R$ such that
\begin{equation*}
 \|\Flow^{u_{-,n}}_{-T_n,0}(\xi_n)-\StateMap_f(u_{-,n})\|\ge\eps
 \qquad \text{for all } n\ge1.
\end{equation*}
By compactness, after passing to a subsequence, $u_{-,n}\to u_-\in\Upast$ locally uniformly. Continuity of $f$ and \eqref{eq:dissipative-bound} control the trajectories $t\mapsto\Flow^{u_{-,n}}_{-T_n,t}(\xi_n)$ and their derivatives on compact past intervals. A diagonal subsequence thus converges locally uniformly to a bounded past solution driven by $u_-$, which equals $x^{u_-}$ by the bounded-past ESP. Hence $\Flow^{u_{-,n}}_{-T_n,0}(\xi_n)\to\StateMap_f(u_-)$, whereas Theorem~\ref{thm:dissipative-pullback} and Proposition~\ref{prop:esp-fmp} give $\StateMap_f(u_{-,n})\to\StateMap_f(u_-)$, a contradiction.

For each $T\ge0$, shifting time by $s+T$ gives $\Flow^u_{s,s+T}(\xi)=\Flow^{u_{s+T}}_{-T,0}(\xi)$ for all $u\in\U$, $s\in\R$, and $\xi\in\R^d$. By shift invariance of $\U$, we have $\{u_{s+T}:u\in\U,\,s\in\R\}=\Upast$, so the suprema in \eqref{eq:uniform-pullback-histories} and \eqref{eq:uniform-forward-histories} coincide for every $T\ge0$, proving their equivalence. Finally, for $\|\xi\|,\|\eta\|\le R$,
\begin{equation*}
 \|\Flow^u_{s,s+T}(\xi)-\Flow^u_{s,s+T}(\eta)\|
 \le
 \|\Flow^u_{s,s+T}(\xi)-\StateMap_f(u_{s+T})\|
 +
 \|\Flow^u_{s,s+T}(\eta)-\StateMap_f(u_{s+T})\|,
\end{equation*}
which vanishes uniformly over $u\in\U$, $s\in\R$, and $\|\xi\|,\|\eta\|\le R$ as $T\to\infty$ by \eqref{eq:uniform-forward-histories}.
\end{proof}

Without condition \eqref{eq:radial-dissipativity}, neither implication between the bounded-past ESP and pullback attraction holds in general (Examples~\ref{ex:esp-no-pullback} and \ref{ex:forgetting-unbounded}). Moreover, pullback attraction need not imply forward state forgetting (Example~\ref{ex:past-not-future}). Likewise, without compactness of $\Upast$, radial dissipativity \eqref{eq:radial-dissipativity} and the bounded-past ESP do not guarantee uniform attraction (Example~\ref{ex:noncompact-uniformity}).  %Related results for nonautonomous cocycles, including continuity and uniform attraction of singleton-fiber pullback attractors, can be found in \cite[Section~8.4.2]{Cheban2015}; see also \cite{ChebanKloedenSchmalfuss2002}.

\begin{remark}[Absorbing balls]\label{rem:absorbing-balls}
As in the classical theory \cite{Cheban2015}, for forward-complete reservoirs, assumption \eqref{eq:radial-dissipativity} in Theorem~\ref{thm:dissipative-pullback} and Proposition~\ref{prop:compact-uniform-attraction} can be relaxed to the existence of a uniformly absorbing ball of radius $R_*>0$: for every $R>0$, there exists $T_R\ge0$ such that
\begin{equation}\label{eq:uniform-absorption}
 \|\Flow^u_{s,s+T}(\xi)\|\le R_*
 \qquad \text{for all } u\in\U,\ s\in\R,\ \|\xi\|\le R,\ \text{and } T\ge T_R.
\end{equation}
This condition provides the bounds needed in the compactness and limit arguments, so the conclusions of both results remain valid, with $R_*$ replacing $c_0/\kappa$ in \eqref{eq:dissipative-past-bound}.
\end{remark}

A one-sided Lipschitz bound with a negative constant controls both the size of individual responses and the distance between solutions driven by the same input. Unlike dissipativity, which guarantees existence of bounded past solutions without uniqueness, this directly yields the bounded-past ESP, the FMP, and contraction, although the bounded-past ESP can still hold without uniform exponential incremental stability (Example~\ref{ex:nonexponential}).

%Unlike dissipativity \eqref{eq:radial-dissipativity}, which ensures the existence of bounded past solutions but not their uniqueness (Theorem~\ref{thm:dissipative-pullback}), a contraction condition on $f$ guarantees both existence and uniqueness directly. Although the bounded-past ESP can hold without uniform exponential incremental stability (Example~\ref{ex:nonexponential}), the next proposition gives a one-sided Lipschitz criterion on $f$ that implies contraction, the bounded-past ESP, and the FMP.

\begin{proposition}[Contraction criterion]\label{prop:contraction}
Suppose that there exists $\lambda>0$ such that
\begin{equation}\label{eq:one-sided-contraction}
 \langle x-z,f(x,v)-f(z,v)\rangle
 \le-\lambda\|x-z\|^2
 \qquad \text{for all } x,z\in\R^d \text{ and } \|v\|\le M,
\end{equation}
and set $K_M\coloneqq\sup_{\|v\|\le M}\|f(0,v)\|$. Then the reservoir is forward complete and contracting on $\U$ with rate $\lambda$ (i.e., satisfying \eqref{eq:exponential-incremental} with $K=1$), and has the bounded-past ESP on $\Upast$ with
\begin{equation}\label{eq:contracting-state-bound}
 \sup_{u_-\in\Upast}\sup_{t\le0}\|x^{u_-}(t)\|\le \frac{K_M}{\lambda}.
\end{equation}
Furthermore, each $x^{u_-}$ is pullback attracting, and the state filter belongs to $\FFM(\U)$. If, in addition, there exists $L_{\mathrm{in}}\ge0$ such that
\begin{equation}\label{eq:input-lipschitz}
 \|f(x,v)-f(x,w)\|\le L_{\mathrm{in}}\|v-w\|
 \qquad \text{for all } \|x\|\le\frac{K_M}{\lambda} \text{ and } \|v\|,\|w\|\le M,
\end{equation}
then
\begin{equation}\label{eq:quant-fmp}
 \|\StateMap_f(u_-)-\StateMap_f(v_-)\|
 \le L_{\mathrm{in}}\int_0^\infty e^{-\lambda r}
                \|u_-(-r)-v_-(-r)\|\dd r\qquad\text{for all }u_-,v_-\in\Upast.
\end{equation}
In particular, for any fading weight $w$ with $\int_0^\infty e^{-\lambda r}/w(r)\dd r<\infty$, the map $\StateMap_f$ is Lipschitz with respect to $\|\cdot\|_w$, with Lipschitz constant at most $L_{\mathrm{in}}\int_0^\infty e^{-\lambda r}/w(r)\dd r$.
\end{proposition}

\begin{proof}
Setting $z=0$ in \eqref{eq:one-sided-contraction} gives \eqref{eq:radial-dissipativity} with $\kappa=\lambda$ and $c_0=K_M$, so Theorem~\ref{thm:dissipative-pullback} yields forward completeness, existence of bounded past solutions, and \eqref{eq:contracting-state-bound}. For any two solutions $x,z$ driven by the same input $u$, \eqref{eq:one-sided-contraction} implies
\begin{equation*}
 \frac{\diff}{\diff t}\|x(t)-z(t)\|^2
 =2\langle x(t)-z(t),f(x(t),u(t))-f(z(t),u(t))\rangle
 \le -2\lambda\|x(t)-z(t)\|^2.
\end{equation*}
Multiplying by $e^{2\lambda t}$, integrating from $s$ to $t$, and taking square roots yields
\begin{equation*}
 \|x(t)-z(t)\|\le e^{-\lambda(t-s)}\|x(s)-z(s)\|\qquad\text{for all }s\le t,
\end{equation*}
which establishes contraction. Since any two bounded past solutions have uniformly bounded differences, letting $s\to-\infty$ proves the bounded-past ESP. Pullback attraction and the FMP then follow from Theorem~\ref{thm:dissipative-pullback}. Under \eqref{eq:input-lipschitz}, set $\Delta(t)\coloneqq x^{u_-}(t)-x^{v_-}(t)$ and $r_\eps(t)\coloneqq\sqrt{\|\Delta(t)\|^2+\eps^2}$ for $\eps>0$. Since $\|x^{v_-}(t)\|\le K_M/\lambda$ by \eqref{eq:contracting-state-bound}, combining \eqref{eq:one-sided-contraction} at $u_-(t)$ with \eqref{eq:input-lipschitz} at $x^{v_-}(t)$ yields
\begin{equation*}
 \dot r_\eps(t)
 =\frac{\langle\Delta(t),f(x^{u_-}(t),u_-(t))-f(x^{v_-}(t),v_-(t))\rangle}{r_\eps(t)}
 \le -\lambda r_\eps(t)+\lambda\eps+L_{\mathrm{in}}\|u_-(t)-v_-(t)\|.
\end{equation*}
Multiplying by $e^{\lambda t}$ and integrating from $s<0$ to $0$ gives
\begin{equation*}
 r_\eps(0)
 \le e^{\lambda s}r_\eps(s)+\eps(1-e^{\lambda s})
 +L_{\mathrm{in}}\int_s^0 e^{\lambda\tau}\|u_-(\tau)-v_-(\tau)\|\dd\tau,
\end{equation*}
and letting $\eps\downarrow0$ yields
\begin{equation*}
 \|\Delta(0)\|
 \le e^{\lambda s}\|\Delta(s)\|
 +L_{\mathrm{in}}\int_s^0 e^{\lambda\tau}\|u_-(\tau)-v_-(\tau)\|\dd\tau.
\end{equation*}
Letting $s\to-\infty$ eliminates the bounded term $e^{\lambda s}\|\Delta(s)\|$ and yields \eqref{eq:quant-fmp} (via $r=-\tau$). Substituting $\|u_-(-r)-v_-(-r)\|\le\|u_--v_-\|_w/w(r)$ completes the proof.
\end{proof}

\begin{remark}[Differential characterization]
If $f(\cdot,v)$ is $\Conespace$ for every $\|v\|\le M$, integrating along segments and taking directional derivatives show that
\begin{equation*}
 \eqref{eq:one-sided-contraction}\quad\Longleftrightarrow\quad D_xf(x,v)+D_xf(x,v)^\top\preceq-2\lambda I_d \qquad \text{for all }x\in\R^d,\ \|v\|\le M.
\end{equation*}
\end{remark}

\subsection{Examples and non-implications}\label{sec:selection-limits}

The following examples show that the bounded-past ESP and pullback attraction need not be equivalent without dissipativity, that pullback attraction need not imply forward state forgetting, and that compactness is essential for uniform attraction.

\begin{example}[ESP without pullback attraction]\label{ex:esp-no-pullback}
Consider $\dot x=u(t)x$ on the shift-invariant class $\U_g=\{t\mapsto g'(t+a):a\in\R\}$, where
\begin{equation*}
 r(t)=\sqrt{1+t^2},\qquad
 g(t)=r(t)\left(1+\sin(\log r(t))\right).
\end{equation*}
Since $|g'|\le3$ and $|g''|\le5$, we have $\U_g\subset\mathcal K_{3,5}$. Let $s_n,\tau_n\to-\infty$ be the negative solutions of $\log r(s_n)=3\pi/2+2\pi n$ and $\log r(\tau_n)=\pi/2+2\pi n$ for integers $n\ge1$, so that $g(s_n)=0$ and $g(\tau_n)=2r(\tau_n)\to\infty$. For $u=g'$, every solution has the form $x(t)=ce^{g(t)}$ for some $c\in\R$, which is unbounded along $(\tau_n)_{n\ge1}$ unless $c=0$; hence $x^{u_-}\equiv0$ is the unique bounded past solution. However, $\Flow^{u_-}_{s,t}(\xi)=e^{g(t)-g(s)}\xi$ gives $\Flow^{u_-}_{s,0}(0)=0$ whereas $\Flow^{u_-}_{s_n,0}(1)=e^{g(0)}\ne0$, so no pullback-attracting solution exists. The same holds for every time shift in $\U_g$, so the reservoir has the bounded-past ESP on $\U_g^-$ without pullback attraction.
\end{example}

\begin{example}[Pullback attraction without ESP]
\label{ex:forgetting-unbounded}
Fix $0<p\le1$ and consider the scalar reservoir $\dot x=-u(t)x+1$ with $u(t)=(1-t)^{-p}$ for $t\le0$ and $u(t)=1$ for $t\ge0$, so that $u\in\mathcal K_{1,1}$. The case $p=1$ shows that forgetting initial states in the pullback sense need not imply the existence of a pullback-attracting solution, whereas $0<p<1$ shows that a pullback-attracting solution can exist yet fail to be bounded. For $s\le t\le0$, variation of constants gives
\begin{equation*}
 \Flow^{u_-}_{s,t}(\xi)
 =\Gamma_u(t,s)\xi+\int_s^t\Gamma_u(t,r)\dd r,
\end{equation*}
where
\begin{equation*}
 \Gamma_u(t,s)\coloneqq e^{-\int_s^t u(r)\dd r}=
 \begin{cases}
  \displaystyle\frac{1-t}{1-s},&\qquad\text{if } p=1,\\[10pt]
  \displaystyle e^{-\frac{(1-s)^{1-p}-(1-t)^{1-p}}{1-p}},&\qquad\text{if } 0<p<1.
 \end{cases}
\end{equation*}
In both cases, $\lim_{s\to-\infty}\Gamma_u(t,s)=0$ for each fixed $t\le0$, so
\begin{equation*}
 \left|\Flow^{u_-}_{s,t}(\xi)-\Flow^{u_-}_{s,t}(\eta)\right|
 =\Gamma_u(t,s)|\xi-\eta|\to0
 \qquad \text{as } s\to-\infty,
\end{equation*}
uniformly for $\xi,\eta$ in bounded sets. However, the behavior of the integral term differs in the two cases. For $p=1$, there is no pullback-attracting solution because, taking $\xi=0$,
\begin{equation*}
 \Flow^{u_-}_{s,t}(0)
 =(1-t)\int_s^t\frac{\dd r}{1-r}
 =(1-t)\log\frac{1-s}{1-t}
 \to\infty
 \qquad \text{as } s\to-\infty.
\end{equation*}
Moreover, every past solution has the form $x(t)=(1-t)(c-\log(1-t))$, with $c\in\R$, and is therefore unbounded on $\Rminus$. For $0<p<1$, by contrast, $\Gamma_u(t,\cdot)$ is integrable on $(-\infty,t]$, so
\begin{equation*}
 \lim_{s\to-\infty}\Flow^{u_-}_{s,t}(\xi)
 =x_*(t)\coloneqq\int_{-\infty}^t\Gamma_u(t,r)\dd r,
\end{equation*}
uniformly for $\xi$ in bounded sets. The function $x_*$ solves the reservoir equation on $\Rminus$ and is therefore pullback attracting. However, it is unbounded on $\Rminus$. Indeed, for all $s\le t\le0$, we have $\Gamma_u(t,s)\ge e^{-u(t)(t-s)}$ because $u(r)\le u(t)$ for $r\in[s,t]$. Consequently,
\begin{equation*}
 x_*(t)
 \ge\int_{-\infty}^t e^{-u(t)(t-s)}\dd s
 =\frac{1}{u(t)}
 =(1-t)^p\to\infty
 \qquad\text{as }t\to-\infty.
\end{equation*}
Since any bounded past solution would have to coincide with $x_*$ by pullback attraction, no such solution exists. Thus $\Sols_f(u_-)=\emptyset$, and the bounded-past ESP fails despite pullback attraction. The same holds for every time shift of $u$, so on the shift-invariant class $\{t\mapsto u(t+a):a\in\R\}\subset\mathcal K_{1,1}$, every history admits a pullback-attracting solution while the bounded-past ESP fails.
\end{example}

\begin{example}[Pullback attraction without forward forgetting]\label{ex:past-not-future}
Consider the shift-invariant class $\U=\{u_a:a\in\R\}\subset\mathcal K_{1,1}$, where $u_a(t)=\tanh(t+a)$, and the reservoir $\dot x=u(t)x$. For each $a\in\R$, every solution driven by $u_a$ has the form $x(t)=c\cosh(t+a)$ for some $c\in\R$, so $x^{u_{a,-}}\equiv0$ is the unique bounded past solution, and the state filter has the FMP. Moreover,
\begin{equation*}
 \Flow^{u_a}_{s,t}(\xi)=\frac{\cosh(t+a)}{\cosh(s+a)}\xi
 \qquad \text{for all } a,s,t,\xi\in\R.
\end{equation*}
For any fixed $a\in\R$ and $t\le0$, $\lim_{s\to-\infty}\Flow^{u_a}_{s,t}(\xi)=0$ uniformly on bounded sets of initial states, so $x^{u_{a,-}}\equiv0$ is pullback attracting. For fixed $a,s\in\R$, however, $|\Flow^{u_a}_{s,t}(\xi)|$ grows exponentially as $t\to\infty$ whenever $\xi\ne0$, so forward state forgetting fails. Thus, the bounded-past ESP, the FMP, and pullback attraction do not imply forward state forgetting in the absence of dissipativity.
\end{example}

\begin{example}[Failure of uniform attraction without compactness]
\label{ex:noncompact-uniformity}
Consider the noncompact class of constant inputs $\U=\{u_a:u_a(t)\equiv a,\ 0<a\le1\}$ and the scalar reservoir
\begin{equation*}
 \dot x(t)=-\left(1+|u(t)|\right)x(t)+\pi(x(t)),
 \qquad \text{where } \pi(x)=\max\{-1,\min\{x,1\}\}.
\end{equation*}
Because $xf(x,v)\le-x^2+|x|$ for all $x\in\R$ and $|v|\le1$, the radial dissipativity condition \eqref{eq:radial-dissipativity} holds with $\kappa=1$ and $c_0=1$. For each $u_a\in\U$, the vector field is strictly contracting with rate $a>0$, so $x^{u_{a,-}}\equiv0$ is the unique bounded past solution and $\StateMap_f\equiv0$. However, since $\pi(x)=x$ on $[0,1]$, the trajectory initialized at $x(0)=1$ satisfies $\dot x=-ax$, giving
\begin{equation*}
 \sup_{0<a\le1}|\Flow^{u_a}_{0,T}(1)|=\sup_{0<a\le1}e^{-aT}=1
 \qquad \text{for all } T\ge0.
\end{equation*}
Thus, the bounded-past ESP, the FMP, and radial dissipativity do not guarantee uniform attraction when $\Upast$ is not compact. Here, the closure of $\U$ contains the zero input $u_0\equiv0$, for which every point in $[-1,1]$ is an equilibrium and the bounded-past ESP breaks down.
\end{example}

\subsection{Some reservoir classes}\label{sec:reservoir-examples}

We now apply the criteria from Section~\ref{sec:dissipativity} to three standard architectures: linear, state-affine, and recurrent neural reservoirs.

\subsubsection{Linear reservoirs}

Consider the linear time-invariant system
\begin{equation*}
 \dot x(t)=A_0x(t)+B_0u(t),
\end{equation*}
where $A_0\in\R^{d\times d}$ and $B_0\in\R^{d\times m}$. By variation of constants, every solution satisfies
\begin{equation}\label{eq:sol.lin}
 x(t)=e^{A_0(t-s)}x(s)+\int_s^t e^{A_0(t-r)}B_0u(r)\dd r
 \qquad \text{for all } s\le t.
\end{equation}
The bounded-past ESP holds on $\Upast$ if and only if $A_0$ is Hurwitz (i.e., all its eigenvalues have strictly negative real part). In that case, the reservoir is uniformly exponentially incrementally stable, the state filter belongs to $\FFM(\U)$, and the unique bounded past solution for each $u_-\in\Upast$ is the pullback-attracting trajectory
\begin{equation*}
 x^{u_-}(t)=\int_{-\infty}^t e^{A_0(t-r)}B_0u_-(r)\dd r
 \qquad \text{for all }t\le0.
\end{equation*}
Indeed, when $A_0$ is Hurwitz, this integral converges absolutely and any past solution takes the form $x(t)=x^{u_-}(t)+e^{A_0t}c$ for some $c\in\R^d$. The term $e^{A_0t}c$ is unbounded as $t\to-\infty$ unless $c=0$. Conversely, if $A_0$ is not Hurwitz, there exists $c\in\R^d\setminus\{0\}$ such that the homogeneous solution $t\mapsto e^{A_0t}c$ is bounded on $\Rminus$. Hence, if a bounded past solution exists, adding $e^{A_0t}c$ violates uniqueness.

\subsubsection{State-affine reservoirs}
Allowing the linear coefficients to depend continuously on the input yields the state-affine system
\begin{equation}\label{eq:state-affine}
 \dot x(t)=A(u(t))x(t)+b(u(t)),
\end{equation}
where $A:\R^m\to\R^{d\times d}$ and $b:\R^m\to\R^d$ are continuous. For each continuous input $u$, let $\Gamma_u(t,s)\in\R^{d\times d}$ denote the \defterm{transition matrix} of the homogeneous equation, defined by
\begin{equation*}
 \partial_t\Gamma_u(t,s)
 =A(u(t))\Gamma_u(t,s),\qquad
 \Gamma_u(s,s)=I_d.
\end{equation*}
Any two solutions $x,z$ driven by the same input $u$ satisfy $x(t)-z(t)=\Gamma_u(t,s)(x(s)-z(s))$. In particular:
\begin{itemize}[leftmargin=2em]
    \item For $A(v)\equiv A_0$ constant, we have $\Gamma_u(t,s)=e^{A_0(t-s)}$.
    \item For $d=1$, we have $\Gamma_u(t,s)=e^{\int_s^t A(u(r))\dd r}$.
    \item For $d\ge2$, the matrices $A(u(t))$ at different times generally do not commute, so $\Gamma_u(t,s)$ need not admit a closed-form exponential expression.
\end{itemize}

\begin{proposition}[State-affine selection]\label{prop:state-affine}
Suppose that the homogeneous dynamics of \eqref{eq:state-affine} are uniformly exponentially stable over $\U$: there exist $K\ge1$ and $\lambda>0$ such that
\begin{equation}\label{ues.Gammau}
 \|\Gamma_u(t,s)\|\le K e^{-\lambda(t-s)}
 \qquad \text{for all } u\in\U \text{ and } s\le t.    
\end{equation}
Then \eqref{eq:state-affine} is uniformly exponentially incrementally stable on $\U$ and has the bounded-past ESP on $\Upast$, with selected past response
\begin{equation}\label{eq:affine-response}
 x^{u_-}(t)=\int_{-\infty}^t\Gamma_{u_-}(t,s)b(u_-(s))\dd s 
 \qquad\text{for all }t\le0,
\end{equation}
satisfying
\begin{equation}\label{eq:unf.st.bd}
 \sup_{u_-\in\Upast}\sup_{t\le0}\|x^{u_-}(t)\|\le\frac{K\sup_{\|v\|\le M}\|b(v)\|}{\lambda}.
\end{equation}
Consequently, each $x^{u_-}$ is pullback attracting and the state filter belongs to $\FFM(\U)$.
\end{proposition}

\begin{proof}
The bound \eqref{ues.Gammau} ensures absolute convergence of \eqref{eq:affine-response} and yields the uniform bound \eqref{eq:unf.st.bd}. Differentiating \eqref{eq:affine-response} verifies that $x^{u_-}$ solves \eqref{eq:state-affine} on $\Rminus$. Since 
\begin{equation*}
\|x(t)-z(t)\|=\|\Gamma_u(t,s)(x(s)-z(s))\|\le K e^{-\lambda(t-s)}\|x(s)-z(s)\|\qquad\text{for all }s\le t,    
\end{equation*}
the system satisfies \eqref{eq:exponential-incremental}. Sending $s\to-\infty$ proves uniqueness of bounded past solutions (hence the bounded-past ESP) and pullback attraction; Proposition~\ref{prop:esp-fmp} then gives the FMP.
\end{proof}

Unlike Proposition~\ref{prop:contraction}, which requires contraction in the Euclidean norm ($K=1$), Proposition~\ref{prop:state-affine} allows any $K\ge1$ in \eqref{ues.Gammau} and directly yields existence, uniqueness, and the uniform state bound via \eqref{eq:affine-response}. While pointwise Hurwitz stability of $A(v)$ for $\|v\|\le M$ does not suffice for \eqref{ues.Gammau}, a sufficient condition is the existence of a symmetric matrix $Q\succ0$ and $\lambda>0$ such that
\begin{equation}\label{eq:Lyap.crit}
 A(v)^\top Q+QA(v)\preceq-2\lambda Q
 \qquad \text{for all } \|v\|\le M.
\end{equation}
Indeed, along any solution of $\dot z=A(u(t))z$ we have $\frac{\diff}{\diff t}(z^\top Qz)\le -2\lambda z^\top Qz$, which gives
\begin{equation*}
 \|\Gamma_u(t,s)\|\le
 \sqrt{\frac{\lambda_{\max}(Q)}{\lambda_{\min}(Q)}}\,
 e^{-\lambda(t-s)}
 \qquad \text{for all } s\le t.
\end{equation*}

The following example applies Proposition~\ref{prop:state-affine} using a block-triangular estimate rather than the Lyapunov criterion \eqref{eq:Lyap.crit}. It also illustrates why augmenting a linear reservoir with a state-affine coordinate matters. In reservoir computing, only a static readout of the current state is trained, so two input histories producing the same state must receive the same prediction.

\begin{example}[Contact action of a damped oscillator as a fading-memory observable]\label{ex:contact-action}
A force pulse can displace a damped oscillator and bring it back to rest, leaving the same position and momentum as if it had never moved, while its contact action still distinguishes the two histories. For spring stiffness $k>0$, damping $\gamma>0$, and a bounded continuous force $u\in\UM$ (for some $M>0$), consider the contact Hamiltonian
\begin{equation*}
 H(q,p,z;u)=\frac12 p^2+\frac{k}{2}q^2+\gamma z-qu,
\end{equation*}
whose contact equations are
\begin{equation*}
 \dot q=p,\qquad \dot p=-kq-\gamma p+u,\qquad \dot z=-\gamma z+\frac12(p^2-kq^2)+qu.
\end{equation*}
Since $\frac{\diff}{\diff t}(qp)=p^2-kq^2-\gamma qp+qu$, the change of variables $w=z-\frac12 qp$ transforms the system into the state-affine form \eqref{eq:state-affine},
\begin{equation*}
 \dot q=p,\qquad \dot p=-kq-\gamma p+u,\qquad \dot w=-\gamma w+\frac12 uq.
\end{equation*}
The mechanical subsystem matrix $A_{\mathrm m}=\begin{bsmallmatrix}0&1\\-k&-\gamma\end{bsmallmatrix}$ has eigenvalues $\frac12(-\gamma\pm\sqrt{\gamma^2-4k})$, whose maximum real part $\Lambda_{\mathrm m}$ satisfies $-\gamma/2\le\Lambda_{\mathrm m}<0$. Picking any $a\in(0,-\Lambda_{\mathrm m})$ gives $0<a<\gamma$ and $\|e^{A_{\mathrm m}\tau}\|\le Ce^{-a\tau}$ for all $\tau\ge0$ and some $C\ge1$. The homogeneous transition matrix $\Gamma_u(t,s)$ is lower block-triangular with diagonal blocks $e^{A_{\mathrm m}(t-s)}$ and $e^{-\gamma(t-s)}$, while for $\|u\|_\infty\le M$ the coupling from $(q,p)$ into $w$ has norm at most
\begin{equation*}
 \frac{MC}{2}\int_s^t e^{-\gamma(t-\tau)}e^{-a(\tau-s)}\dd\tau
 \le\frac{MC}{2(\gamma-a)}e^{-a(t-s)}
 \qquad\text{for all }s\le t.
\end{equation*}
Thus \eqref{ues.Gammau} holds with rate $a$, and Proposition~\ref{prop:state-affine} gives the bounded-past ESP, pullback attraction, and the FMP on $\UM$ in $(q,p,w)$. Since $(q,p,w)\mapsto(q,p,w+\frac12 qp)$ is a global diffeomorphism preserving boundedness on $\Rminus$, the same properties hold in $(q,p,z)$, with selected action
\begin{equation*}
 z^u(t)=\frac12 q^u(t)p^u(t)+\frac12\int_{-\infty}^t e^{-\gamma(t-s)}q^u(s)u(s)\dd s.
\end{equation*}
To see what $z^u$ remembers after the oscillator returns to rest, fix a nonzero $\psi\in\mathcal C_c^\infty((-1,0))$, set $q(s)=c\,\psi(s/T)$ for $c\ne0$ and $T>0$, and apply the force $u=\ddot q+\gamma\dot q+kq$. By uniqueness of the bounded response, $(q^u,p^u)=(q,\dot q)$, so $(q^u(t),p^u(t))=(0,0)$ for all $t\ge0$. Integrating the $\ddot q$ term by parts in $z^u(0)$ cancels the $\gamma q\dot q$ term and gives
\begin{equation*}
 z^u(0)=\frac12\int_{-T}^0 e^{\gamma s}\left(kq(s)^2-\dot q(s)^2\right)\dd s
 =\frac{c^2}{2}\int_{-1}^0 e^{\gamma T\tau}\left(kT\,\psi(\tau)^2-T^{-1}\psi'(\tau)^2\right)\dd\tau.
\end{equation*}
As $T\downarrow0$, the $q^2$ and $\dot q^2$ contributions scale as $T$ and $T^{-1}$, respectively, so $z^u(0)<0$ for sufficiently small $T$. Fixing such $T$ and reducing $|c|$ meets $\|u\|_\infty\le M$ while preserving the sign. For $u\equiv0$, the response vanishes identically. Hence for all $t\ge0$ both histories leave $(q,p)=(0,0)$, while their action difference is $z^u(t)-z^0(t)=e^{-\gamma t}z^u(0)$. For the target $u\mapsto z^u(0)$, every readout $h(q,p)$ of the mechanical state predicts $h(0,0)$ on both histories and thus incurs error at least $|z^u(0)|/2$ on one of them, whereas augmenting the reservoir state with $z$ makes this quadratic fading-memory target exactly realizable by the linear readout $(q,p,z)\mapsto z$.
\end{example}

\subsubsection{Continuous-time RNNs}\label{sec:ctrnn}

We now specialize the criteria of Section~\ref{sec:dissipativity} to the recurrent neural network architecture we will study in Sections~\ref{sec:sync} and~\ref{sec:universality}.

\begin{definition}
\label{def:ctrnn}
A \defterm{continuous-time recurrent neural network} (CTRNN) is a state-space system of the form
\begin{equation}\label{eq:general-ctrnn}
 \dot x(t)=-\alpha x(t)+\sigma\left(Ax(t)+Bu(t)+b\right),
 \qquad y(t)=Cx(t)+c,
\end{equation}
where the \defterm{activation} $\sigma:\R\to\R$ acts componentwise and is globally Lipschitz, $\alpha>0$ is the \defterm{leak rate}, and
\begin{equation*}
 A\in\R^{d\times d},\quad B\in\R^{d\times m},
 \quad C\in\R^{p\times d},\quad b\in\R^d,\quad c\in\R^p.
\end{equation*}
\end{definition}

\begin{remark}[Terminology and connection to echo state networks]\label{rem:ctrnn-terminology}
Different CTRNN conventions exist in the literature. Some formulations allow neuron-dependent leak rates (replacing $\alpha$ by a positive diagonal matrix) or apply the activation prior to the recurrent weights, as in Hopfield-type networks \cite{FunahashiNakamura1993}, while others place the activation outside the affine combination as in \eqref{eq:general-ctrnn} (cf.\ \cite{HansonRaginsky2020}). In reservoir computing, systems of the form \eqref{eq:general-ctrnn} are also called \emph{continuous-time echo state networks} \cite{RohmGauthierFischer2021}. We use the term CTRNN to emphasize that our results concern the dynamics independently of the training procedure.

The link with discrete-time echo state networks becomes explicit under the change of variables $z=\alpha x$. Applying the forward Euler method with step size $\Delta>0$ yields
\begin{equation}\label{eq:discesn}
 z_{k+1}=(1-\alpha\Delta)z_k+
 \alpha\Delta\,\sigma\left(\alpha^{-1}Az_k+Bu_k+b\right).
\end{equation}
For $\alpha\Delta\in(0,1]$, system \eqref{eq:discesn} is the leaky-integrator echo state network (ESN) studied in \cite{Jaeger2001,Jaeger2007,Lukosevicius2012}, reducing to the standard ESN when $\alpha\Delta=1$.
\end{remark}

%We now specialize our criteria to the architecture used in Sections~\ref{sec:sync} and \ref{sec:universality}.

%\begin{definition}[Continuous-time echo state network]\label{def:ctrnn}
%A \defterm{continuous-time echo state network} (CTESN) is a reservoir system of the form
%\begin{equation}\label{eq:general-ctrnn}
% \dot x(t)=-\alpha x(t)+\sigma\left(Ax(t)+Bu(t)+b\right),\qquad y(t)=Cx(t)+c,
%\end{equation}
%where the \defterm{activation} $\sigma:\R\to\R$ acts componentwise and is assumed globally Lipschitz, while
%\begin{equation*}
% \alpha>0,\quad A\in\R^{d\times d},\quad B\in\R^{d\times m},\quad C\in\R^{p\times d},\quad b\in\R^d,\quad c\in\R^p.
%\end{equation*}
%\end{definition}
%The terminology in the literature is not uniform: variants of \eqref{eq:general-ctrnn} are also referred to as \emph{continuous-time echo state networks} \cite{RohmGauthierFischer2021}. We use the term CTRNN throughout to emphasize that our results concern the dynamics of the network, regardless of the training procedure.

%\begin{remark}
%The connection with discrete-time echo state networks becomes apparent after the change of coordinates $z=\alpha x$. Applying the forward Euler method with step size $\Delta>0$ yields
%\begin{equation}\label{eq:discesn}
% z_{k+1}=(1-\alpha\Delta)z_k+
% \alpha\Delta\,\sigma\left(\alpha^{-1}Az_k+Bu_k+b\right).
%\end{equation}
%For $\alpha\Delta\in(0,1]$, the recurrent update \eqref{eq:discesn} is a leaky-integrator echo state network, and reduces to the standard echo state network when $\alpha\Delta=1$.
%\end{remark}

Lipschitz regularity of $\sigma$ implies the growth bound \eqref{eq:linear-growth}, which in turn yields completeness on $\U$. Moreover, the criteria of Section~\ref{sec:dissipativity} specialize to \eqref{eq:general-ctrnn} as follows:
\begin{itemize}[leftmargin=2em]
\item \emph{Dissipativity:} If $\sigma$ is bounded, then for any $\alpha>0$ and any $(A,B,b)$, condition \eqref{eq:radial-dissipativity} holds with $\kappa=\alpha$ and $c_0=\sqrt{d}\,\|\sigma\|_\infty$, ensuring the existence of bounded past responses without requiring contraction.
\item \emph{Contraction:} If $\alpha>\Lip(\sigma)\|A\|$, then \eqref{eq:one-sided-contraction} holds with $\lambda=\alpha-\Lip(\sigma)\|A\|$. Proposition~\ref{prop:contraction} then gives contraction, the bounded-past ESP, pullback attraction, and the FMP as in \eqref{eq:quant-fmp} with $L_{\mathrm{in}}=\Lip(\sigma)\|B\|$.
\end{itemize}

\begin{proposition}[Bounded past solutions of CTRNNs]\label{prop:ctrnn-pullback}
Suppose that $\sigma$ is bounded. Then every $u_-\in\Upast$ admits at least one bounded past solution of \eqref{eq:general-ctrnn}. Moreover, $x\in\Cbspace(\Rminus;\R^d)$ is a bounded past solution for $u_-$ if and only if it satisfies the implicit integral equation
\begin{equation}\label{eq:ctrnn-integral}
 x(t)=\int_{-\infty}^t e^{-\alpha(t-s)}
 \sigma\left(Ax(s)+Bu_-(s)+b\right)\dd s
 \qquad \text{for all } t\le0,
\end{equation}
in which case $\max_{i\in[d]}|x_i(t)|\le \|\sigma\|_\infty/\alpha$ for all $t\le0$. For each fixed $u_-\in\Upast$, a past solution is pullback attracting if and only if it is the unique bounded past solution. Furthermore, if the bounded-past ESP holds on $\Upast$, then $\Filter_{f,h}\in\FFM(\U)$ for every continuous readout $h$, and if $\Upast$ is also compact, pullback and forward attraction are uniform in the sense of Proposition~\ref{prop:compact-uniform-attraction}.
\end{proposition}

\begin{proof}
All claims except \eqref{eq:ctrnn-integral} and the componentwise bound follow from Theorem~\ref{thm:dissipative-pullback} and Proposition~\ref{prop:compact-uniform-attraction}. By the variation-of-constants formula, for any $s\le t\le0$, a solution $x$ on $\Rminus$ satisfies
\begin{equation*}
 x(t)=e^{-\alpha(t-s)}x(s)+\int_s^t e^{-\alpha(t-r)}\sigma\left(Ax(r)+Bu_-(r)+b\right)\dd r,
\end{equation*}
which also yields the estimate
\begin{equation*}
 \left|(\Flow^{u_-}_{s,t}(\xi))_i\right|
 \le e^{-\alpha(t-s)}|\xi_i|
 +\frac{\|\sigma\|_\infty}{\alpha}\left(1-e^{-\alpha(t-s)}\right)
 \qquad \text{for all } s\le t\le0,\ \xi\in\R^d,\ \text{and } i\in[d].
\end{equation*}
If $x\in\Cbspace(\Rminus;\R^d)$ is a bounded past solution, letting $s\to-\infty$ in the variation-of-constants formula yields \eqref{eq:ctrnn-integral}, and taking $\xi=x(s)$ yields $\sup_{t\le0}\max_{i\in[d]}|x_i(t)|\le \|\sigma\|_\infty/\alpha$. Conversely, differentiating \eqref{eq:ctrnn-integral} with respect to $t$ shows that any $x\in\Cbspace(\Rminus;\R^d)$ satisfying \eqref{eq:ctrnn-integral} is a bounded past solution of \eqref{eq:general-ctrnn}.
\end{proof}

While boundedness of $\sigma$ guarantees the existence of bounded past solutions via Proposition~\ref{prop:ctrnn-pullback}, it does not ensure uniqueness. Indeed, for $a>1$, the equation $\dot x=-x+\tanh(ax)$ has three equilibria: $0$ and $\pm r_a$ with $r_a=\tanh(ar_a)>0$. At $a=1$, however, the bounded-past ESP still holds even though exponential incremental stability fails.

\begin{example}[ESP without exponential incremental stability]\label{ex:nonexponential}
The scalar CTRNN
\begin{equation}\label{eq:tanh-example}
 \dot x(t)=-x(t)+\tanh(x(t)+u(t))
\end{equation}
has the bounded-past ESP, pullback attraction, and the FMP on $\UM$ for every $M>0$, but does not satisfy~\eqref{eq:exponential-incremental}. Indeed, since
\begin{equation*}
 xf(x,v)=-x^2+x\tanh(x+v)\le-x^2+|x|,
\end{equation*}
condition~\eqref{eq:radial-dissipativity} holds with $\kappa=c_0=1$. By Theorem~\ref{thm:dissipative-pullback}, every $u_-\in\UM^-$ admits a bounded past solution, any such solution satisfies $|x(t)|\le1$, and pullback attraction and the FMP follow once uniqueness is shown. To verify uniqueness, let $x,z\in\Cbspace(\Rminus;\R)$ be two bounded past solutions for $u_-\in\UM^-$. Their difference $e\coloneqq x-z$ satisfies
\begin{equation*}
 \dot e(t)=-\left(1-m(t)\right)e(t)
 \qquad \text{for all } t\le0,
\end{equation*}
where $m(t)=\int_0^1\tanh'\!\left(z(t)+u_-(t)+\theta e(t)\right)\dd\theta\in(0,1]$. Since $1-m(t)\ge0$, the distance $|e(t)|$ is nonincreasing on $\Rminus$; thus, if $|e(t_0)|=\delta>0$ for some $t_0\le0$, then $|e(t)|\ge\delta$ for all $t\le t_0$. Because both $x(t)+u_-(t)$ and $z(t)+u_-(t)$ lie in $[-(1+M),1+M]$ at distance at least $\delta>0$ and $\tanh'(r)<1$ for all $r\ne0$, compactness yields $\sup_{t\le t_0}m(t)\le q<1$. Thus, $|e(t)|\ge\delta e^{(1-q)(t_0-t)}$ for all $t\le t_0$, contradicting boundedness as $t\to-\infty$. Hence $x\equiv z$.

For $u\equiv0$, the vector field $-x+\tanh x=-x^3/3+O(x^5)$ has zero derivative at the equilibrium $x=0$, so that $\partial_\xi\Flow^0_{0,t}(0)=1$ for all $t\ge0$. This rules out \eqref{eq:exponential-incremental}. Nevertheless, on each $\KML$, Proposition~\ref{prop:compact-uniform-attraction} guarantees uniform pullback and forward attraction on bounded sets.
\end{example}

\section{Reconstruction of dynamical systems}\label{sec:sync}

When a reservoir is driven by observations of an autonomous dynamical system on a compact space $\mathcal M$, the bounded-past ESP assigns a reservoir state $\Psi(z)$ to the observed past of each trajectory ending at $z\in\mathcal M$. We study when these states form a continuous invariant graph, when that graph attracts other responses, and when $\Psi$ embeds the driving system.

%When a source state $z\in\mathcal M$ generates the reservoir input, the bounded-past ESP assigns a reservoir state $\Psi(z)$ to its observed history. We study when these states form a continuous invariant graph, when the graph attracts other responses, and when $\Psi$ embeds the source space.}

\subsection{Observation-driven inputs and synchronization}\label{sec:gs-prelim}

Let $\mathcal M$ be a nonempty compact metric space and let $\varphi^t:\mathcal M\to\mathcal M$, $t\in\R$, be a continuous flow. Suppose that the reservoir observes a trajectory $t\mapsto\varphi^t z$ of this flow through a continuous \defterm{observation map} $\omega:\mathcal M\to\R^m$, receiving the input signal
\begin{equation}\label{eq:source-input}
 u_z(t)\coloneqq\omega(\varphi^t z)
 \qquad \text{for all } t\in\R.
\end{equation}
The input class $\U_\omega\coloneqq\{u_z:z\in\mathcal M\}$ lies in $\UM$ for any $M\ge\|\omega\|_\infty$ and is shift invariant because $\Tras_\tau u_z=u_{\varphi^{-\tau}z}$. Throughout this section, we assume that the reservoir is forward complete on $\U_\omega$. Write $\U_\omega^-$ for the space of histories of signals in $\U_\omega$. We associate to each state $z\in\mathcal M$ its observed input history via the \defterm{history map}
\begin{equation}\label{eq:source-history-map}
 \Hist:\mathcal M\to\U_\omega^-,\qquad
 \Hist(z)(s)=\omega(\varphi^s z)
 \qquad \text{for all } s\le0,
\end{equation}
so that $\Hist(z)=u_z|_{\Rminus}$, the history of $u_z$ up to any time $t\in\R$ is $(u_z)_t=\Hist(\varphi^t z)$, and $\Flow^{\Hist(z)}_{s,t}=\Flow^{u_z}_{s,t}$ for all $s\le t\le0$. By continuity of $\varphi$ and $\omega$, $\Hist$ is continuous with respect to the compact-open topology on $\U_\omega^-$. Consequently, $\U_\omega^-=\Hist(\mathcal M)$ is compact.

\begin{definition}\label{def:gs}
A map $\Psi\in\Cspace(\mathcal M;\R^d)$ is a \defterm{generalized synchronization} (GS) map if
\begin{equation}\label{eq:gs-graph}
 \Flow^{u_z}_{0,t}(\Psi(z))=\Psi(\varphi^t z)
 \qquad \text{for all } z\in\mathcal M \text{ and } t\ge0,
\end{equation}
meaning that its graph is forward invariant under the coupled dynamics $(z,\xi)\mapsto(\varphi^t z,\Flow^{u_z}_{0,t}(\xi))$. A GS map $\Psi$ is \defterm{attracting} on a nonempty set $\mathcal B\subset\R^d$ if
\begin{equation}\label{eq:gs-forward}
 \lim_{t\to\infty}\|\Flow^{u_z}_{0,t}(\xi)-\Psi(\varphi^t z)\|=0
 \qquad \text{for all } z\in\mathcal M \text{ and } \xi\in\mathcal B,
\end{equation}
and \defterm{uniformly attracting} on $\mathcal B$ if the convergence in \eqref{eq:gs-forward} is uniform over $z\in\mathcal M$ and $\xi\in\mathcal B$, i.e.,
\begin{equation}\label{eq:gs-forward-unif}
 \lim_{t\to\infty}\sup_{z\in\mathcal M}\sup_{\xi\in\mathcal B}
 \|\Flow^{u_z}_{0,t}(\xi)-\Psi(\varphi^t z)\|=0.
\end{equation}
\end{definition}

Following \cite{ctesnGSGrigoryevaHartOrtega2021,Hart2024}, Definition~\ref{def:gs} only requires continuity of $\Psi$ and the invariance relation \eqref{eq:gs-graph}; attraction is treated separately.

\subsection{Relation with echo states and attraction}

We first show that the bounded-past ESP on $\U_\omega^-$ yields a unique GS map whenever $\StateMap_f$ is continuous on $\U_\omega^-$. By Proposition~\ref{prop:esp-fmp}, Lemma~\ref{lem:consistency}, and the compactness of $\U_\omega^-$, this continuity is equivalent to the uniform bound \eqref{eq:uniform-state-bound} on $\U_\omega^-$.

\begin{proposition}[Synchronization from the selected state]
\label{prop:gs}
Suppose that \eqref{eq:general-reservoir} has the bounded-past ESP on $\U_\omega^-$ and that $\StateMap_f$ is continuous on $\U_\omega^-$. Then there is a unique GS map, given by
\begin{equation}\label{eq:gs-selected-state}
 \Psi(z)=\StateMap_f(\Hist(z))=x^{\Hist(z)}(0)\qquad \text{for all }z\in\mathcal M.
\end{equation}
If, in addition, the reservoir satisfies the exponential incremental stability bound \eqref{eq:exponential-incremental} on $\U_\omega$, then
\begin{equation}\label{eq:gs-attraction}
 \|\Flow^{u_z}_{0,t}(\xi)-\Psi(\varphi^t z)\|
 \le Ke^{-\lambda t}\|\xi-\Psi(z)\|
 \qquad \text{for all } z\in\mathcal M,\ \xi\in\R^d,\ t\ge0.
\end{equation}
In particular, $\Psi$ is uniformly attracting on every nonempty bounded set $\mathcal B\subset\R^d$.
\end{proposition}

\begin{proof}
Continuity of $\Hist$ and $\StateMap_f$ gives continuity of $\Psi$. For any $z\in\mathcal M$ and $t\in\R$, we have $(u_z)_t=\Hist(\varphi^t z)$. By Lemma~\ref{lem:consistency}, the complete selected solution $x_z(t)\coloneqq\StateMap_f((u_z)_t)$ solves \eqref{eq:general-reservoir} for $u_z$. In particular, $x_z(0)=\Psi(z)$ and $x_z(t)=\Psi(\varphi^t z)$. Uniqueness of solutions to the initial-value problem proves \eqref{eq:gs-graph}. To show uniqueness, let $G:\mathcal M\to\R^d$ be another continuous map satisfying \eqref{eq:gs-graph}. For each $z\in\mathcal M$ and $s\in\R$, applying \eqref{eq:gs-graph} to $\varphi^s z$ and shifting time shows that $t\mapsto G(\varphi^t z)$ solves $\dot x=f(x,u_z)$ on $[s,\infty)$, and hence on all of $\R$. It is bounded because $\mathcal M$ is compact, so its restriction to $\Rminus$ must be the unique bounded past solution for $\Hist(z)$. Evaluating at $t=0$ yields $G(z)=\Psi(z)$. Finally, applying \eqref{eq:exponential-incremental} with $s=0$ to the solutions starting from $\xi$ and $\Psi(z)$ yields \eqref{eq:gs-attraction}. Since $\Psi(\mathcal M)$ is bounded, the right-hand side of \eqref{eq:gs-attraction} tends to zero uniformly over $z\in\mathcal M$ and $\xi$ in any bounded set.
\end{proof}

\begin{remark}[Infinitesimal invariance equation]
\label{rem:gs-invariance}
When $\mathcal M$ is a compact smooth manifold and $\varphi^t$ is generated by a $\Conespace$ vector field $V$ on $\mathcal M$ (so that $\diff\varphi^t z/\diff t=V(\varphi^t z)$), a map $\Psi\in\Conespace(\mathcal M;\R^d)$ satisfies the invariance identity \eqref{eq:gs-graph} if and only if it solves the first-order PDE
\begin{equation}\label{eq:gs-invariance-pde}
 D\Psi(z)V(z)=f\left(\Psi(z),\omega(z)\right)
 \qquad \text{for all } z\in\mathcal M.
\end{equation}
Indeed, differentiating \eqref{eq:gs-graph} at $t=0$ gives \eqref{eq:gs-invariance-pde}. Conversely, if \eqref{eq:gs-invariance-pde} holds, then, by the chain rule, $t\mapsto\Psi(\varphi^t z)$ solves $\dot x=f(x,u_z)$ with initial condition $\Psi(z)$, and \eqref{eq:gs-graph} follows by uniqueness. Equation \eqref{eq:gs-invariance-pde} is precisely the PDE underlying KKL observers \cite{KazantzisKravaris1998,AndrieuPraly2006}.
\end{remark}

%Note that \eqref{eq:gs-invariance-pde} characterizes invariance of the graph rather than attraction (e.g. $\Psi\equiv0$ solves \eqref{eq:gs-invariance-pde} for $\dot x=x$ without being attracting), whereas \eqref{eq:gs-graph} remains valid without differentiability.

\begin{remark}[Pullback attraction for individual histories]
Suppose that each $u_-\in\U_\omega^-$ admits a pullback-attracting solution $x^{u_-}$ on $\Rminus$, and set $\Psi(z)\coloneqq x^{\Hist(z)}(0)$. For any $t\le0$, the shifted solution $r\in\Rminus\mapsto x^{\Hist(z)}(t+r)$ is pullback attracting for $\Hist(\varphi^t z)$. By uniqueness,
\begin{equation*}
 x^{\Hist(z)}(t)=\Psi(\varphi^t z)
 \qquad \text{for all } z\in\mathcal M \text{ and } t\le0.
\end{equation*}
If $\Psi$ is continuous, compactness of $\mathcal M$ gives a common bound on these solutions. As noted after Definition~\ref{def:pullback}, a bounded pullback-attracting solution is the unique bounded past solution. Hence the reservoir has the bounded-past ESP on $\U_\omega^-$, and $\Psi=\StateMap_f\circ\Hist$ is the unique GS map.
\end{remark}

To relate forward attraction of $\Psi$ to pullback attraction (Definition~\ref{def:pullback}), write $z_{-T}\coloneqq\varphi^{-T}z$ for $T\ge0$. Since $u_z(t-T)=u_{z_{-T}}(t)$, shifting the time origin gives
\begin{equation}\label{eq:gs-time-shift}
 \Flow^{u_z}_{-T,0}(\xi)
 =\Flow^{u_{z_{-T}}}_{0,T}(\xi)
 \qquad \text{for all } z\in\mathcal M,\ \xi\in\R^d,\text{ and } T\ge0.
\end{equation}
Because $z\mapsto z_{-T}$ is a bijection of $\mathcal M$, \eqref{eq:gs-time-shift} makes uniform forward attraction equivalent to uniform pullback attraction.

\begin{proposition}[Uniform forward and pullback attraction]
\label{prop:gs-pullback}
Let $\Psi:\mathcal M\to\R^d$ be a GS map and let $\mathcal B\subset\R^d$ be nonempty. Then $\Psi$ is uniformly attracting on $\mathcal B$ in the sense of \eqref{eq:gs-forward-unif} if and only if
\begin{equation}\label{eq:gs-uniform-pullback}
 \lim_{T\to\infty}\sup_{z\in\mathcal M}\sup_{\xi\in\mathcal B}
 \|\Flow^{u_z}_{-T,0}(\xi)-\Psi(z)\|=0.
\end{equation}
At most one GS map can satisfy \eqref{eq:gs-uniform-pullback}, and if \eqref{eq:gs-uniform-pullback} holds for every nonempty bounded $\mathcal B\subset\R^d$, then the reservoir has the bounded-past ESP on $\U_\omega^-$ with $x^{\Hist(z)}(t)=\Psi(\varphi^t z)$ for all $t\le0$ and $\Psi=\StateMap_f\circ\Hist$.
\end{proposition}
\begin{proof}
Setting $w=z_{-T}$ in \eqref{eq:gs-time-shift} yields
\begin{equation*}
 \sup_{z\in\mathcal M}\sup_{\xi\in\mathcal B}
 \|\Flow^{u_z}_{-T,0}(\xi)-\Psi(z)\|
 =
 \sup_{w\in\mathcal M}\sup_{\xi\in\mathcal B}
 \|\Flow^{u_w}_{0,T}(\xi)-\Psi(\varphi^T w)\|,
\end{equation*}
proving the equivalence. If two GS maps satisfy \eqref{eq:gs-uniform-pullback} on $\mathcal B$, their values at each $z\in\mathcal M$ are limits of $\Flow^{u_z}_{-T,0}(\xi)$ for any fixed $\xi\in\mathcal B$, so they coincide.

Finally, suppose \eqref{eq:gs-uniform-pullback} holds for every nonempty bounded $\mathcal B\subset\R^d$. By \eqref{eq:gs-graph} (as in the proof of Proposition~\ref{prop:gs}) and compactness of $\mathcal M$, $t\mapsto\Psi(\varphi^t z)$ is a bounded past solution for $\Hist(z)$. If $y\in\Cbspace(\Rminus;\R^d)$ is any bounded past solution for $\Hist(z)$, applying \eqref{eq:gs-uniform-pullback} to $\mathcal B=y(\Rminus)$ gives 
\begin{equation*}
 y(0)=\Flow^{\Hist(z)}_{-T,0}(y(-T))=\Flow^{u_z}_{-T,0}(y(-T))\to\Psi(z)
 \qquad \text{as } T\to\infty.
\end{equation*}
Thus $y(0)=\Psi(z)$, and uniqueness of solutions gives $y(t)=\Psi(\varphi^t z)$ for all $t\le0$.
\end{proof}

\begin{comment}
    Suppose now that each $\Hist(z)$ admits a pullback-attracting solution $x^{\Hist(z)}$ on $\Rminus$, and set $\Psi(z)\coloneqq x^{\Hist(z)}(0)$. Uniqueness and time-shift invariance give $x^{\Hist(z)}(t)=\Psi(\varphi^t z)$ for all $t\le0$. Pullback attraction for each $z\in\mathcal M$ does not guarantee that $\Psi$ is continuous or that $x^{\Hist(z)}$ is bounded (cf.\ Example~\ref{ex:forgetting-unbounded}). However, if $\Psi$ is continuous, compactness of $\mathcal M$ makes $x^{\Hist(z)}$ bounded, recovering the bounded-past ESP on $\Hist(\mathcal M)$.

Radial dissipativity or a uniformly absorbing ball supplies the
trajectory bounds needed to go from the bounded-past ESP to uniform
attraction. Since $\Hist(\mathcal M)$ is compact,
Proposition~\ref{prop:compact-uniform-attraction} and
Remark~\ref{rem:absorbing-balls} give pullback attraction uniformly
over the source histories and bounded sets of initial states.
Proposition~\ref{prop:gs-pullback} gives the corresponding uniform
forward attraction.
\end{comment}

Under radial dissipativity or uniform absorption, the bounded-past ESP also implies uniform attraction on every nonempty bounded set of initial states.

\begin{corollary}[Synchronization and dissipativity]
\label{cor:dissipative-gs}
Assume that \eqref{eq:radial-dissipativity} holds for every $v\in\omega(\mathcal M)$, with $R_*=c_0/\kappa$, or that \eqref{eq:uniform-absorption} holds on $\U_\omega$ with radius $R_*$. Then the reservoir has the bounded-past ESP on $\U_\omega^-$ if and only if it admits a GS map $\Psi:\mathcal M\to\R^d$ that is uniformly attracting on every nonempty bounded set $\mathcal B\subset\R^d$. When this holds, $\Psi=\StateMap_f\circ\Hist$ is the unique GS map, satisfies $\sup_{z\in\mathcal M}\|\Psi(z)\|\le R_*$, and obeys both \eqref{eq:gs-forward-unif} and \eqref{eq:gs-uniform-pullback} for every nonempty bounded $\mathcal B\subset\R^d$.
\end{corollary}

\begin{proof}
If a GS map is uniformly attracting on every nonempty bounded set, then it satisfies \eqref{eq:gs-uniform-pullback} and hence yields the bounded-past ESP on $\U_\omega^-$ by Proposition~\ref{prop:gs-pullback}. Conversely, suppose that the bounded-past ESP holds on $\U_\omega^-$. Under either \eqref{eq:radial-dissipativity} or \eqref{eq:uniform-absorption}, every bounded past solution remains in the closed ball of radius $R_*$ by Theorem~\ref{thm:dissipative-pullback} and Remark~\ref{rem:absorbing-balls}. Thus $\sup_{u_-\in\U_\omega^-}\sup_{t\le0}\|x^{u_-}(t)\|\le R_*$, ensuring that $\StateMap_f$ is continuous on $\U_\omega^-$ by Proposition~\ref{prop:esp-fmp}. The selected states therefore define a unique GS map $\Psi=\StateMap_f\circ\Hist$ by Proposition~\ref{prop:gs}, with $\sup_{z\in\mathcal M}\|\Psi(z)\|\le R_*$. It remains to show that $\Psi$ is uniformly attracting. Since $\U_\omega$ is shift invariant and $\U_\omega^-=\Hist(\mathcal M)$ is compact, Proposition~\ref{prop:compact-uniform-attraction} and its extension in Remark~\ref{rem:absorbing-balls} ensure that \eqref{eq:uniform-pullback-histories} holds on $\U_\omega^-$ for every $R>0$. Given any nonempty bounded $\mathcal B\subset\R^d$, choosing $R>0$ with $\mathcal B\subset\{\xi\in\R^d:\|\xi\|\le R\}$ and using $\Psi(z)=\StateMap_f(\Hist(z))$ yields \eqref{eq:gs-uniform-pullback}, which is equivalent to \eqref{eq:gs-forward-unif} by Proposition~\ref{prop:gs-pullback}.
\end{proof}

For instance, recall from Section~\ref{sec:ctrnn} that a CTRNN of the form \eqref{eq:general-ctrnn} with bounded activation $\sigma$ satisfies \eqref{eq:radial-dissipativity} with $\kappa=\alpha$ and $c_0=\sqrt{d}\,\|\sigma\|_\infty$.

\begin{remark}[Comparison with discrete time]
In discrete time, the link between the ESP on observation-driven inputs and generalized synchronization has been studied under local state contractivity in \cite{ctesnGSGrigoryevaHartOrtega2021}, while the relations among the ESP, the FMP, and pullback/forward attraction without contraction rely on compactness of the state- and input-sequence spaces in the product topology \cite{OrtegaRossmannek2026Echoes}. Corollary~\ref{cor:dissipative-gs} provides a continuous-time counterpart on $\R^d$. Radial dissipativity \eqref{eq:radial-dissipativity} or uniform absorption \eqref{eq:uniform-absorption} replaces compactness of the state space, while compactness of $\U_\omega^-$, together with \eqref{eq:gs-time-shift}, yields the equivalence between the bounded-past ESP and uniform forward attraction of the GS map without requiring contraction.
\end{remark}

%\begin{proof}
%If a GS map is uniformly attracting on every bounded set, Proposition~\ref{prop:gs-pullback} gives the bounded-past ESP on $\Hist(\mathcal M)$. Conversely, assume the bounded-past ESP on the compact, shift-invariant space $\Hist(\mathcal M)$. Theorem~\ref{thm:dissipative-pullback} bounds the selected states by $c_0/\kappa$, Proposition~\ref{prop:esp-fmp} makes $\StateMap_f$ continuous on $\Hist(\mathcal M)$, and Proposition~\ref{prop:gs} yields the unique GS map $\Psi=\StateMap_f\circ\Hist$. Applying Theorem~\ref{prop:compact-uniform-attraction} to $\Hist(\mathcal M)$ establishes \eqref{eq:gs-uniform-pullback}, which is equivalent to \eqref{eq:gs-uniform-attraction} by Proposition~\ref{prop:gs-pullback}. The CTRNN case follows from Proposition~\ref{prop:ctrnn-pullback}.
%\end{proof}

\subsection{Observability and embeddings}\label{sec:gs-embedding}

A continuous GS map $\Psi:\mathcal M\to\R^d$ permits continuous recovery of the observed state precisely when it is a homeomorphism onto $\Psi(\mathcal M)$ with the subspace topology inherited from $\R^d$. For a smooth manifold $\mathcal M$, a \defterm{$\Conespace$ embedding} is an injective $\Conespace$ immersion that is a homeomorphism onto its image in this topology. Since $\mathcal M$ is compact and $\R^d$ is Hausdorff, every continuous injection on $\mathcal M$ is a homeomorphism onto its image. Thus, for a $\Conespace$ map, it suffices to check that $\Psi$ is injective and that $D\Psi(z)$ is injective at every $z\in\mathcal M$.

%A GS map $\Psi\in\Cspace(\mathcal M;\R^d)$ allows us to recover the source state continuously from the synchronized reservoir state exactly when $\Psi$ is injective because then, by compactness of $\mathcal M$, %injectivity implies that $\Psi^{-1}:\Psi(\mathcal M)\to\mathcal M$ is continuous (so it becomes a homeomorphism onto its image. When $\mathcal M$ is a smooth manifold, we say that $\Psi$ is a \defterm{$\Conespace$ embedding} if it is injective, of class~$\Conespace$, and its differential $D\Psi(z):\Tang_z\mathcal M\to\R^d$ is injective at every $z\in\mathcal M$.

%Whereas synchronization expresses the reservoir state as a function of the source state $z$, reconstructing $z$ online from the driven reservoir requires $\Psi$ to be injective. Since $\mathcal M$ is compact, a continuous injective GS map $\Psi:\mathcal M\to\R^d$ is a \defterm{topological embedding}, meaning that $\Psi^{-1}:\Psi(\mathcal M)\to\mathcal M$ is continuous. When $\mathcal M$ is a smooth manifold, $\Psi$ is a \defterm{$\Conespace$ embedding} if it is injective, of class $\Conespace$, and its differential $D\Psi(z):\Tang_z\mathcal M\to\R^d$ is injective at every $z\in\mathcal M$. 

From here to the end of Section~\ref{sec:sync}, let $\mathcal M$ be a nonempty compact smooth $n$-dimensional manifold without boundary equipped with a Riemannian metric, and let $\varphi^t$ be the flow generated by a $\mathcal C^2$ vector field $V$ on $\mathcal M$. We specify the regularity of the observation map $\omega$ in each result. By compactness, there exist constants $K\ge1$ and $\beta\ge0$ such that %controlling the backward expansion of the flow:
\begin{equation}\label{eq:inverse-source-growth}
 \|D\varphi^{-t}\|_\infty\le K e^{\beta t}\qquad \text{for all } t\ge0.
\end{equation}
We equip $\Conespace(\mathcal M;\R^d)$ with the norm $\|h\|_{\Conespace}\coloneqq\|h\|_\infty+\|Dh\|_\infty$. 

The remainder of this subsection proceeds in four steps. First, Example~\ref{ex:gs-nonsmooth} shows why the bounded-past ESP alone does not ensure $\Conespace$ regularity or stability of $\Psi$. Second, we introduce two observability conditions (Definition~\ref{def:observability}) and prove that a contraction rate $\lambda>\beta$ yields $\Conespace$ regularity, $\Conespace$ continuous dependence on $(f,\omega)$, and necessity of observability (Proposition~\ref{prop:gs-c1-stability}), while Example~\ref{ex:noncontracting-embedding} shows that contraction is essential for such necessity. Third, we construct generic diagonal linear embeddings (Lemma~\ref{lem:diagonal-embedding}) and transfer them to contracting CTRNNs, characterizing when such embeddings exist (Theorem~\ref{thm:gs-embedding}). Finally, we derive a quantitative state-reconstruction bound (Proposition~\ref{prop:gs-reconstruction}) and connect these open-loop embeddings to autonomous closed-loop forecasting (Remark~\ref{rem:closed-loop}).

%To construct $\Conespace$ embeddings for CTRNNs of the form \eqref{eq:general-ctrnn}, we first need conditions ensuring that $\Psi_f$ is $\Conespace$ and depends continuously on $f$ in the $\Conespace$ topology. As the next example shows, neither the FMP nor injectivity of $\Hist$ suffices for differentiability, and closeness of reservoir vector fields in $\Conespace$ does not generally imply closeness of their GS maps in $\Conespace$.}

\begin{example}[Loss of $\Conespace$ regularity at vanishing contraction]\label{ex:gs-nonsmooth}
Let $\mathcal M=\mathbb S^1$ with $\varphi^t=\id_{\mathbb S^1}$, so \eqref{eq:inverse-source-growth} holds with $\beta=0$, and $\omega(\theta)=(\cos\theta,\sin\theta)^\top$. Then each $\theta\in\mathbb S^1$ generates the constant input $u_\theta(t)\equiv(\cos\theta,\sin\theta)^\top$ and $\Hist$ is injective. Let this flow--observation pair drive the CTRNN
\begin{equation*}
 \dot x(t)=f_0\left(x(t),u_\theta(t)\right),\qquad\text{where }f_0(x,v)=-x+\tanh(x+v_2)\quad\text{for }v=(v_1,v_2)^\top.
\end{equation*}
By Example~\ref{ex:nonexponential}, this reservoir has the bounded-past ESP and the FMP. Because $u_\theta$ is constant, the selected response is the unique equilibrium $\Psi$ satisfying $\Psi(\theta)=\tanh(\Psi(\theta)+\sin\theta)$, i.e.,
\begin{equation*}
 \sin\theta=\operatorname{arctanh}(\Psi(\theta))-\Psi(\theta)=\frac13\Psi(\theta)^3+O(\Psi(\theta)^5).
\end{equation*}
Consequently, $\Psi(\theta)\sim\sqrt[3]{3\theta}$ as $\theta\to0$, so $\Psi$ is continuous but not differentiable at $\theta=0$, despite the FMP and the injectivity of $\Hist$. Moreover, for $\eps>0$, the perturbed field $f_\eps(x,v)=f_0(x,v)-\eps x$ satisfies \eqref{eq:one-sided-contraction} with rate $\eps>\beta$. Its GS map $\Psi_\eps(\theta)$ satisfies the equilibrium equation
\begin{equation}\label{eq:eq.eq}
 (1+\eps)\Psi_\eps(\theta)=\tanh(\Psi_\eps(\theta)+\sin\theta).
\end{equation}
Since $\partial_x[(1+\eps)x-\tanh(x+\sin\theta)]=1+\eps-\operatorname{sech}^2(x+\sin\theta)\ge\eps$, the implicit function theorem ensures that $\Psi_\eps$ is smooth. Moreover, $\Psi_\eps(0)=0$, and differentiating \eqref{eq:eq.eq} at $\theta=0$ gives $(1+\eps)\Psi_\eps'(0)=\Psi_\eps'(0)+1$, so that $\Psi_\eps'(0)=1/\eps$. Consequently,
\begin{equation*}
 \|\Psi_\eps-\Psi_{\eps/2}\|_{\Conespace}\ge |\Psi_\eps'(0)-\Psi_{\eps/2}'(0)|=\frac{1}{\eps}\to\infty\qquad\text{as }\eps\downarrow0,
\end{equation*}
even though $\|f_\eps-f_{\eps/2}\|_{\Conespace}\to0$ on bounded state--input sets. Thus, even among contracting reservoirs, small perturbations of the vector field can produce arbitrarily large changes in the $\Conespace$ norm of the GS map when the contraction rates approach zero.
\end{example}

Before establishing $\Conespace$ regularity under a contraction rate $\lambda>\beta$, we introduce two observability conditions. As we will show, they are necessary for any such contracting reservoir to~yield a $\Conespace$ embedding, and moreover characterize when an embedding by a contracting CTRNN exists.

\begin{definition}\label{def:observability}
The pair $(\varphi,\omega)$ is:
\begin{enumerate}[label=\textup{(\roman*)},leftmargin=2em]
    \item \defterm{backward distinguishable} if distinct observed states generate distinct input histories (equivalently, $\Hist$ is injective):
    \begin{equation}\label{eq:past-distinguishability}
     z\ne z'\implies \exists s\ge0\colon\ \omega(\varphi^{-s}z)\ne\omega(\varphi^{-s}z')\qquad \text{for all } z,z'\in\mathcal M;
    \end{equation}
    \item \defterm{backward infinitesimally distinguishable} if $\omega\in\Conespace(\mathcal M;\R^m)$ and every nonzero tangent vector affects some past observation to first order:
    \begin{equation}\label{eq:past-infinitesimal-distinguishability}
     0\ne v\in \Tang_z\mathcal M\implies \exists s\ge0\colon\ D\left(\omega\circ\varphi^{-s}\right)(z)v\ne0\qquad \text{for all } z\in\mathcal M.
    \end{equation}
\end{enumerate}
\end{definition}

\begin{remark}[Finite-horizon observability Gramian]
Let us define the unit tangent bundle 
\begin{equation}\label{eq:unit.tg.bund}
 \mathsf S(\Tang\mathcal M)\coloneqq\{(z,v)\in\Tang\mathcal M:\|v\|_z=1\}.
\end{equation}
For $\omega\in\Conespace(\mathcal M;\R^m)$ and $T>0$, define the \defterm{finite-horizon observability Gramian} as the self-adjoint operator $G_T(z):\Tang_z\mathcal M\to\Tang_z\mathcal M$ given by its quadratic form,
\begin{equation*}
 \langle v,G_T(z)v\rangle_z=\int_0^T\|D(\omega\circ\varphi^{-s})(z)v\|^2\dd s\qquad \text{for all } v\in\Tang_z\mathcal M.
\end{equation*}
Backward infinitesimal distinguishability is equivalent to uniform positive definiteness of $G_T$:% on~$\mathcal M$:
\begin{equation*}
 \eqref{eq:past-infinitesimal-distinguishability}\quad\Longleftrightarrow\quad \exists T,c>0\colon\quad \langle v,G_T(z)v\rangle_z\ge c\|v\|_z^2\qquad\text{for all }(z,v)\in\Tang\mathcal M.
\end{equation*}
In particular, \eqref{eq:past-infinitesimal-distinguishability} is open under $\Conespace$ perturbations of the vector field $V$ and observation $\omega$. Indeed, under \eqref{eq:past-infinitesimal-distinguishability}, continuity of the integrand yields for each $(z,v)\in\mathsf S(\Tang\mathcal M)$ a horizon $T>0$ with $\langle v,G_T(z)v\rangle_z>0$. By compactness of $\mathsf S(\Tang\mathcal M)$ and monotonicity of $G_T$ in $T$, there exist $T,c>0$ for which $\langle v,G_T(z)v\rangle_z\ge c$ on $\mathsf S(\Tang\mathcal M)$. The converse is immediate. Finally, the uniform lower bound persists under small $\Conespace$ perturbations of $(V,\omega)$ by continuous dependence of the backward flow and its derivative.

%Indeed, by compactness of $\mathsf S(\Tang\mathcal M)$, continuity of the integrand, and monotonicity of $G_T$ in $T$, \eqref{eq:past-infinitesimal-distinguishability} yields $T,c>0$ for which $\langle v,G_T(z)v\rangle_z\ge c$ on $\mathsf S(\Tang\mathcal M)$. The converse is immediate. Finally, the uniform lower bound persists under small $\Conespace$ perturbations of $(V,\omega)$ by continuous dependence of the backward flow and its derivative on $[0,T]$.
\end{remark}

Motivated by Example~\ref{ex:gs-nonsmooth}, we show that a contraction rate $\lambda>\beta$ ensures $\Conespace$ regularity of the GS map, while a common such rate ensures its continuous dependence on $(f,\omega)$ in the $\Conespace$ topology. We also establish the necessity of both observability conditions for $\Conespace$ embeddings.

\begin{proposition}[Differentiability, continuity, and necessity of observability]\label{prop:gs-c1-stability}
Fix $\lambda>\beta$, with $\beta$ as in \eqref{eq:inverse-source-growth}. Let $f\in\Conespace(\R^d\times\R^m;\R^d)$ and $\omega\in\Conespace(\mathcal M;\R^m)$ be such that \eqref{eq:one-sided-contraction} holds with rate $\lambda$ for all $v\in\omega(\mathcal M)$. Then the unique GS map $\Psi=\StateMap_f\circ\Hist$ belongs to $\Conespace(\mathcal M;\R^d)$. Writing $x_z(t)=\Psi(\varphi^t z)$ for its associated trajectory, we have
\begin{equation}\label{eq:gs-derivative}
 D\Psi(z)=\int_0^\infty \Gamma_z(0,-s)\,D_uf\left(x_z(-s),u_z(-s)\right)D\left(\omega\circ\varphi^{-s}\right)(z)\dd s\qquad \text{for all } z\in\mathcal M,
\end{equation}
where $\Gamma_z(t,s)$ denotes the transition matrix of $\dot\zeta=D_xf(x_z(t),u_z(t))\zeta$. Moreover:
\begin{enumerate}[label=\textup{(\roman*)},leftmargin=2em]
\item Writing $\Psi_{f,\omega}$ for the GS map of a pair $(f,\omega)$, the assignment $(f,\omega)\mapsto\Psi_{f,\omega}$ is continuous into $\Conespace(\mathcal M;\R^d)$ among pairs $(f,\omega)$ satisfying \eqref{eq:one-sided-contraction} with this fixed rate $\lambda$ for all $v\in\omega(\mathcal M)$, when $f$ varies in the $\Conespace$ compact-open topology on $\Conespace(\R^d\times\R^m;\R^d)$ and $\omega$ varies in $\Conespace(\mathcal M;\R^m)$.

\item If $\Psi$ is a $\Conespace$ embedding, then $(\varphi,\omega)$ satisfies \eqref{eq:past-distinguishability} and \eqref{eq:past-infinitesimal-distinguishability}.
\end{enumerate}
\end{proposition}

\begin{proof}
We approximate $\Psi$ by finite-horizon maps $\Psi_T$ initialized at zero at time $-T$ and show that $\Psi_T\to\Psi$ in $\Conespace(\mathcal M;\R^d)$ as $T\to\infty$. The proof of Proposition~\ref{prop:contraction} only uses \eqref{eq:one-sided-contraction} at input values attained by the signals. Hence its conclusions hold on $\U_\omega$, with state bound
\begin{equation*}
 R\coloneqq\lambda^{-1}\sup_{v\in\omega(\mathcal M)}\|f(0,v)\|.
\end{equation*}
By Proposition~\ref{prop:gs}, the reservoir has a unique GS map $\Psi=\StateMap_f\circ\Hist$, where $x_z(t)=\Psi(\varphi^t z)$ is the unique bounded solution driven by $u_z$. For $T>0$, let $x_{z,T}:[-T,0]\to\R^d$ solve
\begin{equation*}
 \dot x_{z,T}(t)=f(x_{z,T}(t),u_z(t)),\qquad x_{z,T}(-T)=0.
\end{equation*}
By the bounds obtained in the proof of Proposition~\ref{prop:contraction}, we have, for all $-T\le t\le0$,
\begin{equation*}
 \|x_{z,T}(t)\|\le R\left(1-e^{-\lambda(t+T)}\right)\le R,\qquad \|x_{z,T}(t)-x_z(t)\|\le Re^{-\lambda(t+T)}.
\end{equation*}
Thus $\Psi_T(z)\coloneqq x_{z,T}(0)$ converges uniformly to $\Psi$ on $\mathcal M$ as $T\to\infty$. For each fixed $T>0$, the map $(t,x,z)\mapsto f(x,\omega(\varphi^t z))$ is continuous, with jointly continuous partial derivatives with respect to $x$ and $z$. By the $\Conespace$ dependence of ODE solutions on parameters, applied in local coordinates on $\mathcal M$, we deduce that $\Psi_T$ is $\Conespace$ and $J_{z,T}(t)\coloneqq D_z x_{z,T}(t)$ satisfies
\begin{equation*}
 \dot J_{z,T}(t)=D_xf\left(x_{z,T}(t),u_z(t)\right)J_{z,T}(t)+D_uf\left(x_{z,T}(t),u_z(t)\right)D(\omega\circ\varphi^t)(z),\qquad J_{z,T}(-T)=0.
\end{equation*}
Letting $\Gamma_{z,T}(t,s)$ denote the transition matrix of $\dot\zeta=D_xf(x_{z,T}(t),u_z(t))\zeta$, it follows that
\begin{equation}\label{eq:DpsifT}
 D\Psi_T(z)=J_{z,T}(0)=\int_0^T \Gamma_{z,T}(0,-s)\,D_uf(x_{z,T}(-s),u_z(-s))D(\omega\circ\varphi^{-s})(z)\dd s.
\end{equation}
Since \eqref{eq:one-sided-contraction} implies $D_xf(x,v)+D_xf(x,v)^\top\preceq -2\lambda I_d$ for all $x\in\R^d$ and $v\in\omega(\mathcal M)$, both transition matrices satisfy
\begin{equation*}
 \|\Gamma_{z,T}(0,-s)\|\le e^{-\lambda s} \quad \text{for all } s\in[0,T],
 \qquad\text{and}\qquad
 \|\Gamma_z(0,-s)\|\le e^{-\lambda s} \quad \text{for all } s\ge0.
\end{equation*}
Moreover, the chain rule and \eqref{eq:inverse-source-growth} yield
\begin{equation*}
 \|D(\omega\circ\varphi^{-s})(z)\|\le K\|D\omega\|_\infty e^{\beta s}
 \qquad \text{for all } s\ge0.
\end{equation*}
Since $D_uf$ is bounded on $\{x:\|x\|\le R\}\times\omega(\mathcal M)$, the integrand in \eqref{eq:DpsifT} is bounded by $Ce^{-(\lambda-\beta)s}$ for some $C>0$ independent of $z$ and $T$. This bound is integrable on $[0,\infty)$ since $\lambda>\beta$. For any fixed $H>0$ and $T>H$, the bound $\|x_{z,T}(-s)-x_z(-s)\|\le Re^{-\lambda(T-H)}$ on $[0,H]$ gives uniform convergence of the trajectories on this interval. By uniform continuity of $D_xf$ and $D_uf$ on the compact state--input set above and Gronwall's inequality, the transition matrices and hence the integrand in \eqref{eq:DpsifT} converge uniformly on $\mathcal M\times[0,H]$ to those in \eqref{eq:gs-derivative}. Splitting the integrals at $H$, using the common integrable bound, and letting $T\to\infty$ and then $H\to\infty$ shows that $D\Psi_T$ converges uniformly on $\mathcal M$ to the right-hand side of \eqref{eq:gs-derivative}. Since $\Psi_T\to\Psi$ uniformly as well, we obtain $\Psi\in\Conespace(\mathcal M;\R^d)$ with differential given by \eqref{eq:gs-derivative}.

For \textup{(i)}, suppose that $f_j\to f$ in the $\Conespace$ compact-open topology and $\omega_j\to\omega$ in $\Conespace(\mathcal M;\R^m)$, with common contraction rate $\lambda>\beta$. Since the observation images lie in a common bounded set and $f_j\to f$ uniformly on bounded sets, the state bound at the beginning of the proof gives a common bound $R$ on all selected responses (enlarging $R$ if necessary). Comparing the selected trajectories as in the proof of Proposition~\ref{prop:contraction}, using \eqref{eq:one-sided-contraction} for $f_j$ at the input $\omega_j(\varphi^t z)$ and letting the initial time tend to $-\infty$, gives
\begin{equation*}
 \|\Psi_{f_j,\omega_j}-\Psi_{f,\omega}\|_\infty\le \lambda^{-1}\sup_{\|x\|\le R,\,z\in\mathcal M}\|f_j(x,\omega_j(z))-f(x,\omega(z))\|\to0.
\end{equation*}
Thus the selected trajectories converge uniformly over $z\in\mathcal M$ and $t\in\R$. By $\Conespace$ convergence of $f_j$ and $\omega_j$, the coefficients of the variational equations converge uniformly on compact time intervals, and so do their transition matrices by Gronwall's inequality. Consequently, the integrands in \eqref{eq:gs-derivative} converge uniformly on $\mathcal M\times[0,H]$ for every $H>0$ and share an integrable bound $Ce^{-(\lambda-\beta)s}$. The same integral splitting argument as above yields $\|D\Psi_{f_j,\omega_j}-D\Psi_{f,\omega}\|_\infty\to0$, which proves convergence in $\Conespace$.

For \textup{(ii)}, suppose that $\Psi=\StateMap_f\circ\Hist$ is a $\Conespace$ embedding. Injectivity of $\Psi$ immediately gives \eqref{eq:past-distinguishability}. If \eqref{eq:past-infinitesimal-distinguishability} failed, there would exist $z\in\mathcal M$ and $0\ne v\in\Tang_z\mathcal M$ such that $D(\omega\circ\varphi^{-s})(z)v=0$ for all $s\ge0$. Then \eqref{eq:gs-derivative} would give $D\Psi(z)v=0$, contradicting that $\Psi$ is an immersion.
\end{proof}

\begin{example}[An embedding without infinitesimal distinguishability]\label{ex:noncontracting-embedding}
Without the contraction hypothesis of Proposition~\ref{prop:gs-c1-stability}, condition \eqref{eq:past-infinitesimal-distinguishability} need not hold even when the GS map is a smooth embedding. Consider $\mathcal M=\mathbb S^1$ with $\varphi^t=\id_{\mathbb S^1}$ and observation $\omega(\theta)=(\cos^3\theta,\sin^3\theta)^\top$. Since $D\omega(0)=0$, condition \eqref{eq:past-infinitesimal-distinguishability} fails. Let this flow--observation pair drive the forward-complete reservoir $\dot x=-x^3+u$ in $\R^2$, where the cube is taken componentwise. This reservoir does not satisfy \eqref{eq:one-sided-contraction} for any $\lambda>0$, since $D_xf(0,v)=0$. For each input $u_\theta\equiv\omega(\theta)$, the unique equilibrium is given by the componentwise cube root of $\omega(\theta)$. In each scalar component, any nonconstant solution moves monotonically away from its equilibrium in backward time. If such a solution were bounded on $\Rminus$, its backward limit would have to be another equilibrium, contradicting uniqueness. Hence the reservoir has the bounded-past ESP on $\U_\omega^-$, and its GS map is 
\begin{equation*}
 \Psi(\theta)=\left(\sqrt[3]{\cos^3\theta},\sqrt[3]{\sin^3\theta}\right)^\top=(\cos\theta,\sin\theta)^\top.
\end{equation*}
\end{example}

We now characterize when a contracting CTRNN of dimension $d\ge2n+1$ can embed $\mathcal M$. We first construct an embedding using a diagonal linear reservoir, with one exponential filter per coordinate. To ensure $\mathcal C^2$ regularity of the resulting filters, we take decay rates above $2\beta$ to dominate the second-order backward growth from Lemma~\ref{lem:backward-observation-growth}.

\begin{lemma}[Generic diagonal filters for fixed observation]\label{lem:diagonal-embedding}
Fix $d\ge2n+1$ and $\omega\in\mathcal C^2(\mathcal M;\R^m)$ satisfying \eqref{eq:past-distinguishability} and \eqref{eq:past-infinitesimal-distinguishability}, and let $\beta$ be as in \eqref{eq:inverse-source-growth}. For each $\theta=((a_j,b_j))_{j=1}^d\in((2\beta,\infty)\times\R^m)^d$, the linear reservoir
\begin{equation*}
 \dot y(t)=-D_\theta y(t)+E_\theta u(t)\qquad \text{with}\quad D_\theta\coloneqq\operatorname{diag}(a_1,\ldots,a_d)\quad\text{and}\quad E_\theta\coloneqq\begin{bmatrix}b_1&\cdots&b_d\end{bmatrix}^\top
\end{equation*}
has the GS map
\begin{equation}\label{eq:diagonal-gs}
 \Psi_\theta(z)=\left(\int_0^\infty e^{-a_js}b_j^\top\omega(\varphi^{-s}z)\dd s\right)_{j=1}^d\qquad \text{for all } z\in\mathcal M.
\end{equation}
Moreover, the parameters for which $\Psi_\theta$ is a $\mathcal C^2$ embedding form an open dense set of full Lebesgue measure in $((2\beta,\infty)\times\R^m)^d$.
\end{lemma}

\begin{comment}
    \begin{equation}\label{eq:inverse-source-growth-c2}
 \|\nabla D\varphi^{-s}\|_\infty\le K_2(1+s)e^{2\beta s}\qquad \text{for all } s\ge0.
\end{equation}
Indeed, for integers $k\ge1$, iterating
the second-order chain rule gives
\begin{align*}
 \|\nabla D((\varphi^{-1})^k)\|_\infty
 &\le \|\nabla DF\|_\infty
 \sum_{i=0}^{k-1}\|DF^{k-1-i}\|_\infty\|DF^i\|_\infty^2 \\
 &\le K^3\|\nabla DF\|_\infty
 \sum_{i=0}^{k-1}e^{\beta(k-1+i)}
 \le K^3\|\nabla DF\|_\infty k e^{2\beta k}.
\end{align*}
Writing $s=k+r$ with $r\in[0,1)$ and applying the chain rule to
$\varphi^{-s}=\varphi^{-r}\circ F^k$ gives
\eqref{eq:inverse-source-growth-c2}, since the first two derivatives
of $\varphi^{-r}$ are uniformly bounded for $r\in[0,1]$.
Consequently, for every $\omega\in\mathcal C^2(\mathcal M;\R^m)$,
\begin{equation}\label{eq:observation-growth-c2}
 \|\omega\circ\varphi^{-s}\|_{\mathcal C^2}
 \le C\|\omega\|_{\mathcal C^2}(1+s)e^{2\beta s},
 \qquad \text{for all }s\ge0,
\end{equation}
by the chain rule and \eqref{eq:inverse-source-growth}, with $C$
independent of $\omega$ and $s$. 
The selection argument below requires 
$(z,v)\mapsto DT(z)v$ to be $\Conespace$. Estimate
\eqref{eq:observation-growth-c2} controls the two derivatives of $T$
needed for this step when the filters have decay rates above $2\beta$.
\end{comment}

\begin{proof}
Set $\Theta=(2\beta,\infty)\times\R^m$. For $(a,b)\in\Theta$, variation of constants gives the GS map of the scalar filter $\dot y=-ay+b^\top u$ as
\begin{equation*}
 \Psi_{(a,b)}(z)=\int_0^\infty e^{-as}b^\top\omega(\varphi^{-s}z)\dd s\qquad \text{for all } z\in\mathcal M.
\end{equation*}
Applying this formula coordinatewise gives \eqref{eq:diagonal-gs}. By Lemma~\ref{lem:backward-observation-growth}, the scalar GS map depends real-analytically on $(a,b)$ with values in $\mathcal C^2(\mathcal M;\R)$.
For distinct pairs $(z,z')$ and unit tangents $(z,v)\in\mathsf S(\Tang\mathcal M)$, respectively, define the tests
\begin{equation*}
 F_{(z,z')}\left(a,b\right)=\Psi_{(a,b)}(z)-\Psi_{(a,b)}(z'),\qquad F_{(z,v)}\left(a,b\right)=D\Psi_{(a,b)}(z)v.
\end{equation*}
For any fixed pair or tangent, the corresponding test has the form $\int_0^\infty e^{-as}b^\top h(s)\dd s$, where $h(s)$ is $\omega(\varphi^{-s}z)-\omega(\varphi^{-s}z')$ or $D(\omega\circ\varphi^{-s})(z)v$. In the first case, $\|h(s)\|\le 2\|\omega\|_\infty$. In the second, $\|h(s)\|\le K\|D\omega\|_\infty e^{\beta s}$ by \eqref{eq:inverse-source-growth} and $\|v\|_z=1$. If the test vanished for all $(a,b)\in\Theta$, continuity of $h$ and uniqueness of the Laplace transform would give $b^\top h\equiv0$ for every $b\in\R^m$. Thus $h\equiv0$, contradicting \eqref{eq:past-distinguishability} or \eqref{eq:past-infinitesimal-distinguishability}, respectively. The spaces of distinct pairs and unit tangents have dimensions $2n$ and $2n-1$, respectively, with no test $F_{(z,v)}$ needed when $n=0$. The $\mathcal C^2$-valued analyticity implies that the two tests are real-analytic in $(a,b)$ and that all their parameter derivatives are jointly $\Conespace$. Since $d\ge2n+1$, Lemma~\ref{lem:analytic-zero-avoidance} gives a full-measure set of tuples for which $\Psi_\theta$ separates all distinct pairs and has injective differential everywhere. This gives a $\mathcal C^2$ embedding by compactness of $\mathcal M$. Since $\Psi_\theta\in\mathcal C^2(\mathcal M;\R^d)$ for every $\theta$, being a $\mathcal C^2$ embedding is equivalent to being a $\Conespace$ embedding; continuity of $\theta\mapsto\Psi_\theta$ in $\Conespace$ and openness of $\Conespace$ embeddings therefore give openness of the parameter set, while full measure gives density.
\end{proof}

We now transfer the linear embedding of Lemma~\ref{lem:diagonal-embedding} to a CTRNN of the same dimension.

\begin{theorem}[$\Conespace$ embeddings by contracting CTRNNs]\label{thm:gs-embedding}
Fix $\omega\in\mathcal C^2(\mathcal M;\R^m)$ and $d\ge2n+1$, and let $\beta$ be as in \eqref{eq:inverse-source-growth}. Let $\sigma\in\Conespace(\R)$ be $1$-Lipschitz with $\sigma(0)=0$ and $\sigma'(0)=1$. The following are equivalent:
\begin{enumerate}[label=\textup{(\roman*)},leftmargin=2em]
    \item The flow--observation pair $(\varphi,\omega)$ satisfies \eqref{eq:past-distinguishability} and \eqref{eq:past-infinitesimal-distinguishability}.
    \item There exist $\alpha>0$, $A\in\R^{d\times d}$, and $B\in\R^{d\times m}$ such that the CTRNN
    \begin{equation}\label{eq:embedding-reservoir}
        \dot x(t)=-\alpha x(t)+\sigma(Ax(t)+Bu(t))
    \end{equation}
    is contracting with rate $\lambda=\alpha-\|A\|>\beta$ and its unique GS map $\Psi$ is a $\Conespace$ embedding.
\end{enumerate}
Whenever \textup{(ii)} holds, the CTRNN has the bounded-past ESP and the FMP on every $\UM$, and $\Psi$ satisfies \eqref{eq:gs-attraction} with $K=1$. At fixed leak rate $\alpha$, there are open neighborhoods of $\omega$ in $\Conespace(\mathcal M;\R^m)$ and of $(A,B,0)$ in $\R^{d\times d}\times\R^{d\times m}\times\R^d$ such that, for any $\omega'$ and $(A',B',b')$ in the respective neighborhoods, the GS map of \eqref{eq:general-ctrnn} is a $\Conespace$ embedding and $\alpha-\|A'\|>\beta$.
\end{theorem}

\begin{proof}
If the CTRNN in \textup{(ii)} exists, the $1$-Lipschitz property of $\sigma$ and $\alpha-\|A\|>\beta$ ensure that \eqref{eq:one-sided-contraction} holds with rate $\lambda=\alpha-\|A\|>\beta$, so Proposition~\ref{prop:gs-c1-stability}\textup{(ii)} gives \textup{(i)}. Conversely, take a diagonal reservoir $\dot y=-Dy+Eu$ from Lemma~\ref{lem:diagonal-embedding}, with $D=\operatorname{diag}(a_1,\ldots,a_d)$, such that the GS map $\Psi_0$ is a $\Conespace$ embedding. We transfer this embedding to a contracting reservoir of the form \eqref{eq:embedding-reservoir} by small-amplitude linearization. Choose $\alpha>\max_j a_j$ and set $A=\alpha I_d-D$, so that $\alpha-\|A\|=\min_j a_j>\beta$. For $\eta>0$, consider $\dot x=-\alpha x+\sigma(Ax+\eta Eu)$ and write $x=\eta y$. Then
\begin{equation*}
 \dot y(t)=-\alpha y(t)+\eta^{-1}\sigma\left(\eta\left(Ay(t)+Eu(t)\right)\right).
\end{equation*}
Write $g_\eta$ for its vector field and $g_0(y,v)=-Dy+Ev$ for the linear vector field. Because $\sigma$ is $1$-Lipschitz, the fields $g_\eta$ satisfy \eqref{eq:one-sided-contraction} with the common rate $\lambda=\alpha-\|A\|>\beta$. Since $\sigma\in\Conespace(\R)$ with $\sigma(0)=0$ and $\sigma'(0)=1$, the maps $r\mapsto\eta^{-1}\sigma(\eta r)$ converge to the identity in $\Conespace$ on bounded intervals. Hence $g_\eta\to g_0$ in the $\Conespace$ compact-open topology as $\eta\downarrow0$. By Proposition~\ref{prop:gs-c1-stability}\textup{(i)}, the GS map $\Psi_\eta$ of $g_\eta$ converges to $\Psi_0$ in $\Conespace$. Since $\Conespace$ embeddings form an open subset of $\Conespace(\mathcal M;\R^d)$ for $\mathcal M$ compact, $\Psi_\eta$ is a $\Conespace$ embedding for all sufficiently small $\eta>0$. Fix such an $\eta$ and set $B\coloneqq\eta E$. The GS map of \eqref{eq:embedding-reservoir} is then $\Psi=\eta\Psi_\eta$, which is also a $\Conespace$ embedding. This proves \textup{(ii)}.

Finally, for the biased family \eqref{eq:general-ctrnn}, the map $x\mapsto\sigma(A'x+B'v+b')$ is $\|A'\|$-Lipschitz for every $v\in\R^m$. Hence, whenever $\alpha-\|A'\|>0$, the vector field satisfies \eqref{eq:one-sided-contraction} for all $\|v\|\le M$ with rate $\alpha-\|A'\|$. Applied to the reservoir in \eqref{eq:embedding-reservoir}, Proposition~\ref{prop:contraction} gives the bounded-past ESP and the FMP on each $\UM$, and Proposition~\ref{prop:gs} gives \eqref{eq:gs-attraction} with $K=1$.

Fix $\lambda_0\in(\beta,\alpha-\|A\|)$. For nearby $(A',B',b')$, \eqref{eq:one-sided-contraction} holds with the common rate $\lambda_0$ for all $v\in\R^m$, and in particular on $\omega'(\mathcal M)$ for each nearby $\omega'$. At fixed $\alpha$, the vector field depends continuously on $(A',B',b')$ in the $\Conespace$ compact-open topology because $\sigma\in\Conespace$. Joint continuity from Proposition~\ref{prop:gs-c1-stability}\textup{(i)} and openness of embeddings give the stated product neighborhood.
\end{proof}

\begin{remark}[General activations]\label{rem:embedding-extensions}
The construction extends to any nonconstant, globally Lipschitz $\sigma\in\Conespace(\R)$ attaining $|\sigma'(r_*)|=\Lip(\sigma)$ at some $r_*$. Setting $a=\sigma'(r_*)$, apply Theorem~\ref{thm:gs-embedding} to $\widetilde\sigma(s)=\sigma(r_*+s/a)-\sigma(r_*)$ and, denoting its state by $y$, set $x=y+x_*$ with $x_*=(\sigma(r_*)/\alpha)\mathbf 1_d$. The resulting network has weights $A/a$ and $B/a$ and bias $b=r_*\mathbf 1_d-(A/a)x_*$ in \eqref{eq:general-ctrnn}. Translation preserves both the embedding and the contraction rate $\alpha-\Lip(\sigma)\|A/a\|=\alpha-\|A\|$.
\end{remark}

Since the inverse of a $\Conespace$ embedding is Lipschitz on its image, we can bound the error in reconstructing the observed state from an approximate reservoir state in terms of the reservoir initialization and measurement errors.

%\begin{remark}[General activations]\label{rem:embedding-extensions}
%The normalization $\sigma(0)=0$ and $\sigma'(0)=1$ in Theorem~\ref{thm:gs-embedding} is only used to linearize the network around the origin, and readily extends to any globally Lipschitz $\sigma\in\Conespace(\R)$ such that $|\sigma'(r_*)|=\Lip(\sigma)>0$ at some  $r_*\in\R$. Centering and rescaling $\sigma$ around $r_*$ reduces it to the normalized case at the cost of introducing a nonzero bias $b$ in \eqref{eq:general-ctrnn}, while boundedness of $\sigma$ is never needed because contraction already supplies a uniform state bound.
%\end{remark}

%A $\Conespace$ embedding also gives a quantitative bound on reconstruction error in terms of the initialization and measurement errors of the reservoir, using the fact that its inverse is Lipschitz on its image.

\begin{proposition}[Quantitative state reconstruction]\label{prop:gs-reconstruction}
Suppose that $\mathcal M$ is connected with Riemannian distance $d_{\mathcal M}$, and let $\Psi:\mathcal M\to\R^d$ be a $\Conespace$ embedding GS map satisfying \eqref{eq:gs-attraction} with constants $K\ge1$ and $\lambda>0$. Denote by $L_\Psi$ the Lipschitz constant of $\Psi^{-1}$ on $\Psi(\mathcal M)$. Then, for every $z\in\mathcal M$, $\xi\in\R^d$, $t\ge0$, and any $r\in\R^d$, there exists $\widehat z\in\argmin_{a\in\mathcal M}\|r-\Psi(a)\|$, and every such $\widehat z$ satisfies
\begin{equation}\label{eq:quant.recons}
 d_{\mathcal M}(\widehat z,\varphi^t z)\le 2L_\Psi\left(Ke^{-\lambda t}\|\xi-\Psi(z)\|+\|r-\Flow^{u_z}_{0,t}(\xi)\|\right).
\end{equation}
\end{proposition}

\begin{proof}
Continuity of $a\mapsto\|r-\Psi(a)\|$ and compactness of $\mathcal M$ guarantee the existence of a minimizer $\widehat z\in\argmin_{a\in\mathcal M}\|r-\Psi(a)\|$. By the Lipschitz continuity of $\Psi^{-1}$, the triangle inequality, and the fact that $\widehat z$ is a minimizer, we have
\begin{align*}
 d_{\mathcal M}(\widehat z,\varphi^t z)
 &\le L_\Psi\|\Psi(\widehat z)-\Psi(\varphi^t z)\|\le L_\Psi\left(\|\Psi(\widehat z)-r\|+\|r-\Psi(\varphi^t z)\|\right)\le 2L_\Psi\|r-\Psi(\varphi^t z)\|\\
 &\le 2L_\Psi\left(\|r-\Flow^{u_z}_{0,t}(\xi)\|+\|\Flow^{u_z}_{0,t}(\xi)-\Psi(\varphi^t z)\|\right).
\end{align*}
Applying \eqref{eq:gs-attraction} to the last term yields \eqref{eq:quant.recons}.
\end{proof}

In the construction of Theorem~\ref{thm:gs-embedding}, the GS map of \eqref{eq:embedding-reservoir} is $\Psi=\eta\Psi_\eta$, where $\Psi_\eta$ is the $\Conespace$ embedding in rescaled coordinates. Consequently, $L_\Psi=\eta^{-1}\Lip(\Psi_\eta^{-1})$, so for a fixed absolute measurement error $\Vert{}r-\Flow^{u_z}_{0,t}(\xi)\Vert{}$, the corresponding coefficient in \eqref{eq:quant.recons} is $\eta^{-1}$ times its value in rescaled coordinates. Thus, choosing a small input gain $\eta$ preserves the embedding but makes state reconstruction more sensitive to measurement noise.

\begin{remark}[Autonomous forecasting in closed loop]\label{rem:closed-loop}
Our embedding results concern the open-loop (listening) phase, in which the reservoir is driven by $u_z(t)=\omega(\varphi^t z)$. When $f$ and $\omega$ are $\Conespace$ and a $\Conespace$ embedding GS map $\Psi:\mathcal M\to\R^d$ is available, the map $\omega\circ\Psi^{-1}$ extends to a $\Conespace$ readout $h:\R^d\to\R^m$ satisfying $h(\Psi(z))=\omega(z)$ for all $z\in\mathcal M$. Feeding this readout back as the reservoir input produces the autonomous closed-loop system
\begin{equation}\label{eq:closed-loop}
 \dot x(t)=f\left(x(t),h(x(t))\right).
\end{equation}
By \eqref{eq:gs-invariance-pde} and $h\circ\Psi=\omega$, the curve $t\mapsto\Psi(\varphi^t z)$ solves \eqref{eq:closed-loop} for every $z\in\mathcal M$. Thus $\Psi(\mathcal M)$ is invariant under \eqref{eq:closed-loop}, on which $\Psi$ yields a $\Conespace$ conjugacy with $\varphi^t$ (cf.\ \cite{GrigoryevaHartOrtega2023,Hart2024}). In particular, initializing \eqref{eq:closed-loop} at $\Psi(z)$ recovers the entire observation trajectory $t\mapsto h(\Psi(\varphi^t z))=\omega(\varphi^t z)$. However, contraction of the driven reservoir alone does not guarantee that solutions of \eqref{eq:closed-loop} started near $\Psi(\mathcal M)$ remain close to it, since the linearization of \eqref{eq:closed-loop} is altered by the feedback term $D_uf\,Dh$, which can destabilize directions off $\Psi(\mathcal M)$.

In practice, $h$ is replaced by a trained readout $\widehat h$, so each output error feeds back into subsequent reservoir states. In discrete time, finite-horizon point-forecast errors are bounded in terms of the one-step approximation error and the top Lyapunov exponent of the learned closed-loop map in \cite{GrigoryevaLouwOrtega2025}, while long-time errors in the forecast output law are shown in \cite{LouwOrtega2026} to vanish as $\widehat h\to h$ in $\Conespace$ under strong structural stability of the exact map and suitable mixing or attraction and initial-law hypotheses. For a complementary open-loop approximation of $\omega$ by an affine readout using a separately chosen universal reservoir, see Remark~\ref{rem:source-approximation}.
\end{remark}

\subsection{Generic embeddings for fixed reservoirs}
\label{sec:generic-embeddings}

Theorem~\ref{thm:gs-embedding} constructs a reservoir for a given observation. Here we ask when a reservoir can be fixed before the observation is chosen. We first relate backward observability to finite delay coordinates. The sampling times may depend on the observation and need not be equally spaced.

%Theorem~\ref{thm:gs-embedding} selects the reservoir parameters after the observation map is fixed. Before asking whether this order can be reversed, we establish a finite-delay characterization of  \eqref{eq:past-distinguishability}--\eqref{eq:past-infinitesimal-distinguishability}, which connects our formulation of observability with Takens' delay-coordinate reconstruction.

\begin{proposition}[Finite-delay characterization of observability]\label{prop:finite-sampling}
A map $\omega\in\Conespace(\mathcal M;\R^m)$ satisfies \eqref{eq:past-distinguishability} and \eqref{eq:past-infinitesimal-distinguishability} if and only if there exist finitely many times $s_1,\ldots,s_N\ge0$ such that
\begin{equation*}
 z\in\mathcal M\longmapsto\left(\omega(\varphi^{-s_1}z),\ldots,\omega(\varphi^{-s_N}z)\right)\in\R^{mN}
\end{equation*}
is a $\Conespace$ embedding. Moreover, the set of $\omega\in\Conespace(\mathcal M;\R^m)$ satisfying \eqref{eq:past-distinguishability}--\eqref{eq:past-infinitesimal-distinguishability} is open in $\Conespace(\mathcal M;\R^m)$.
\end{proposition}

\begin{proof}
The reverse implication is immediate. For the forward implication, assume \eqref{eq:past-distinguishability} and \eqref{eq:past-infinitesimal-distinguishability}. For each $s\ge0$, define the open set
\begin{equation*}
 O_s\coloneqq\{(z,v)\in\mathsf S(\Tang\mathcal M):D(\omega\circ\varphi^{-s})(z)v\ne0\}.
\end{equation*}
Condition \eqref{eq:past-infinitesimal-distinguishability} ensures that $\{O_s\}_{s\ge0}$ covers $\mathsf S(\Tang\mathcal M)$, which is compact by compactness of $\mathcal M$. Hence there exist finitely many times $s_1,\ldots,s_r\ge0$ such that $\bigcup_{i=1}^r O_{s_i}=\mathsf S(\Tang\mathcal M)$. The map
\begin{equation*}
 H_0(z)\coloneqq\left(\omega(\varphi^{-s_1}z),\ldots,\omega(\varphi^{-s_r}z)\right)
\end{equation*}
is therefore a $\Conespace$ immersion, since for every $v\in\Tang_z\mathcal M\setminus\{0\}$ at least one component of $DH_0(z)v$ is nonzero. As an immersion, $H_0$ is locally injective. Thus, each $z\in\mathcal M$ has an open neighborhood $W_z$ on which $H_0$ is injective, and
\begin{equation*}
 W\coloneqq\bigcup_{z\in\mathcal M}(W_z\times W_z)
\end{equation*}
is an open neighborhood of the diagonal in $\mathcal M\times\mathcal M$ on which $H_0$ separates all distinct pairs. For each $(z,z')\in(\mathcal M\times\mathcal M)\setminus W$, condition \eqref{eq:past-distinguishability} yields a time $s\ge0$ such that $\omega(\varphi^{-s}z)\ne\omega(\varphi^{-s}z')$, and this inequality persists on an open neighborhood of $(z,z')$. Since $(\mathcal M\times\mathcal M)\setminus W$ is compact, finitely many such neighborhoods suffice to cover it, yielding additional times $s_{r+1},\ldots,s_N\ge0$. The resulting map
\begin{equation*}
 H(z)\coloneqq\left(\omega(\varphi^{-s_1}z),\ldots,\omega(\varphi^{-s_N}z)\right)
\end{equation*}
is an injective $\Conespace$ immersion, and hence a $\Conespace$ embedding by compactness of $\mathcal M$. Finally, for fixed times $s_1,\ldots,s_N$, the map $\omega\mapsto H$ is continuous in the $\Conespace$ topology. Since $\Conespace$ embeddings of a compact manifold form an open subset of $\Conespace(\mathcal M;\R^{mN})$, every observation map sufficiently close to $\omega$ also yields an embedding with the same sampling times. By the reverse implication, such maps satisfy both observability conditions, proving the openness claim.
\end{proof}

For diagonal filters, Lemma~\ref{lem:diagonal-embedding} allows us to reverse the order of selection whenever observability is dense.

\begin{corollary}[Fixed diagonal filters for generic observations]\label{cor:fixed-diagonal-generic}
Suppose that the observations satisfying \eqref{eq:past-distinguishability} and \eqref{eq:past-infinitesimal-distinguishability} are dense in $\mathcal C^2(\mathcal M;\R^m)$, let $d\ge2n+1$, and $\beta$ be as in \eqref{eq:inverse-source-growth}. Then there is a set of full Lebesgue measure in $((2\beta,\infty)\times\R^m)^d$ such that, for each tuple in this set and $k\in\{1,2\}$, the observation maps for which \eqref{eq:diagonal-gs} is a $\mathcal C^k$ embedding form an open dense subset of $\mathcal C^k(\mathcal M;\R^m)$.
\end{corollary}

\begin{proof}
By separability of $\mathcal C^2(\mathcal M;\R^m)$, choose a countable dense family of observations satisfying \eqref{eq:past-distinguishability}--\eqref{eq:past-infinitesimal-distinguishability}. For each member of the family, Lemma~\ref{lem:diagonal-embedding} gives an open set of filter tuples of full Lebesgue measure. Their intersection is residual and has full measure. For each tuple in this intersection, the set of observations for which \eqref{eq:diagonal-gs} is a $\mathcal C^k$ embedding contains the chosen family, which is dense in both $\mathcal C^2(\mathcal M;\R^m)$ and $\Conespace(\mathcal M;\R^m)$. For fixed filter parameters, \eqref{eq:diagonal-gs} depends continuously on the observation in $\Conespace$ by \eqref{eq:inverse-source-growth}, and is $\mathcal C^2$ for $\mathcal C^2$ observations by Lemma~\ref{lem:backward-observation-growth}. Openness of $\Conespace$ embeddings gives the claim in both topologies.
\end{proof}

Thus, drawing the filter parameters from any absolutely continuous distribution on $((2\beta,\infty)\times\R^m)^d$ yields, almost surely, a diagonal linear reservoir that embeds $\mathcal M$ for generic observations. However, Corollary~\ref{cor:fixed-diagonal-generic} assumes density of observability rather than establishing it, and does not tell us whether a given, non-random reservoir has this property. We therefore turn next to general prescribed linear reservoirs, which admit an explicit algebraic criterion for generic embeddings and, as a consequence, establish density of observability itself. To handle the equilibria of the flow, we impose the following spectral condition.

\begin{assumption}\label{ass:equilibria}
For the vector field $V$ generating the observed flow $\varphi$, the equilibrium set 
\begin{equation}\label{eq:eq.set}
\mathcal E\coloneqq\{p\in\mathcal M:V(p)=0\}    
\end{equation}
is finite, and $DV(p)$ has $n$ distinct complex eigenvalues for each $p\in\mathcal E$.
\end{assumption}

%In the spirit of Takens' theorem \cite{Takens1981}, we now study whether a fixed linear reservoir yields an embedding for an open dense set of observation maps. Besides sufficiently fast contraction, our result relies on a Kalman reachability condition and the following spectral assumption at the equilibria of the source system.

This assumption is vacuous when $V$ has no equilibria and imposes no restriction on nonconstant periodic orbits. For a linear reservoir $\dot x=Ax+Bu$, with $A\in\R^{d\times d}$ and $B\in\R^{d\times m}$, define the \defterm{reachable subspace} by
\begin{equation}\label{eq:reach.sub}
 \mathcal K(A,B)\coloneqq\operatorname{Im}\begin{bmatrix}B&AB&\cdots&A^{d-1}B\end{bmatrix}\subseteq\R^d.
\end{equation}
By virtue of the Cayley--Hamilton theorem, $\mathcal K(A,B)$ is the smallest $A$-invariant subspace containing $\operatorname{Im}B$. Let $\operatorname{spec}(A)\subseteq\mathbb C$ denote the set of eigenvalues of $A$, and write
\begin{equation}\label{eq:LambdaA}
 \Lambda(A)\coloneqq\max_{\nu\in\operatorname{spec}(A)}\operatorname{Re}\nu.
\end{equation}
If $\Lambda(A)<0$ (i.e., $A$ is Hurwitz), then for every $0<\lambda<-\Lambda(A)$ there exists $C_\lambda\ge1$ such that
\begin{equation}\label{eq:linear-decay}
 \|e^{As}\|\le C_\lambda e^{-\lambda s}\qquad\text{for all }s\ge0,
\end{equation}
since the strict gap absorbs the polynomial factors from Jordan blocks. By Propositions~\ref{prop:state-affine} and~\ref{prop:gs}, the unique GS map is
\begin{equation}\label{eq:linear-gs}
 \Psi_\omega(z)=\int_0^\infty e^{As}B\omega(\varphi^{-s}z)\dd s\in\mathcal K(A,B)\qquad \text{for all } z\in\mathcal M,
\end{equation}
where the inclusion follows from the $A$-invariance and closedness of $\mathcal K(A,B)$. Let $K\ge1$ and $\beta\ge0$ be as in \eqref{eq:inverse-source-growth}. Whenever $\Lambda(A)<-2\beta$,\footnote{A sufficient condition is $(A+A^\top)/2\preceq-\rho I_d$ for some $\rho>2\beta$, since then $\Lambda(A)\le-\rho$.} we pick $\lambda\in(2\beta,-\Lambda(A))$. By \eqref{eq:inverse-source-growth} and \eqref{eq:linear-decay}, the norm of the differentiated integrand of \eqref{eq:linear-gs} is bounded by $C_\lambda K\|B\|\,\|D\omega\|_\infty e^{-(\lambda-\beta)s}$, so for $\omega\in\Conespace(\mathcal M;\R^m)$ we may differentiate \eqref{eq:linear-gs} directly to obtain
\begin{equation}\label{eq:linear-gs-derivative}
 D\Psi_\omega(z)=\int_0^\infty e^{As}B\,D\left(\omega\circ\varphi^{-s}\right)(z)\dd s\qquad \text{for all } z\in\mathcal M.
\end{equation}
For $\omega\in\mathcal C^2(\mathcal M;\R^m)$, \eqref{eq:linear-decay} and Lemma~\ref{lem:backward-observation-growth} yield $C'>0$, independent of $\omega$ and $s$, such that
\begin{equation*}
 \left\|e^{As}B(\omega\circ\varphi^{-s})\right\|_{\mathcal C^2}
 \le C'\|\omega\|_{\mathcal C^2}(1+s)e^{-(\lambda-2\beta)s}\qquad\text{for all }s\ge0.
\end{equation*}
Since the right-hand side is integrable on $[0,\infty)$, we may also differentiate \eqref{eq:linear-gs} twice. Hence $\omega\mapsto\Psi_\omega$ is a bounded linear operator from $\mathcal C^k(\mathcal M;\R^m)$ to $\mathcal C^k(\mathcal M;\R^d)$ for each $k\in\{1,2\}$.

\begin{comment}
By the Cayley--Hamilton theorem, $\mathcal K(A,B)$ is the smallest $A$-invariant subspace containing $\operatorname{Im}B$. If $(A+A^\top)/2\preceq-\lambda I_d$ for some $\lambda>0$, then $\|e^{As}\|\le e^{-\lambda s}$ for all $s\ge0$, and the unique GS map $\Psi_\omega$ is given by
\begin{equation}\label{eq:linear-gs}
 \Psi_\omega(z)=\int_0^\infty e^{As}B\omega(\varphi^{-s}z)\dd s\in\mathcal K(A,B)\qquad \text{for all } z\in\mathcal M,
\end{equation}
where the inclusion follows from the $A$-invariance of $\mathcal K(A,B)$. If, in addition, $\omega\in\Conespace(\mathcal M;\R^m)$ and $\lambda>\beta$, then $\Psi_\omega$ is $\Conespace$. Taking $\Gamma_z(0,-s)=e^{As}$ and $D_uf=B$ in
\eqref{eq:gs-derivative} gives
\begin{equation}\label{eq:linear-gs-derivative}
 D\Psi_\omega(z)=\int_0^\infty e^{As}B\,D\left(\omega\circ\varphi^{-s}\right)(z)\dd s\qquad \text{for all } z\in\mathcal M.
\end{equation}
Thus $\omega\mapsto\Psi_\omega$ is a bounded linear operator from $\Conespace(\mathcal M;\R^m)$ to $\Conespace(\mathcal M;\R^d)$, and when $\lambda>2\beta$, Lemma~\ref{lem:backward-observation-growth} also gives boundedness from $\mathcal C^2(\mathcal M;\R^m)$ to $\mathcal C^2(\mathcal M;\R^d)$.
\end{comment}

\begin{theorem}[Kalman criterion for generic embeddings by a linear reservoir]\label{thm:kalman-generic}
Under Assumption~\ref{ass:equilibria}, fix a linear reservoir $\dot x=Ax+Bu$, with $A\in\R^{d\times d}$ and $B\in\R^{d\times m}$ satisfying
\begin{equation*}
 \Lambda(A)<-2\beta\qquad\text{and}\qquad \dim\mathcal K(A,B)\ge 2n+1,
\end{equation*}
where $(\Lambda,\beta,\mathcal K)$ are as in \eqref{eq:LambdaA}, \eqref{eq:inverse-source-growth}, and \eqref{eq:reach.sub}. Then, for each $k\in\{1,2\}$, the set of $\omega\in\mathcal C^k(\mathcal M;\R^m)$ for which the GS map $\Psi_\omega$ in \eqref{eq:linear-gs} is a $\mathcal C^k$ embedding is open and dense in $\mathcal C^k(\mathcal M;\R^m)$.
\end{theorem}

%First obtain full reachable rank away from equilibria using the short-orbit perturbations. Then use value and derivative perturbations at the finitely many equilibria. Finally apply the dimension argument to obtain generic separation and immersion.

The full proof of Theorem~\ref{thm:kalman-generic} is deferred to Appendix~\ref{app:technical-lemmas}. By compactness of $\mathcal M$, a map $\Psi_\omega\in\mathcal C^2(\mathcal M;\R^d)$ is an embedding if and only if the linear evaluation maps
\begin{equation}\label{eq:eval-maps}
 L_{(z,z')}\omega\coloneqq\Psi_\omega(z)-\Psi_\omega(z')\quad\text{for }z\ne z',
 \qquad
 L_{(z,v)}\omega\coloneqq D\Psi_\omega(z)v\quad\text{for }(z,v)\in\mathsf S(\Tang\mathcal M)
\end{equation}
satisfy $L_{(z,z')}\omega\ne0$ for all $z\ne z'$ and $L_{(z,v)}\omega\ne0$ on $\mathsf S(\Tang\mathcal M)$. We establish this generically in three steps. First, away from $\mathcal E$, a Cayley--Hamilton combination of delayed copies of a localized perturbation yields variations affecting $\Psi_\omega$ only along an arbitrarily short backward arc, showing that both maps in \eqref{eq:eval-maps} have full rank $\dim\mathcal K(A,B)$. Second, at the finitely many equilibria in $\mathcal E$, independent value and derivative perturbations, combined with Assumption~\ref{ass:equilibria}, yield an open dense set of observations ensuring separation and immersion on $\mathcal E$. Third, since $\dim\mathcal K(A,B)\ge 2n+1$ exceeds the dimensions of the off-equilibrium pair and unit-tangent manifolds, Lemma~\ref{lem:banach-avoidance} yields generic separation and immersion on all of $\mathcal M$.

%We proceed in three steps: (1) show that both tests have full reachable rank, equal to $\dim\mathcal K(A,B)$, away from $\mathcal E$; (2) establish generic separation and immersion at the finitely many equilibria in $\mathcal E$; and (3) combine both via Lemma~\ref{lem:banach-avoidance} to deduce openness and density in $\mathcal C^2(\mathcal M;\R^m)$ and $\Conespace(\mathcal M;\R^m)$.

Theorem~\ref{thm:kalman-generic} requires only Assumption~\ref{ass:equilibria} and imposes no conditions on periodic orbits. This marks a genuine structural difference from discrete-time reservoir embeddings.

\begin{remark}[Periodic-orbit hypotheses in discrete and continuous time]\label{rem:periodic-orbits}
For a discrete-time diffeomorphism $\theta:\mathcal M\to\mathcal M$, the backward orbit of a point $p$ of least period $k$ visits only $k$ distinct points. At the $j$-th return, the observation differential satisfies
\begin{equation*}
 D\left(\omega\circ\theta^{-jk}\right)(p)=D\omega(p)\left(D\left(\theta^{-k}\right)(p)\right)^j
 \qquad \text{for all } j\ge1,
\end{equation*}
so small perturbations of $\omega$ cannot act independently at successive returns to break degeneracies in separation or immersion. The sufficient conditions in \cite[Theorems~3.1 and~4.1]{GrigoryevaHartOrtega2023} therefore assume finitely many periodic orbits and simple spectrum of each linearized return map, and require reservoir dimension $d>\max\{2n,\ell\}$, where $\ell$ is the least common multiple of the periods.

In continuous time, by contrast, the Cayley--Hamilton truncation \eqref{eq:ch-truncation} in the proof of Theorem~\ref{thm:kalman-generic} produces observation perturbations whose effect on $\Psi_\omega$ depends only on an arbitrarily short backward arc. Two distinct points on the same closed orbit admit disjoint such arcs, so we can vary $\Psi_\omega$ at one while fixing it at the other. Variations along and transverse to a regular arc likewise provide the perturbations needed for immersion. Consequently, Theorem~\ref{thm:kalman-generic} imposes no restriction on the number, periods, or return spectra of nonconstant periodic orbits (even continua of periodic orbits are allowed with $d\ge 2n+1$). Only at an equilibrium $p\in\mathcal E$ does the backward arc collapse to a single point, which is where Assumption~\ref{ass:equilibria} is used.
\end{remark}

\begin{remark}[Higher regularity]\label{rem:higher-regularity}
The regularity indices in Theorem~\ref{thm:kalman-generic} reflect our assumption that the vector field $V$ is $\mathcal C^2$: the proof uses two derivatives to ensure that $(z,v)\mapsto D\Psi_\omega(z)v$ is $\Conespace$, and then deduces the conclusion for $k=1$ by density and $\Conespace$ openness. If $V$ is $\mathcal C^r$ for an integer $r>2$, the same $\mathcal C^r$ embedding conclusion holds whenever there exist $C>0$ and $\gamma<-\Lambda(A)$ such that
\begin{equation}\label{eq:bd.higher.reg}
 \|h\circ\varphi^{-s}\|_{\mathcal C^r}\le C e^{\gamma s}\|h\|_{\mathcal C^r}\qquad \text{for all } s\ge0 \text{ and } h\in\mathcal C^r(\mathcal M;\R^m).
\end{equation}
Choose $\max\{2\beta,\gamma\}<\lambda<-\Lambda(A)$ in \eqref{eq:linear-decay}. The resulting integrable bound permits differentiation of \eqref{eq:linear-gs} through order $r$. By density and finite dimensionality of the range, each evaluation map in \eqref{eq:eval-maps} has the same image on $\mathcal C^r(\mathcal M;\R^m)$ as on $\mathcal C^2(\mathcal M;\R^m)$. Hence the same avoidance argument applies in the $\mathcal C^r$ topology.
\end{remark}
%for all $h\in\mathcal C^r(\mathcal M;\R^m)$. This bound permits differentiation of \eqref{eq:linear-gs} through order $r$. The rank tests in the proof retain their ranks on $\mathcal C^r$ because this space is dense in $\mathcal C^2$ and the tests have finite-dimensional targets, so the same avoidance argument applies in the $\mathcal C^r$ topology.

The following diagonal family illustrates how Theorem~\ref{thm:kalman-generic} depends on $\dim\mathcal K(A,B)$ rather than on the reservoir state dimension $d$ alone.

\begin{example}[Role of the state dimension in diagonal reservoirs]\label{ex:diagonal-reachable}
For scalar inputs ($m=1$), consider a linear reservoir with $A=-\operatorname{diag}(a_1,\ldots,a_d)$, where $a_i>2\beta$ are distinct, and $B=(c_1,\ldots,c_d)^\top\in\R^d$. The $i$-th row of $[B\ \ AB\ \ \cdots\ \ A^{d-1}B]$ is $c_i(1,-a_i,\ldots,(-a_i)^{d-1})$. Since the $a_i$ are distinct, any subset of rows of the corresponding Vandermonde matrix is linearly independent, so $\dim\mathcal K(A,B)$ equals the number of nonzero entries $c_i$ of $B$. Under Assumption~\ref{ass:equilibria}, having at least $2n+1$ nonzero entries $c_i$ is thus both necessary and sufficient for the condition $\dim\mathcal K(A,B)\ge 2n+1$ of Theorem~\ref{thm:kalman-generic} to hold, even if $d>2n+1$ and the remaining entries vanish. Conversely, adding coordinates with $c_i=0$ increases $d$ without increasing $\dim\mathcal K(A,B)$.
\end{example}

As a first consequence of Theorem~\ref{thm:kalman-generic}, we establish generic backward observability for the flow--observation pair $(\varphi,\omega)$ itself.

\begin{proposition}[Generic observability]\label{prop:generic-observability}
Suppose that either $m\ge 2n+1$ or Assumption~\ref{ass:equilibria} holds. Then, for $k\in\{1,2\}$, the set of maps satisfying \eqref{eq:past-distinguishability} and \eqref{eq:past-infinitesimal-distinguishability} is open and dense in $\mathcal C^k(\mathcal M;\R^m)$.
\end{proposition}

\begin{proof}
Under Assumption~\ref{ass:equilibria}, take the diagonal reservoir in Example~\ref{ex:diagonal-reachable} with $d=2n+1$ and $c_i=1$ for all $i$, driven by the first component of the observation map. % (equivalently, the first column of its input matrix is $\mathbf 1_d$ and all other columns are zero). 
Theorem~\ref{thm:kalman-generic} yields an open dense set of observations whose linear GS maps are embeddings. Since $A$ is diagonal with $\min_i a_i>2\beta\ge\beta$, the reservoir satisfies \eqref{eq:one-sided-contraction} with rate $\min_i a_i>\beta$, so Proposition~\ref{prop:gs-c1-stability}\textup{(ii)} ensures that each of these observations satisfies \eqref{eq:past-distinguishability} and \eqref{eq:past-infinitesimal-distinguishability}. For $m\ge2n+1$, density follows directly from Whitney's embedding theorem, since a generic observation is itself an embedding, for which both conditions hold at $s=0$. In either case, Proposition~\ref{prop:finite-sampling} gives openness of the entire set in $\Conespace(\mathcal M;\R^m)$ and hence also in $\mathcal C^2(\mathcal M;\R^m)$.
\end{proof}

In particular, Proposition~\ref{prop:generic-observability} supplies the density hypothesis of Corollary~\ref{cor:fixed-diagonal-generic}, even for flows with infinitely many equilibria (such as $\varphi^t=\id_{\mathcal M}$) when $m\ge2n+1$. The next example exhibits an explicit open dense set of observation maps on a flow with no equilibria.

%Proposition~\ref{prop:generic-observability} discharges the density hypothesis of Corollary~\ref{cor:fixed-diagonal-generic}; in particular, when $m\ge2n+1$, Corollary~\ref{cor:fixed-diagonal-generic} applies even to flows with infinitely many equilibria, such as the stationary flow $\varphi^t=\id_{\mathcal M}$. While Proposition~\ref{prop:generic-observability} establishes generic observability abstractly, the next example exhibits an explicit open dense set of observable maps on a flow with no equilibria.

\begin{example}[Observations of translations on the torus]\label{ex:torus-observability}
Let $\mathcal M=\mathbb T^n=(\R/2\pi\mathbb Z)^n$, and let $\varphi^t(z)=z+t\Omega$ with $\Omega\in\R^n$. Suppose that its backward orbits are dense. For $\omega\in\Conespace(\mathbb T^n;\R^m)$, denote its Fourier coefficients by
\begin{equation*}
 \widehat\omega(\ell)\coloneqq(2\pi)^{-n}\int_{[0,2\pi]^n}\omega(z)e^{-i\ell\cdot z}\dd z\qquad \text{for all } \ell\in\mathbb Z^n.
\end{equation*}
A sufficient condition for \eqref{eq:past-distinguishability} and \eqref{eq:past-infinitesimal-distinguishability} is that $\widehat\omega(e_j)\ne0$ for all $j\in[n]$, where $e_1,\ldots,e_n$ are the standard basis vectors of $\mathbb Z^n$. Indeed, if two states with difference $\delta\in\mathbb T^n$ generate the same past observation, density of the backward orbits gives $\omega(\cdot+\delta)=\omega$ on $\mathbb T^n$. Taking the $e_j$-th Fourier coefficient for each $j\in[n]$ yields $e^{i\delta_j}\widehat\omega(e_j)=\widehat\omega(e_j)$, so $\delta=0$ in $\mathbb T^n$. Likewise, since $D\varphi^{-s}=I_n$, if $D(\omega\circ\varphi^{-s})(z)v=0$ for all $s\ge0$, density gives $D\omega(\cdot)v=0$ on $\mathbb T^n$, whose $e_j$-th Fourier coefficient is $iv_j\widehat\omega(e_j)=0$, forcing $v=0$. For each $k\in\{1,2\}$, these conditions define an open dense subset of $\mathcal C^k(\mathbb T^n;\R^m)$, since $\omega\mapsto\widehat\omega(e_j)$ is continuous and nonzero, so its kernel is a closed proper subspace. For a nonzero rotation on $\mathbb S^1$, the criterion reduces to $\widehat\omega(1)\ne0$.
\end{example}

Applying Theorem~\ref{thm:gs-embedding} to the observation maps yields the corresponding nonlinear realization, although here the reservoir parameters may depend on the observation.

\begin{corollary}[Generic observations admitting embedding CTRNNs]\label{cor:generic-ctrnn}
Under the hypotheses of Proposition~\ref{prop:generic-observability}, fix a $1$-Lipschitz activation $\sigma\in\Conespace(\R)$ with $\sigma(0)=0$ and $\sigma'(0)=1$. Every $\mathcal C^2$ observation satisfying \eqref{eq:past-distinguishability} and \eqref{eq:past-infinitesimal-distinguishability} admits a $(2n+1)$-dimensional contracting CTRNN of the form \eqref{eq:embedding-reservoir} with $\alpha-\|A\|>\beta$ and a $\Conespace$ embedding GS map. Moreover, for each $k\in\{1,2\}$, the observations admitting such a CTRNN form an open dense subset of $\mathcal C^k(\mathcal M;\R^m)$.
\end{corollary}

\begin{proof}
The first claim follows from Theorem~\ref{thm:gs-embedding}. By Proposition~\ref{prop:generic-observability}, the $\mathcal C^2$ maps satisfying \eqref{eq:past-distinguishability} and \eqref{eq:past-infinitesimal-distinguishability} are dense in $\mathcal C^2(\mathcal M;\R^m)$ and hence also in $\Conespace(\mathcal M;\R^m)$. For any $\Conespace$ observation admitting such a CTRNN, the same parameters work on a $\Conespace$ neighborhood by Proposition~\ref{prop:gs-c1-stability}\textup{(i)} and openness of embeddings, which proves openness in both topologies. (As in the proof of Theorem~\ref{thm:gs-embedding}, contraction and the embedding persist under small perturbations of the parameters at fixed $\alpha$.)
\end{proof}

We now return to a fixed linear reservoir. A particularly simple choice is a chain of identical scalar filters, in which only the first stage receives the observation, and each subsequent stage receives the output of the previous one:
\begin{align*}
 \dot x_1&=-\alpha x_1+u,\\
 \dot x_j&=-\alpha x_j+x_{j-1},\qquad \text{for }2\le j\le d.
\end{align*}
To write this chain in matrix form, let $Se_j=e_{j+1}$ for $j<d$ and $Se_d=0$. The next result shows that $2n+1$ such stages embed $\mathcal M$ for a generic scalar observation.

\begin{corollary}[A reservoir analogue of Takens' theorem]\label{cor:leaky-shift}
Under Assumption~\ref{ass:equilibria}, let $d\ge2n+1$, and fix $\alpha>2\beta$. Consider the scalar-input reservoir
\begin{equation}\label{eq:leaky-shift}
 \dot x(t)=(-\alpha I_d+S)x(t)+e_1u(t).
\end{equation}
For each $k\in\{1,2\}$, the set of observations $\omega\in\mathcal C^k(\mathcal M;\R)$ whose GS map for \eqref{eq:leaky-shift} is a $\mathcal C^k$ embedding is open and dense in $\mathcal C^k(\mathcal M;\R)$. Moreover, the components of the GS map are
\begin{equation}\label{eq:leaky-shift-moments}
 \left(\Psi_\omega(z)\right)_j=\int_0^\infty e^{-\alpha s}\frac{s^{j-1}}{(j-1)!}\,\omega(\varphi^{-s}z)\dd s\qquad \text{for all } z\in\mathcal M \text{ and } j\in[d].
\end{equation}
\end{corollary}

\begin{proof}
Set $A_0\coloneqq-\alpha I_d+S$. Since $S^d=0$, the only eigenvalue of $A_0$ is $-\alpha$, so $\Lambda(A_0)=-\alpha<-2\beta$. Moreover, because $A_0=-\alpha I_d+S$, a subspace is $A_0$-invariant if and only if it is $S$-invariant, so
\begin{equation*}
 \mathcal K(A_0,e_1)=\mathcal K(S,e_1)=\operatorname{span}\{e_1,Se_1,\ldots,S^{d-1}e_1\}=\R^d.
\end{equation*}
Since $d\ge2n+1$, Theorem~\ref{thm:kalman-generic} yields the embedding assertion. Finally, since $-\alpha I_d$ and $S$ commute and $S^d=0$,
\begin{equation*}
 e^{A_0s}e_1=e^{-\alpha s}e^{Ss}e_1=e^{-\alpha s}\sum_{j=0}^{d-1}\frac{s^j}{j!}e_{j+1},
\end{equation*}
which gives \eqref{eq:leaky-shift-moments} via \eqref{eq:linear-gs}.
\end{proof}

\begin{example}[The GS map of the leaky shift on $\mathbb S^1$]\label{ex:circle-chain}
For the rotation $\varphi^t(\theta)=\theta+\Omega t$ on $\mathcal M=\mathbb S^1$ with $\Omega\ne0$, there are no equilibria and $\|D\varphi^{-t}\|_\infty=1$, so we can take $\beta=0$, and Corollary~\ref{cor:leaky-shift} applies for every $\alpha>0$ with $d=3$. For the observation $\omega(\theta)=\cos\theta$, \eqref{eq:leaky-shift-moments} gives the GS map
\begin{equation*}
 \left(\Psi_\omega(\theta)\right)_j=\operatorname{Re}\left(\frac{e^{i\theta}}{(\alpha+i\Omega)^j}\right)\qquad \text{for all } j\in[d].
\end{equation*}
The first two coordinates already define an embedding of $\mathbb S^1$ as a nondegenerate ellipse, since $(\alpha+i\Omega)^{-1}\notin\R$. Thus, two coordinates suffice for this explicit observation, whereas $d=3$ guarantees an embedding for an open dense set of observations in $\mathcal C^k(\mathbb S^1;\R)$, for each $k\in\{1,2\}$.
\end{example}

\begin{comment}
\begin{example}[Translation flow on a torus]\label{ex:torus-observability}
Let $\mathcal M=\mathbb T^n=(\R/2\pi\mathbb Z)^n$ with $\varphi^t(\theta)=\theta+t\Omega$, where the components of $\Omega\in\R^n$ are rationally independent (for $n=1$, this is a nonzero rotation on $\mathbb S^1$), so every backward orbit is dense in $\mathbb T^n$. For $\omega\in\mathcal C^2(\mathbb T^n;\R)$, define its Fourier coefficients
\begin{equation*}
 \widehat\omega(k)\coloneqq(2\pi)^{-n}\int_{[0,2\pi]^n}\omega(\theta)e^{-ik\cdot\theta}\dd\theta
 \qquad\text{for all } k\in\mathbb Z^n.
\end{equation*}
The condition $\widehat\omega(e_j)\ne0$ for all $j\in[n]$ defines an open dense subset of $\mathcal C^2(\mathbb T^n;\R)$ on which $(\varphi,\omega)$ satisfies \eqref{eq:past-distinguishability} and \eqref{eq:past-infinitesimal-distinguishability}. Indeed, if $\omega(\theta-s\Omega)=\omega(\theta'-s\Omega)$ for all $s\ge0$, density of the backward orbit gives $\omega(\vartheta+\delta)=\omega(\vartheta)$ on $\mathbb T^n$ for $\delta=\theta'-\theta$; taking the $e_j$-th Fourier coefficient yields $e^{i\delta_j}\widehat\omega(e_j)=\widehat\omega(e_j)$, so $\delta=0$ in $\mathbb T^n$. Similarly, since $D\varphi^{-s}=I_n$, if $D\omega(\theta-s\Omega)v=0$ for all $s\ge0$, then $D\omega(\vartheta)v=0$ everywhere on $\mathbb T^n$, whose $e_j$-th Fourier coefficient is $iv_j\widehat\omega(e_j)=0$, forcing $v=0$.
\end{example}

\end{comment}

\begin{remark}[Distributed delays and the role of the leak rate]\label{rem:takens-analogue}
For a scalar observation, the usual delay coordinates are $(\omega(z),\omega(\varphi^{-\tau}z),\ldots,\omega(\varphi^{-2n\tau}z))$, as in Takens' theorem \cite{Takens1981}. In Corollary~\ref{cor:leaky-shift}, the $2n+1$ coordinates are exponentially weighted moments of this past, generated online by a fixed ODE. Multiplying coordinate $j$ by $\alpha^j$ turns its kernel into the gamma density
\begin{equation*}
 g_{\alpha,j}(s)=\frac{\alpha^j s^{j-1}e^{-\alpha s}}{(j-1)!}\qquad \text{for all } s\ge0,
\end{equation*}
with mean $j/\alpha$ and variance $j/\alpha^2$. Thus, successive stages average the input around progressively longer lags. To see the link to point delays, consider a chain of length $(2n+1)q$ with $\alpha=q/\tau$. The kernel of the normalized coordinate at stage $jq$ has mean $j\tau$ and variance $j\tau^2/q$, so it concentrates at $j\tau$ as $q\to\infty$. Still, the embedding conclusion already holds for the finite chain by the Kalman criterion. Finally, a positive leak rate $\alpha>0$ is essential for state selection. Indeed, when $\alpha=0$, adding any constant in $\ker S$ to a bounded response gives another bounded response to the same input.
\end{remark}

\section{Universality of continuous-time recurrent neural networks}\label{sec:universality}

The exponential filters used in Section~\ref{sec:sync} to reconstruct dynamical systems also provide a route for approximating fading-memory filters. Here we work entirely within $\FFM(\U)$, requiring both target filters and approximating reservoirs to have fading memory. By \eqref{eq:fmp-bijection}--\eqref{eq:io-distance}, approximation in $(\FFM(\U),d_{\mathrm{io}})$ is equivalent to uniform approximation of continuous functionals on $\Upast$.

\begin{definition}\label{def:universality}
Let $\U\subseteq\UM$ be nonempty and shift invariant with $\Upast$ compact. We say that a family of fading-memory filters $\mathfrak R\subseteq\FFM(\U)$ is \defterm{universal} in $\FFM(\U)$ if, for every target filter $\Filter_\star\in\FFM(\U)$ and every $\eps>0$, there exists $\Filter\in\mathfrak R$ such that
\begin{equation*}
 d_{\mathrm{io}}(\Filter_\star,\Filter)=\sup_{u_-\in\Upast}\left\|\Func_{\Filter_\star}(u_-)-\Func_{\Filter}(u_-)\right\|<\eps.
\end{equation*}
\end{definition}

Our starting point is the classical approximation of fading-memory filters by stable linear dynamical systems with polynomial readouts \cite[Theorem~2]{BoydChua1985}. The underlying separation argument also forms the basis of universality results for liquid state machines \cite[Theorem~1]{MaassNatschlaegerMarkram2002}. We adapt it to compact input-history spaces using exponential kernels, which allow us to choose a diagonal linear reservoir with any prescribed minimum decay rate $\tau>0$.

\begin{proposition}[Approximation by linear reservoirs with polynomial readouts]\label{prop:boydchua}
Let $\U\subseteq\UM$ be nonempty and shift invariant with $\Upast$ compact, and fix $\tau>0$. For every $\Func\in\Cspace(\Upast;\R^p)$ and every $\eps>0$, there exist $N\ge1$ and a polynomial readout $P:\R^{mN}\to\R^p$ such that the reservoir
\begin{equation}\label{eq:boyd-realization}
 \dot z(t)=-Dz(t)+Eu(t),\qquad y(t)=P(z(t)),
\end{equation}
with $D=\operatorname{diag}(\tau I_m,2\tau I_m,\ldots,N\tau I_m)\in\R^{mN\times mN}$ and $E=[I_m\ \ \cdots\ \ I_m]^\top\in\R^{mN\times m}$, realizes a filter $\Filter_{\mathrm{LP}}\in\FFM(\U)$ given by
\begin{equation*}
 \Filter_{\mathrm{LP}}(u)(t)=P\left(\int_0^\infty e^{-Dr}Eu(t-r)\dd r\right),
\end{equation*}
which satisfies
\begin{equation*}
 d_{\mathrm{io}}(\Filter_{\Func},\Filter_{\mathrm{LP}})=\sup_{u_-\in\Upast}\|\Func(u_-)-\Func_{\Filter_{\mathrm{LP}}}(u_-)\|<\eps.
\end{equation*}
\end{proposition}

\begin{proof}
We apply the Stone--Weierstrass theorem on the compact space $\Upast$ to the unital algebra $\mathcal A$ generated by the linear functionals $\ell_{n,j}:\Upast\to\R$ defined by
\begin{equation}\label{eq:exp-linear-functionals}
 \ell_{n,j}(u_-)\coloneqq\int_0^\infty e^{-n\tau r}u_{-,j}(-r)\dd r\qquad \text{for all } n\ge1 \text{ and } j\in[m].
\end{equation}
Each $\ell_{n,j}$ is continuous on $\Upast$. Indeed, for any $T>0$, uniform convergence on $[-T,0]$ controls the integral over $[0,T]$, while the tail contribution to $|\ell_{n,j}(u_-)-\ell_{n,j}(v_-)|$ over $[T,\infty)$ is uniformly bounded by $2Me^{-n\tau T}/(n\tau)$. Hence $\mathcal A\subseteq\Cspace(\Upast;\R)$. To see that $\mathcal A$ separates points of~$\Upast$, suppose $\ell_{n,j}(u_-)=\ell_{n,j}(v_-)$ for all $n\ge1$ and $j\in[m]$. Fixing $j$ and substituting $x=e^{-\tau r}$ gives
\begin{equation*}
 \int_0^1 x^{n-1}h_j(x)\dd x=0\qquad \text{for all } n\ge1,
\end{equation*}
where $h_j(x)\coloneqq u_{-,j}(\tau^{-1}\log x)-v_{-,j}(\tau^{-1}\log x)$ is bounded and continuous on $(0,1]$. Since polynomials are dense in $L^2(0,1)$, we obtain $h_j=0$ almost everywhere and hence $h_j\equiv0$ by continuity, so $u_{-,j}=v_{-,j}$. Since $j\in[m]$ was arbitrary, $u_-=v_-$. By the Stone--Weierstrass theorem, $\mathcal A$ is dense in $\Cspace(\Upast;\R)$.

Approximating each coordinate of $\Func$ uniformly to within $\eps/\sqrt{p}$ by an element of $\mathcal A$ and choosing a common $N\ge1$ large enough to include all functionals appearing in these $p$ approximations yields a polynomial map $P:\R^{mN}\to\R^p$ such that
\begin{equation*}
 \sup_{u_-\in\Upast}\|\Func(u_-)-P(\ell(u_-))\|<\eps,
\end{equation*}
where $\ell(u_-)\coloneqq\left(\ell_{n,j}(u_-)\right)_{n\in[N],\,j\in[m]}\in\R^{mN}$ is ordered in $N$ blocks of size $m$. By Section~\ref{sec:reservoir-examples}, the linear reservoir \eqref{eq:boyd-realization} has the bounded-past ESP and the FMP on $\U$, with selected response
\begin{equation*}
 z^u(t)=\int_0^\infty e^{-Dr}Eu(t-r)\dd r \qquad \text{for all } u\in\U \text{ and } t\in\R.
\end{equation*}
Thus $\ell(u_-)=z^{u_-}(0)$, so $\Filter_{\mathrm{LP}}\in\FFM(\U)$ and $\Func_{\Filter_{\mathrm{LP}}}(u_-)=P(\ell(u_-))$, completing the proof.
\end{proof}

\begin{remark}[Link with fading-memory signatures]
There is a direct connection between Proposition~\ref{prop:boydchua} and the exponentially fading-memory signature of \cite{AbiJaberSotnikov2025}. Fix $\tau>0$ as in Proposition~\ref{prop:boydchua}. For $u_-\in\Upast$ and each input component $j\in[m]$, take the primitive $X_j(s)\coloneqq\int_0^s u_{-,j}(r)\dd r$ for $s\le0$. At time zero, the first-level fading-memory signature coordinate with decay rate $n\tau$ (for every $n\ge1$) is precisely the linear functional \eqref{eq:exp-linear-functionals} from the proof of Proposition~\ref{prop:boydchua}:
\begin{equation*}
 \int_{-\infty}^0 e^{n\tau s}\dd X_j(s)=\int_0^\infty e^{-n\tau r}u_{-,j}(-r)\dd r=\ell_{n,j}(u_-).
\end{equation*}
Proposition~\ref{prop:boydchua} applies polynomial readouts to these first-level coordinates at several decay rates, whereas signature universality uses higher iterated integrals and the shuffle identity to express products via a linear readout; see also \cite{GrigoryevaLimOrtegaRKHS}.
\end{remark}

In discrete time, universal approximation by ESNs was established in \cite{GrigoryevaOrtega2018}, and later extended to ESNs that retain both the ESP and the FMP in \cite{GononOrtega2021}. Here we prove a continuous-time counterpart by realizing the preceding linear--polynomial approximation within the CTRNN \eqref{eq:general-ctrnn}, while ensuring that the approximating networks satisfy \eqref{eq:one-sided-contraction} with any prescribed rate $\mu>0$.

\begin{theorem}[Universality with a prescribed contraction margin]\label{thm:ctrnn-universality}
Fix a globally Lipschitz, non-affine $\sigma:\R\to\R$ and a contraction rate $\mu>0$. Let $\U\subseteq\UM$ be nonempty and shift invariant with $\Upast$ compact. For every $\Func\in\Cspace(\Upast;\R^p)$ and every $\eps>0$, there exist a state dimension $d\ge1$, a leak rate $\alpha>0$, matrices $A\in\R^{d\times d}$, $B\in\R^{d\times m}$, $C\in\R^{p\times d}$, and biases $b\in\R^d$, $c\in\R^p$ such that 
\begin{equation}\label{eq:ctrnn}
 \dot x(t)=-\alpha x(t)+\sigma\left(Ax(t)+Bu(t)+b\right),\qquad y(t)=Cx(t)+c,
\end{equation}
satisfies the contraction margin
\begin{equation}\label{eq:universal-contraction-margin}
 \alpha-\Lip(\sigma)\|A\|>\mu
\end{equation}
and the uniform approximation bound
\begin{equation}\label{eq:ctrnn-uniform-approximation}
 d_{\mathrm{io}}(\Filter_{\Func},\Filter_{f,h})=\sup_{u_-\in\Upast}\|\Func(u_-)-\Func_{f,h}(u_-)\|<\eps.
\end{equation}
In particular, \eqref{eq:ctrnn} has the bounded-past ESP and the FMP on all of $\UM$, and for every $u\in\UM$,
\begin{equation}\label{eq:universal-contraction}
 \|\Flow^u_{s,t}(\xi)-\Flow^u_{s,t}(\zeta)\|\le e^{-\mu(t-s)}\|\xi-\zeta\|\qquad \text{for all } s\le t \text{ and } \xi,\zeta\in\R^d.
\end{equation}
Consequently, CTRNNs with affine readouts and contraction margin exceeding $\mu$ are universal in~$\FFM(\U)$, in the sense of Definition~\ref{def:universality}.
\end{theorem}

\begin{proof}
We first approximate $\Func$ by a neural-network readout of a diagonal linear reservoir. We then approximate the linear dynamics with one CTRNN block and implement the readout with a second block operating on a faster timescale than the linear reservoir. Rescaling the output of the first block can make the coupling between the two blocks large; averaging identical copies of the first block reduces this coupling while preserving the output.

\smallskip
\noindent\emph{Step 1.}
Fix $\tau>2\mu$. By Proposition~\ref{prop:boydchua}, there exist $N\ge1$ and a polynomial $P:\R^q\to\R^p$, with $q\coloneqq mN$, such that the linear reservoir $\dot z=-Dz+Eu$ with $D=\operatorname{diag}(\tau I_m,\ldots,N\tau I_m)$ and $E=[I_m\ \ \cdots\ \ I_m]^\top$ satisfies
\begin{equation}\label{eq:step1-boyd-bound}
 \sup_{u_-\in\Upast}\|\Func(u_-)-P(z^{u_-}(0))\|<\frac{\eps}{3}.
\end{equation}
For every $u\in\UM$, the unique bounded state response $z^u(t)=\int_0^\infty e^{-Dr}Eu(t-r)\dd r$ satisfies
\begin{equation*}
 \|z^u(t)\|\le \frac{\|E\|M}{\tau}\eqqcolon R_0,\qquad \|\dot z^u(t)\|\le \|D\|R_0+\|E\|M=\|E\|M\left(1+\frac{\|D\|}{\tau}\right)\eqqcolon Z_0.
\end{equation*}
Since $\sigma$ is globally Lipschitz and non-affine, it cannot be a polynomial and $\Lip(\sigma)>0$. By the universal approximation theorem for shallow neural networks \cite[Theorem~3.1]{Pinkus1999}, there exist $n\ge1$, $W\in\R^{n\times q}$, $V\in\R^{p\times n}$, $\theta\in\R^n$, and $c\in\R^p$ such that $G(z)\coloneqq V\sigma(Wz+\theta)+c$ satisfies
\begin{equation}\label{eq:step1-pinkus-bound}
 \sup_{\|z\|\le R_0}\|P(z)-G(z)\|<\frac{\eps}{3}.
\end{equation}
Finally, choose $\alpha>N\tau$ large enough that
\begin{equation}\label{eq:fast-readout-error}
 \frac{\|V\|\Lip(\sigma)\|W\|Z_0}{\alpha}<\frac{\eps}{6}.
\end{equation}

\smallskip
\noindent\emph{Step 2.}
By Rademacher's theorem, $\sigma$ is differentiable almost everywhere. Since it is absolutely continuous on bounded intervals, $\esssup_{r\in\R}|\sigma'(r)|=\Lip(\sigma)$. Because $0<\alpha-\tau<\alpha-\tau/2$, we may choose a differentiability point $r_*\in\R$ such that
\begin{equation*}
 |\sigma'(r_*)|>\Lip(\sigma)\frac{\alpha-\tau}{\alpha-\tau/2}>0.
\end{equation*}
Set $x_*\coloneqq(\sigma(r_*)/\alpha)\mathbf 1_q$. For $\eta>0$ to be chosen, consider the CTRNN on $\R^{q+n}$ given by
\begin{equation}\label{eq:universal}
 \begin{aligned}
  \dot x_1(t)&=-\alpha x_1(t)+\sigma\left(r_*\mathbf 1_q+\frac{(\alpha I_q-D)(x_1(t)-x_*)+\eta Eu(t)}{\sigma'(r_*)}\right),\\
  \dot x_2(t)&=-\alpha x_2(t)+\sigma\left(W\frac{x_1(t)-x_*}{\eta}+\theta\right),\\
  y(t)&=\alpha Vx_2(t)+c.
 \end{aligned}
\end{equation}
Because the nonlinear term in the $x_1$-subsystem is Lipschitz in $x_1$ with constant at most $\Lip(\sigma)\|\alpha I_q-D\|/|\sigma'(r_*)|=\Lip(\sigma)(\alpha-\tau)/|\sigma'(r_*)|$, this subsystem satisfies \eqref{eq:one-sided-contraction} with rate
\begin{equation*}
 \lambda\coloneqq\alpha-\frac{\Lip(\sigma)}{|\sigma'(r_*)|}(\alpha-\tau)>\frac{\tau}{2}>\mu.
\end{equation*}
In terms of $z_\eta\coloneqq(x_1-x_*)/\eta$, the first block evolves as $\dot z_\eta=g_\eta(z_\eta,u)$, where
\begin{equation*}
 g_\eta(z,v)\coloneqq-\alpha z+\frac{\sigma\left(r_*\mathbf 1_q+\frac{\eta}{\sigma'(r_*)}\left((\alpha I_q-D)z+Ev\right)\right)-\sigma(r_*)\mathbf 1_q}{\eta}.
\end{equation*}
This rescaled system also contracts at rate $\lambda$ and satisfies $\|g_\eta(0,v)\|\le\Lip(\sigma)\|E\|M/|\sigma'(r_*)|$ for all $\|v\|\le M$. By Proposition~\ref{prop:contraction}, it admits a unique bounded state response $z_\eta^u$ satisfying
\begin{equation*}
 \sup_{t\in\R}\|z_\eta^u(t)\|\le\frac{\Lip(\sigma)\|E\|M}{|\sigma'(r_*)|\lambda}\eqqcolon R_1.
\end{equation*}
Since $\sigma$ is differentiable at $r_*$, we have $\sigma(r_*+s)=\sigma(r_*)+\sigma'(r_*)s+o(s)$ as $s\to0$. Because the vector $\left((\alpha I_q-D)z+Ev\right)/\sigma'(r_*)$ is uniformly bounded on $\{\|z\|\le R_1,\,\|v\|\le M\}$, evaluating componentwise at $s=\eta\left((\alpha I_q-D)z+Ev\right)_i/\sigma'(r_*)$ yields
\begin{align}\label{eq:memory-linearization-error}
 \rho_\eta&\coloneqq\sup_{\substack{\|z\|\le R_1\\\|v\|\le M}}\|g_\eta(z,v)+Dz-Ev\|\notag\\
 &=\sup_{\substack{\|z\|\le R_1\\\|v\|\le M}}\left\|g_\eta(z,v)-\left(-\alpha z+(\alpha I_q-D)z+Ev\right)\right\|\to0\qquad\text{as }\eta\downarrow0.
\end{align}
Setting $\delta_\eta^u(t)\coloneqq g_\eta(z_\eta^u(t),u(t))+Dz_\eta^u(t)-Eu(t)$, we have $\|\delta_\eta^u(t)\|\le\rho_\eta$ for all $t\in\R$, and
\begin{equation*}
 \frac{\diff}{\diff t}\left(z_\eta^u(t)-z^u(t)\right)=-D\left(z_\eta^u(t)-z^u(t)\right)+\delta_\eta^u(t).
\end{equation*}
For any $s\le t$, variation of constants gives
\begin{equation*}
 z_\eta^u(t)-z^u(t)=e^{-D(t-s)}\left(z_\eta^u(s)-z^u(s)\right)+\int_s^t e^{-D(t-r)}\delta_\eta^u(r)\dd r.
\end{equation*}
Since $z_\eta^u-z^u$ is bounded on $\R$ and $\|e^{-Dr}\|\le e^{-\tau r}$ for $r\ge0$, letting $s\to-\infty$ yields
\begin{equation}\label{eq:memory-approximation-error}
 \sup_{u\in\UM}\sup_{t\in\R}\|z_\eta^u(t)-z^u(t)\|\le\int_0^\infty e^{-\tau r}\rho_\eta\dd r=\frac{\rho_\eta}{\tau}.
\end{equation}

\smallskip
\noindent\emph{Step 3.}
Given $z_\eta^u$, the unique bounded state response of the $x_2$-subsystem is
\begin{equation*}
 x_2^u(t)=\int_0^\infty e^{-\alpha r}\sigma\left(Wz_\eta^u(t-r)+\theta\right)\dd r.
\end{equation*}
Using $\|z^u(t-r)-z^u(t)\|\le Z_0r$ and \eqref{eq:memory-approximation-error}, we compare $y^u(t)\coloneqq\alpha Vx_2^u(t)+c$ with $G(z^u(t))$:
\begin{align*}
  \|y^u(t)-G(z^u(t))\|
  &\le \|V\|\Lip(\sigma)\|W\| \int_0^\infty \alpha e^{-\alpha r}\left(\frac{\rho_\eta}{\tau}+Z_0 r\right)\dd r \\[4pt]
  &= \|V\|\Lip(\sigma)\|W\| \left(\frac{\rho_\eta}{\tau}+\frac{Z_0}{\alpha}\right).
\end{align*}
%\begin{equation*}
% \begin{aligned}
%  \left\|y^u(t)-G\left(z^u(t)\right)\right\|
%  &\le\|V\|\Lip(\sigma)\|W\|\int_0^\infty \alpha e^{-\alpha r}\left(\|z_\eta^u(t-r)-z^u(t-r)\|+\|z^u(t-r)-z^u(t)\|\right)\dd r\\[4pt]
%  &\le\|V\|\Lip(\sigma)\|W\|\left(\frac{\rho_\eta}{\tau}+\frac{Z_0}{\alpha}\right).
% \end{aligned}
%\end{equation*}
By \eqref{eq:memory-linearization-error}, we may choose $\eta>0$ small enough that $\|V\|\Lip(\sigma)\|W\|\rho_\eta/\tau<\eps/6$. Together with \eqref{eq:fast-readout-error}, this gives $\sup_{u\in\UM}\sup_{t\in\R}\|y^u(t)-G(z^u(t))\|<\eps/3$. For each past input $u_-\in\Upast$, the first block has a unique bounded past solution, which in turn determines the unique bounded past solution of the second block; the resulting output at time zero is $\Func_{f,h}(u_-)$, which equals $y^u(0)$ for any $u\in\U$ extending $u_-$. Combining this bound with \eqref{eq:step1-boyd-bound} and \eqref{eq:step1-pinkus-bound} gives \eqref{eq:ctrnn-uniform-approximation} for \eqref{eq:universal}.

\smallskip
\noindent\emph{Step 4.}
Setting $A_1\coloneqq(\alpha I_q-D)/\sigma'(r_*)$, the state matrix of \eqref{eq:universal} has the block form
\begin{equation*}
 A=
 \begin{bmatrix}
  A_1 & 0\\
  W/\eta & 0
 \end{bmatrix}.
\end{equation*}
Although $\alpha-\Lip(\sigma)\|A_1\|=\lambda>\mu$, the block $W/\eta$ may prevent $A$ from satisfying \eqref{eq:universal-contraction-margin}. To reduce the norm of this block without changing the filter, we replace $x_1$ by $k$ identical copies $x_{1,1},\ldots,x_{1,k}$ solving the same $x_1$-equation in \eqref{eq:universal}, and pass their average to the $x_2$-equation:
\begin{equation*}
 \dot x_2=-\alpha x_2+\sigma\left(W\frac{\bar x_1-x_*}{\eta}+\theta\right),\qquad \bar x_1\coloneqq\frac1k\sum_{j=1}^k x_{1,j}.
\end{equation*}
Because each copy has the same unique bounded solution $x_1^u$, their average satisfies $\bar x_1^u=x_1^u$, so the output $y^u$ is unchanged. On $\R^{d}$ with $d\coloneqq kq+n$, the state matrix of the resulting CTRNN is
\begin{equation*}
 A_k=
 \begin{bmatrix}
  I_k\otimes A_1 & 0\\
  \frac{1}{k\eta}\left(\mathbf 1_k^\top\otimes W\right) & 0
 \end{bmatrix},
\end{equation*}
where $\otimes$ denotes the Kronecker product. Since $\|I_k\otimes A_1\|=\|A_1\|$ and $\|\mathbf 1_k^\top\otimes W\|=\sqrt{k}\|W\|$,
\begin{equation}\label{eq:replication-norm-bound}
 \Lip(\sigma)\|A_k\|\le\sqrt{\Lip(\sigma)^2\|A_1\|^2+\frac{\Lip(\sigma)^2\|W\|^2}{k\eta^2}}=\sqrt{(\alpha-\lambda)^2+\frac{\Lip(\sigma)^2\|W\|^2}{k\eta^2}}.
\end{equation}
Because $\alpha>\lambda>\mu>0$, we have $(\alpha-\mu)^2-(\alpha-\lambda)^2>0$, so we can ensure $\alpha-\Lip(\sigma)\|A_k\|>\mu$ by choosing $k\ge1$ such that
\begin{equation*}
 \frac{\Lip(\sigma)^2\|W\|^2}{k\eta^2}<(\alpha-\mu)^2-(\alpha-\lambda)^2.
\end{equation*}
Proposition~\ref{prop:contraction} then guarantees the bounded-past ESP, the FMP on $\UM$, and \eqref{eq:universal-contraction}, while preserving \eqref{eq:ctrnn-uniform-approximation}.
\end{proof}

\begin{remark}[Extensions to other reservoirs]
The approximation mechanism in Theorem~\ref{thm:ctrnn-universality} does not depend on the specific structure of the CTRNN, but only on a sufficiently rich family of contracting linear reservoirs and the ability to realize nonlinear readouts of their states while preserving contraction. For instance, consider systems of the form
\begin{equation*}
 \begin{aligned}
  \dot z&=-Dz+\gamma Eu,\\
  \dot w&=-\alpha w+g(z/\gamma),\\
  y&=\alpha Cw+c,
 \end{aligned}
\end{equation*}
where $D$ and $E$ are as in Proposition~\ref{prop:boydchua}, $\gamma>0$, and $g:\R^{mN}\to\R^n$ varies in a family of globally Lipschitz maps such that, as $n,g,C,c$ vary, the maps $z\mapsto Cg(z)+c$ are uniformly dense in $\Cspace(K;\R^p)$ on every compact set $K\subset\R^{mN}$.

For each input, $z/\gamma$ coincides with the unique bounded state response of \eqref{eq:boyd-realization}. By the same estimate as in Step~3, increasing $\alpha$ makes the output $y$ approximate $Cg(z/\gamma)+c$ uniformly. Moreover, by the Cauchy--Schwarz and Young inequalities, the coupled $(z,w)$-system satisfies \eqref{eq:one-sided-contraction} with rate at least $\min\{\tau,\alpha\}-\Lip(g)/(2\gamma)$. Thus, once $\tau$ and $\alpha$ exceed $\mu$, taking $\gamma$ sufficiently large achieves the prescribed contraction rate without changing $z/\gamma$ or the realized filter.
\end{remark}

\begin{remark}[Universality beyond compact history spaces]
Compactness of $\Upast$ in Theorem~\ref{thm:ctrnn-universality} is used only in Proposition~\ref{prop:boydchua} to invoke the Stone--Weierstrass theorem. Without equicontinuity, $\UM^-$ fails to be compact in the compact-open topology, but one can trade a larger input class for a stronger continuity requirement on $\Func$. Indeed, by the Banach--Alaoglu theorem,
\begin{equation*}
 \mathcal B_M\coloneqq\{u_-\in L^\infty(\Rminus;\R^m):\|u_-\|_\infty\le M\}
\end{equation*}
is compact in the weak-$*$ topology of $L^\infty(\Rminus;\R^m)$. Since the kernels $s\mapsto e^{n\tau s}$ lie in $L^1(\Rminus)$, the functionals $\ell_{n,j}(u_-)=\int_{-\infty}^0 e^{n\tau s}u_{-,j}(s)\dd s$ are weak-$*$ continuous on $\mathcal B_M$; moreover, the same $L^2$-density argument as in Proposition~\ref{prop:boydchua} shows that they separate the points of $\mathcal B_M$. By Stone--Weierstrass, polynomials in finitely many $\ell_{n,j}$ are uniformly dense in the space of weak-$*$ continuous functionals on $\mathcal B_M$. Consequently, for any nonempty, shift-invariant $\U\subseteq\UM$, Theorem~\ref{thm:ctrnn-universality} holds without compactness of $\Upast$ whenever $\Func$ extends to a weak-$*$ continuous functional on $\mathcal B_M$. Because the weak-$*$ topology is strictly coarser than the compact-open topology on $\UM^-$, this applies to a smaller, more regular class of fading-memory functionals (for instance, excluding point evaluation $u_-\mapsto u_-(0)$).
\end{remark}

\begin{remark}[Approximating functions of an observed state]\label{rem:source-approximation}
In the setting of Section~\ref{sec:gs-prelim}, let $g\in\Cspace(\mathcal M;\R^p)$ and fix $\mu>0$. For every $\eps>0$, there exists a CTRNN with contraction rate at least $\mu$, GS map $\Psi$, and affine readout $(C,c)$ satisfying
\begin{equation*}
 \sup_{z\in\mathcal M}\left\|g(z)-\left(C\Psi(z)+c\right)\right\|<\eps
\end{equation*}
if and only if
\begin{equation}\label{eq:history-compatibility2}
 \Hist(z)=\Hist(z')\implies g(z)=g(z')\qquad \text{for all } z,z'\in\mathcal M.
\end{equation}
Indeed, since $\Psi=\StateMap_f\circ\Hist$, every such readout agrees at any $z,z'$ with the same input history, and this property passes to uniform limits. Conversely, by compactness of $\mathcal M$, condition \eqref{eq:history-compatibility2} ensures that $g$ factors through a continuous functional $\Func\in\Cspace(\U_\omega^-;\R^p)$ satisfying $g=\Func\circ\Hist$, so Theorem~\ref{thm:ctrnn-universality} applied to $\U=\U_\omega$ gives the desired approximation.

In particular, if $(\varphi,\omega)$ is backward distinguishable as per \eqref{eq:past-distinguishability}, every target map $g\in\Cspace(\mathcal M;\R^p)$ can be approximated in this way; when $\mathcal M\subset\R^p$, taking $g=\id_{\mathcal M}$ gives uniform approximation of the observed state itself. Notice also that $g=\omega$ always satisfies \eqref{eq:history-compatibility2} since $\omega(z)=\Hist(z)(0)$, and therefore gives an affine approximation of the current observation along driven trajectories (cf.\ Remark~\ref{rem:closed-loop}). The approximating reservoir may depend on the desired accuracy, and the stability of the resulting closed loop requires a separate analysis.
\end{remark}

\section{Conclusions}\label{sec:conclusions}

We have developed a mathematical framework for continuous-time reservoirs driven by uniformly bounded continuous inputs, covering state selection, generalized synchronization, and universal approximation. By formulating the echo state property as unique bounded-past selection, we obtain a causal, time-invariant filter without imposing contraction. A uniform bound on the selected past solutions then yields fading memory (Proposition~\ref{prop:esp-fmp}), while dissipativity makes bounded-past selection equivalent to pullback attraction (Theorem~\ref{thm:dissipative-pullback}) and, for observed autonomous flows, to a unique uniformly attracting generalized synchronization map (Corollary~\ref{cor:dissipative-gs}). Explicit counterexamples show that the equivalence can fail without dissipativity and that attraction need not be uniform on noncompact history spaces. When reservoir contraction dominates the backward expansion of the flow, backward observability characterizes $\Conespace$ embeddings in $\R^{2n+1}$ for CTRNNs (Theorem~\ref{thm:gs-embedding}), and a Kalman reachability criterion yields generic embeddings for fixed linear reservoirs with spectral hypotheses only at equilibria and no restrictions on periodic orbits (Theorem~\ref{thm:kalman-generic}). Moreover, contracting CTRNNs with affine readouts remain universal in the space of fading-memory filters on compact history spaces, even when an arbitrarily fast contraction rate is prescribed (Theorem~\ref{thm:ctrnn-universality}).

Several questions merit further study. First, Corollary~\ref{cor:generic-ctrnn} allows the CTRNN parameters to depend on the observation; whether a fixed nonlinear CTRNN embeds $\mathcal M$ for generic observations, as in the linear setting of Theorem~\ref{thm:kalman-generic}, requires different transversality techniques. Second, Remark~\ref{rem:closed-loop} yields a $\Conespace$ conjugacy on $\Psi(\mathcal M)$ for an exact closed-loop readout, leaving open whether $\Psi(\mathcal M)$ is attracting in closed loop and how the autonomous dynamics behave under approximate trained readouts. Third, in the setting of Theorem~\ref{thm:ctrnn-universality}, quantitative bounds relating the required state dimension to the approximation accuracy, the contraction rate, and the memory decay of the target filter remain open. Finally, extending the framework to stochastic inputs and to numerical discretizations is a natural next step.

\section*{Acknowledgments}
The authors acknowledge partial financial support from the School of Physical and Mathematical Sciences of Nanyang Technological University.

%\textbf{AI-assisted technologies in the manuscript preparation process.} 
\section*{AI disclosure} The authors used ChatGPT (OpenAI), Claude (Anthropic), and Gemini (Google) during the preparation of this manuscript to assist with developing and checking mathematical arguments and proofs, refining certain results and estimates, improving the exposition, and identifying connections with related literature. The authors critically reviewed and edited the resulting material, independently verified the mathematical arguments and references, and take full responsibility for the scientific content, originality, and conclusions of the manuscript.

\appendix

\section{Auxiliary results and the proof of Theorem~\ref{thm:kalman-generic}}\label{app:technical-lemmas}

This appendix collects the auxiliary lemmas used in Section~\ref{sec:sync} and gives the complete proof of Theorem~\ref{thm:kalman-generic}. The first lemma provides the control of two derivatives in the observed past that we require to prove Lemma~\ref{lem:diagonal-embedding} and Theorem~\ref{thm:kalman-generic}.

\begin{lemma}[Second-order growth of backward observations]
\label{lem:backward-observation-growth}
Let $\beta$ be as in \eqref{eq:inverse-source-growth} for the flow $\varphi^t$ of Section~\ref{sec:gs-embedding}. There exists $C>0$ such that, for every $\omega\in\mathcal C^2(\mathcal M;\R^m)$,
\begin{equation}\label{eq:observation-growth-c2}
 \|\omega\circ\varphi^{-s}\|_{\mathcal C^2}
 \le C\|\omega\|_{\mathcal C^2}(1+s)e^{2\beta s}
 \qquad \text{for all } s\ge0.
\end{equation}
In particular, the integral $\int_0^\infty e^{-as}b^\top(\omega\circ\varphi^{-s})\dd s$ from \eqref{eq:diagonal-gs} depends real-analytically on $(a,b)\in(2\beta,\infty)\times\R^m$, with values in $\mathcal C^2(\mathcal M;\R)$.
\end{lemma}
\begin{proof}
Use the $\mathcal C^2$ norm given by the sum of the supremum norms of the function and its first two covariant derivatives. With $F\coloneqq\varphi^{-1}$, the iterated chain rule gives, for every integer $k\ge1$,
\begin{equation*}
 \|\nabla^2(\omega\circ F^k)\|_\infty\le \|\nabla^2\omega\|_\infty\|DF^k\|_\infty^2
 + \|D\omega\|_\infty\|\nabla DF\|_\infty
   \sum_{j=0}^{k-1}\|DF^{k-1-j}\|_\infty\|DF^j\|_\infty^2.
\end{equation*}
By \eqref{eq:inverse-source-growth}, each summand is at most $K^3e^{2\beta k}$. The terms of order zero and one also satisfy \eqref{eq:observation-growth-c2} at integer times. For $s=k+r$ with $k\ge0$ an integer and $0\le r<1$, apply the integer-time bound to $\omega\circ\varphi^{-r}$, whose $\mathcal C^2$ norm is bounded by $C'\|\omega\|_{\mathcal C^2}$ uniformly in $r\in[0,1]$.

Finally, on compact subsets of $\{a\in\mathbb C:\operatorname{Re}a>2\beta\}$, \eqref{eq:observation-growth-c2} gives an integrable $\mathcal C^2$ bound on the integrand and its $a$-derivative. The integral is therefore holomorphic in $a$ on $\{\operatorname{Re}a>2\beta\}$ and linear in $b$, yielding joint real-analyticity on $(2\beta,\infty)\times\R^m$.
\end{proof}

%To show that \eqref{eq:past-distinguishability} and \eqref{eq:past-infinitesimal-distinguishability} are also sufficient for contracting CTRNNs of dimension $2n+1$, we first record a technical lemma. 

Coron's lemma in \cite[Lemma~1]{AndrieuPraly2006} and \cite[Lemma~5.1]{Andrieu2014} excludes simultaneous zeros for almost every tuple of complex parameters. The following real-analytic version serves the same purpose for the filter parameters $(a,b)$ in Lemma~\ref{lem:diagonal-embedding}.

\begin{lemma}[Real-analytic zero avoidance]\label{lem:analytic-zero-avoidance}
Let $\mathcal Y$ be a second-countable $\Conespace$ manifold of dimension $k<d$, and let $\Theta\subseteq\R^q$ be a nonempty connected open set. Suppose that $F:\mathcal Y\times\Theta\to\R$ satisfies:
\begin{enumerate}[label=\textup{(\roman*)},leftmargin=2em]
    \item for every $p\in\mathcal Y$, the map $\theta\mapsto F(p,\theta)$ is real-analytic on $\Theta$ and not identically zero;
    \item for every multi-index $\gamma$, the partial derivative $\partial_\theta^\gamma F$ belongs to $\Conespace(\mathcal Y\times\Theta;\R)$.
\end{enumerate}
Then, for Lebesgue-a.e.\ $(\theta_1,\ldots,\theta_d)\in\Theta^d$, there is no $p\in\mathcal Y$ with $F(p,\theta_1)=\cdots=F(p,\theta_d)=0$.
\end{lemma}

\begin{proof}
Consider a common zero $(p,\theta_1,\ldots,\theta_d)\in\mathcal Y\times\Theta^d$. By \textup{(i)} and connectedness of $\Theta$, for each $j\in[d]$ the function $F(p,\cdot)$ has a nonzero parameter derivative of smallest order at $\theta_j$. This order is positive since $F(p,\theta_j)=0$. Removing one derivative in a coordinate $\ell_j\in[q]$ gives a multi-index $\gamma_j$ such that
\begin{equation}\label{eqlema2}
 \partial_\theta^{\gamma_j}F(p,\theta_j)=0,\qquad
 \partial_{\theta_{\ell_j}}\partial_\theta^{\gamma_j}F(p,\theta_j)\ne0
 \qquad \text{for all } j\in[d].
\end{equation}
Fixing $(\gamma_j,\ell_j)_{j=1}^d$, the map $(p,\theta_1,\ldots,\theta_d)\longmapsto\left(\partial_\theta^{\gamma_j}F(p,\theta_j)\right)_{j=1}^d$ is $\Conespace$ by \textup{(ii)}. On the open set where the nonvanishing conditions in \eqref{eqlema2} hold, its Jacobian with respect to $(\theta_{1,\ell_1},\ldots,\theta_{d,\ell_d})$ is diagonal and invertible. By the implicit function theorem, its zero set in this open set is a $\Conespace$ submanifold of $\mathcal Y\times\Theta^d$ of codimension $d$, hence of dimension $k+dq-d<dq$. Its projection onto $\Theta^d$ has Lebesgue measure zero by Sard's theorem. The countably many choices of $(\gamma_j,\ell_j)_{j=1}^d$ cover all common zeros by such submanifolds, so the exceptional tuples form a null set.
\end{proof}

In the proof of Theorem~\ref{thm:kalman-generic} below, the following rank criterion yields a residual subset of observations for which the maps \eqref{eq:eval-maps} vanish nowhere away from the set $\mathcal E$ defined in \eqref{eq:eq.set}.

\begin{lemma}[Avoiding zeros of linear maps]\label{lem:banach-avoidance}
Let $\mathcal X$ be a Banach space and let $\mathcal Y$ be a second-countable $\Conespace$ manifold of dimension $k$. For each $y\in\mathcal Y$, let $L_y:\mathcal X\to\R^d$ be a continuous linear map such that $(\omega,y)\mapsto L_y\omega$ is jointly continuous, $y\mapsto L_y\omega$ is $\Conespace$ for each $\omega\in\mathcal X$, and $\operatorname{rank} L_y>k$ for all $y\in\mathcal Y$. Then $\{\omega\in\mathcal X:L_y\omega\ne0\text{ for all }y\in\mathcal Y\}$ is a residual subset of $\mathcal X$.
\end{lemma}

\begin{proof}
Fix $y_0\in\mathcal Y$. Since $\operatorname{rank}L_{y_0}\ge k+1$, there exist $\eta_1,\ldots,\eta_{k+1}\in\mathcal X$ and a linear map $Q:\R^d\to\R^{k+1}$ such that the matrix $P_y\coloneqq[QL_y\eta_1\ \cdots\ QL_y\eta_{k+1}]$ is invertible at $y_0$. By continuity, $P_y$ remains invertible on a coordinate neighborhood $U$ of $y_0$. Let $K\subset U$ be a compact neighborhood of $y_0$, and fix $\omega\in\mathcal X$. For $a\in\R^{k+1}$ and $y\in K$, linearity gives
\begin{equation}\label{eq:QLy}
 QL_y\left(\omega+\sum_{j=1}^{k+1}a_j\eta_j\right)
 =QL_y\omega+P_ya.
\end{equation}
Since $P_y$ is invertible, \eqref{eq:QLy} vanishes if and only if $a=-P_y^{-1}QL_y\omega$. The map $y\mapsto-P_y^{-1}QL_y\omega$ is $\Conespace$ on $U$, and its image has Lebesgue measure zero in $\R^{k+1}$ because $\dim\mathcal Y=k<k+1$. Thus we can choose $a$ arbitrarily close to zero to avoid this image. This proves that
\begin{equation*}
 \mathcal G_K\coloneqq
 \{\omega\in\mathcal X:L_y\omega\ne0
 \text{ for all }y\in K\}
\end{equation*}
is dense in $\mathcal X$. It is also open by compactness of $K$ and joint continuity of $(\omega,y)\mapsto L_y\omega$. By second countability, countably many such neighborhoods $(K_j)_{j\ge1}$ cover $\mathcal Y$. The desired set is $\bigcap_{j\ge1}\mathcal G_{K_j}$, which is residual by the Baire category theorem.
\end{proof}

\subsection*{Proof of Theorem~\ref{thm:kalman-generic}}

Set $\mathcal X\coloneqq\mathcal C^2(\mathcal M;\R^m)$ and let $L_{(z,z')}$ and $L_{(z,v)}$ be the linear evaluation maps in \eqref{eq:eval-maps}. If $n=0$, then $\mathcal M$ is finite and
$\Psi_\omega(p)=-A^{-1}B\omega(p)$ at every point.
Since $B\ne0$, each collision between distinct points
imposes a proper linear constraint on $\omega$.
Avoiding these finitely many subspaces proves the claim
for both regularities. Henceforth assume $n\ge1$.
%We proceed in three steps: (1) show that both tests have full reachable rank, equal to $\dim\mathcal K(A,B)$, away from $\mathcal E$; (2) establish generic separation and immersion at the finitely many equilibria in $\mathcal E$; and (3) combine both via Lemma~\ref{lem:banach-avoidance} to deduce openness and density in $\mathcal C^2(\mathcal M;\R^m)$ and $\Conespace(\mathcal M;\R^m)$.

\smallskip
\noindent\emph{Step 1.}
Fix $z\notin\mathcal E$. We show that $L_{(z,z')}$, for any $z'\ne z$, and $L_{(z,v)}$, for any $(z,v)\in\mathsf S(\Tang\mathcal M)$, both map $\mathcal X$ onto $\mathcal K(A,B)$. For $h>0$, consider the characteristic polynomial of $e^{-Ah}$,
\begin{equation*}
 p_h(X)\coloneqq\det(XI_d-e^{-Ah})=\sum_{j=0}^d c_j X^j,\qquad\text{where }c_0=\det(-e^{-Ah})\ne0.
\end{equation*}
For any $g\in\mathcal X$, set $\omega\coloneqq\sum_{j=0}^d c_j\,g\circ\varphi^{-jh}\in\mathcal X$. Changing variables in \eqref{eq:linear-gs} gives
\begin{equation}\label{eq:ch-truncation}
 \Psi_\omega(w)=\int_0^{dh} K_h(s)\,g(\varphi^{-s}w)\dd s,\qquad K_h(s)\coloneqq e^{As}\sum_{0\le j\le d,\,jh\le s}c_j e^{-Ajh}B,
\end{equation}
since for $s\ge dh$ the sum vanishes because $p_h(e^{-Ah})=0$ by the Cayley--Hamilton theorem, while $K_h(s)=c_0 e^{As}B$ on $(0,h)$. Since $V(z)\ne0$, we can choose $\mathcal C^2$ local coordinates $(\tau,y)$ on an open neighborhood $W$ of $z$, parametrized by $\Theta(\tau,y)=\varphi^{-\tau}(\theta(y))$ for a small smooth transverse $(n-1)$-dimensional section $\theta$ with $\theta(0)=z$, in which the backward flow acts as translation in the first coordinate: $\varphi^{-s}(\Theta(\tau,y))=\Theta(\tau+s,y)$. For $L_{(z,z')}$, shrink $W$ so that it is disjoint from an open neighborhood $W'$ of $z'$, and take $h>0$ small enough that
\begin{equation*}
 \{\varphi^{-s}z:s\in[0,dh]\}\subset W\qquad\text{and}\qquad\{\varphi^{-s}z':s\in[0,dh]\}\subset W'.
\end{equation*}
Set $g(\Theta(\tau,y))=q(\tau)\chi(y)$, with $q\in\mathcal C_c^2((0,h);\R^m)$ and a compactly supported smooth cutoff $\chi$ equal to $1$ near $y=0$, and extend $g$ by zero outside $W$. This gives $\Psi_\omega(z')=0$ and
\begin{equation*}
 L_{(z,z')}\omega=\Psi_\omega(z)=c_0\int_0^h e^{As}B\,q(s)\dd s.
\end{equation*}
Any $w\in\R^d$ orthogonal to all such values satisfies $w^\top e^{As}B=0$ on $(0,h)$, hence $w^\top A^jB=0$ for all $j\ge0$ upon differentiating at $s=0$. Thus, these values span $\mathcal K(A,B)$.

For $L_{(z,v)}$, suppose first that $v=cV(z)$, with $c\ne0$, is parallel to the flow. For the same $g$ as above, we have $\omega(z)=0$, so \eqref{eq:gs-invariance-pde} yields $L_{(z,v)}\omega=cA\Psi_\omega(z)$, whose span is $A\mathcal K(A,B)=\mathcal K(A,B)$ since $A$ is invertible. If $v$ has a nonzero transverse component, then $D\varphi^{-s}(z)v$ has constant components $(a,b)$ in the coordinates $(\tau,y)$ with $b\ne0$; picking a linear functional $\ell$ with $\ell(b)=1$ and setting $g(\Theta(\tau,y))=q(\tau)\ell(y)\chi(y)$, extended by zero outside $W$, gives $D(g\circ\varphi^{-s})(z)v=q(s)$ on $(0,h)$ and $0$ on $[h,dh]$, yielding the same integral formula and span $\mathcal K(A,B)$ for $L_{(z,v)}\omega$.

\smallskip
\noindent\emph{Step 2.}
At each equilibrium $p\in\mathcal E$, writing $J_p\coloneqq DV(p)$, formulas \eqref{eq:linear-gs} and \eqref{eq:linear-gs-derivative} give
\begin{equation*}
 \Psi_\omega(p)=-A^{-1}B\omega(p),\qquad D\Psi_\omega(p)=X_p\left(D\omega(p)\right),\qquad X_p(H)\coloneqq\int_0^\infty e^{As}BHe^{-J_p s}\dd s.
\end{equation*}
For distinct $p,q\in\mathcal E$, invertibility of $A$ and $B\ne0$ imply that $\Psi_\omega(p)\ne\Psi_\omega(q)$ is equivalent to $B(\omega(p)-\omega(q))\ne0$, an open dense condition on $(\omega(p),\omega(q))$.

To show that $\{H\in\R^{m\times n}:\operatorname{rank} X_p(H)=n\}$ is open and dense at each $p\in\mathcal E$, let $v_1,\ldots,v_n$ be a complex eigenbasis of $J_p$ with distinct eigenvalues $\mu_1,\ldots,\mu_n$ (recall Assumption~\ref{ass:equilibria}). By \eqref{eq:inverse-source-growth} at $p$, $\operatorname{Re}\mu_j\ge-\beta>\Lambda(A)$, so integrating gives
\begin{equation*}
 X_p(H)v_j=\left(\mu_j I_d-A\right)^{-1}BHv_j\qquad \text{for all } j\in[n].
\end{equation*}
Because the $n\times n$ minors of $X_p(H)$ are real polynomials in $H$, it suffices to find one complex $H\in\mathbb C^{m\times n}$ making these $n$ columns linearly independent.

Pick a basis $b_1,\ldots,b_t$ of $\operatorname{Im}_{\mathbb C}(B)$ and let $K_i$ be the $A$-invariant subspace generated by $b_1,\ldots,b_i$, with $K_0=\{0\}$. The quotient $K_i/K_{i-1}$ has dimension $k_i$ and is generated by $\bar b_i$ under the induced map $\bar A$. Since $\sum_{i=1}^t k_i=\dim\mathcal K(A,B)\ge n$, we can assign the indices in $[n]$ to these quotients, with at most $k_i$ indices in quotient $i$. Write $\mathcal J_i$ for the indices assigned to quotient $i$ and define $H$ on the eigenbasis so that $BHv_j=b_i$ for $j\in\mathcal J_i$. The resolvent of $A$ preserves each $K_i$ and induces the corresponding resolvent on $K_i/K_{i-1}$. For a nonempty $\mathcal J_i$, multiply a linear relation among the vectors $(\mu_j I_{k_i}-\bar A)^{-1}\bar b_i$ in that quotient by $\prod_{j\in\mathcal J_i}(\mu_j I_{k_i}-\bar A)$. The result is $P(\bar A)\bar b_i=0$, where
\begin{equation*}
 P(X)\coloneqq\sum_{j\in\mathcal J_i}c_j\prod_{r\in\mathcal J_i\setminus\{j\}}(\mu_r-X).
\end{equation*}
Since $\deg P<k_i$, independence of $\bar b_i,\ldots,\bar A^{k_i-1}\bar b_i$ forces $P\equiv0$. Evaluating at $X=\mu_j$ gives $c_j=0$ for each $j\in\mathcal J_i$. Descending through $K_t\supset\cdots\supset K_0$ therefore shows that all $n$ columns are independent. By varying $\omega(p)$ and $D\omega(p)$ independently with smooth cutoffs in disjoint coordinate neighborhoods of the finite set $\mathcal E$, we obtain an open dense subset of $\mathcal X$ on which separation and immersion hold on $\mathcal E$.

\smallskip
\noindent\emph{Step 3.}
Since $\mathcal E$ is finite,
\begin{equation*}
 \mathcal Y_1\coloneqq\{(z,z')\in\mathcal M^2:z\ne z',\ (z,z')\notin\mathcal E^2\},\qquad
 \mathcal Y_2\coloneqq\{(z,v)\in\mathsf S(\Tang\mathcal M):z\notin\mathcal E\}
\end{equation*}
are $\Conespace$ manifolds of dimensions $2n$ and $2n-1$, respectively. By Step~1, the evaluation maps $L_{(z,z')}$ on $\mathcal Y_1$ and $L_{(z,v)}$ on $\mathcal Y_2$ have rank $\dim\mathcal K(A,B)\ge 2n+1$ everywhere, and both are $\Conespace$ in the manifold variable because $\Psi_\omega\in\mathcal C^2(\mathcal M;\R^d)$.

Applying Lemma~\ref{lem:banach-avoidance} to both families and intersecting with the open dense set obtained in Step~2 yields a dense set of $\omega\in\mathcal X$ for which $\Psi_\omega$ is an injective immersion, hence a $\mathcal C^2$ embedding by compactness of $\mathcal M$. Since $\omega\mapsto\Psi_\omega$ is continuous in $\Conespace$ and $\Conespace$ embeddings form an open set, the embedding observations are open in both $\Conespace(\mathcal M;\R^m)$ and $\mathcal C^2(\mathcal M;\R^m)$. Density in $\mathcal C^2(\mathcal M;\R^m)$ then implies density in $\Conespace(\mathcal M;\R^m)$ as well.\qedhere

\bibliographystyle{unsrtnat}
\bibliography{references}

@misc{AbiJaberSotnikov2025,
  author        = {Abi Jaber, Eduardo and Sotnikov, Dimitri},
  title         = {Exponentially Fading Memory Signature},
  year          = {2025},
  howpublished  = {{arXiv}:2507.03700v3},
  eprint        = {2507.03700},
  archivePrefix = {arXiv},
  primaryClass  = {math.PR},
  note          = {Revised November 12, 2026},
OPTurl          = {https://arxiv.org/abs/2507.03700}
}

@article{Andrieu2014,
  author  = {Andrieu, Vincent},
  title   = {Convergence Speed of Nonlinear {Luenberger} Observers},
  journal = {SIAM Journal on Control and Optimization},
  volume  = {52},
  number  = {5},
  pages   = {2831--2856},
  year    = {2014},
  doi     = {10.1137/110853091}
}

@article{AndrieuPraly2006,
  author  = {Andrieu, Vincent and Praly, Laurent},
  title   = {On the Existence of a {Kazantzis--Kravaris/Luenberger} Observer},
  journal = {SIAM Journal on Control and Optimization},
  volume  = {45},
  number  = {2},
  pages   = {432--456},
  year    = {2006},
  doi     = {10.1137/040617066}
}

@article{BainierChailletSepulchreFranci2026,
  author        = {Bainier, Gustave and Chaillet, Antoine and Sepulchre, Rodolphe and Franci, Alessio},
  title         = {State-Space Fading Memory},
  journal       = {IEEE Transactions on Automatic Control},
  year          = {2026},
  eprint        = {2603.23814},
  archivePrefix = {arXiv},
  note          = {Accepted for publication. Preprint {arXiv}:2603.23814v3},
OPTurl          = {https://arxiv.org/abs/2603.23814}
}

@article{Beer1995,
  author  = {Beer, Randall D.},
  title   = {On the Dynamics of Small Continuous-Time Recurrent Neural Networks},
  journal = {Adaptive Behavior},
  volume  = {3},
  number  = {4},
  pages   = {469--509},
  year    = {1995},
  doi     = {10.1177/105971239500300405}
}

@article{BeerGallagher1992,
  author  = {Beer, Randall D. and Gallagher, John C.},
  title   = {Evolving Dynamical Neural Networks for Adaptive Behavior},
  journal = {Adaptive Behavior},
  volume  = {1},
  number  = {1},
  pages   = {91--122},
  year    = {1992},
  doi     = {10.1177/105971239200100105}
}

@misc{BizyaevaCastanosMoreno2026,
  author        = {Bizyaeva, Anastasia and Casta{\~n}os, Fernando and Moreno, Jaime A.},
  title         = {A {KKL} Observer Perspective on Reservoir Computing},
  year          = {2026},
  howpublished  = {{arXiv}:2610.04343v1},
  eprint        = {2610.04343},
  archivePrefix = {arXiv},
  primaryClass  = {eess.SY},
OPTurl          = {https://arxiv.org/abs/2610.04343}
}

@article{BoydChua1985,
  author  = {Boyd, Stephen and Chua, Leon O.},
  title   = {Fading Memory and the Problem of Approximating Nonlinear Operators with {Volterra} Series},
  journal = {IEEE Transactions on Circuits and Systems},
  volume  = {32},
  number  = {11},
  pages   = {1150--1161},
  year    = {1985},
  doi     = {10.1109/TCS.1985.1085649}
}

@article{BrivadisAndrieuBernardSerres2023,
  author  = {Brivadis, Lucas and Andrieu, Vincent and Bernard, Pauline and Serres, Ulysse},
  title   = {Further Remarks on {KKL} Observers},
  journal = {Systems \& Control Letters},
  volume  = {172},
  pages   = {105429},
  year    = {2023},
  doi     = {10.1016/j.sysconle.2022.105429}
}

@article{BuehnerYoung2006,
  author  = {Buehner, Michael and Young, Peter},
  title   = {A Tighter Bound for the Echo State Property},
  journal = {IEEE Transactions on Neural Networks},
  volume  = {17},
  number  = {3},
  pages   = {820--824},
  year    = {2006},
  doi     = {10.1109/TNN.2006.872357}
}

@book{Cheban2015,
  author    = {Cheban, David N.},
  title     = {Global Attractors of Non-Autonomous Dynamical and Control Systems},
  edition   = {2nd},
  series    = {Interdisciplinary Mathematical Sciences},
  volume    = {18},
  publisher = {World Scientific},
  year      = {2015},
  doi       = {10.1142/9297}
}

@article{ChebanKloedenSchmalfuss2002,
  author  = {Cheban, David N. and Kloeden, Peter E. and Schmalfu{\ss}, Bj{\"o}rn},
  title   = {The Relationship between Pullback, Forward and Global Attractors of Nonautonomous Dynamical Systems},
  journal = {Nonlinear Dynamics and Systems Theory},
  volume  = {2},
  number  = {2},
  pages   = {125--144},
  year    = {2002},
OPTurl    = {https://www.e-ndst.kiev.ua/v2n2/2.pdf}
}

@inproceedings{ChenEtAl2018,
  author    = {Chen, Ricky T. Q. and Rubanova, Yulia and Bettencourt, Jesse and Duvenaud, David K.},
  title     = {Neural Ordinary Differential Equations},
  booktitle = {Advances in Neural Information Processing Systems},
  volume    = {31},
  pages     = {6571--6583},
  publisher = {Curran Associates, Inc.},
  year      = {2018},
OPTurl      = {https://proceedings.neurips.cc/paper/2018/hash/69386f6bb1dfed68692a24c8686939b9-Abstract.html}
}

@article{ChowLi2000,
  author  = {Chow, Tommy W. S. and Li, Xiao-Dong},
  title   = {Modeling of Continuous Time Dynamical Systems with Input by Recurrent Neural Networks},
  journal = {{IEEE} Transactions on Circuits and Systems I: Fundamental Theory and Applications},
  volume  = {47},
  number  = {4},
  pages   = {575--578},
  year    = {2000},
  doi     = {10.1109/81.841860}
}

@article{CuchieroEtAl2022,
  author  = {Cuchiero, Christa and Gonon, Lukas and Grigoryeva, Lyudmila and Ortega, Juan-Pablo and Teichmann, Josef},
  title   = {Discrete-Time Signatures and Randomness in Reservoir Computing},
  journal = {IEEE Transactions on Neural Networks and Learning Systems},
  volume  = {33},
  number  = {11},
  pages   = {6321--6330},
  year    = {2022},
  doi     = {10.1109/TNNLS.2021.3076777}
}

@article{CuchieroPrimaveraSvalutoFerro2025,
  author  = {Cuchiero, Christa and Primavera, Francesca and Svaluto-Ferro, Sara},
  title   = {Universal approximation theorems for continuous functions of c{\`a}dl{\`a}g paths and {L\'evy}-type signature models},
  journal = {Finance and Stochastics},
  volume  = {29},
  number  = {2},
  pages   = {289--342},
  year    = {2025},
  doi     = {10.1007/s00780-025-00557-5}
}

@article{FunahashiNakamura1993,
  author  = {Funahashi, Ken-ichi and Nakamura, Yuichi},
  title   = {Approximation of Dynamical Systems by Continuous Time Recurrent Neural Networks},
  journal = {Neural Networks},
  volume  = {6},
  number  = {6},
  pages   = {801--806},
  year    = {1993},
  doi     = {10.1016/S0893-6080(05)80125-X}
}

@article{GononGrigoryevaOrtega2023,
  author  = {Gonon, Lukas and Grigoryeva, Lyudmila and Ortega, Juan-Pablo},
  title   = {Approximation Bounds for Random Neural Networks and Reservoir Systems},
  journal = {The Annals of Applied Probability},
  volume  = {33},
  number  = {1},
  pages   = {28--69},
  year    = {2023},
  doi     = {10.1214/22-AAP1806}
}

@article{GononGrigoryevaOrtega2024,
  author  = {Gonon, Lukas and Grigoryeva, Lyudmila and Ortega, Juan-Pablo},
  title   = {Infinite-dimensional reservoir computing},
  journal = {Neural Networks},
  volume  = {179},
  pages   = {106486},
  year    = {2024},
  doi     = {10.1016/j.neunet.2024.106486}
}

@article{GononGrigoryevaOrtega2026,
  author  = {Gonon, Lukas and Grigoryeva, Lyudmila and Ortega, Juan-Pablo},
  title   = {Reservoir Kernels and {Volterra} Series},
  journal = {IEEE Transactions on Neural Networks and Learning Systems},
  volume  = {37},
  number  = {5},
  pages   = {2181--2192},
  year    = {2026},
  doi     = {10.1109/TNNLS.2025.3630143}
}

@article{GononOrtega2020,
  author  = {Gonon, Lukas and Ortega, Juan-Pablo},
  title   = {Reservoir Computing Universality with Stochastic Inputs},
  journal = {IEEE Transactions on Neural Networks and Learning Systems},
  volume  = {31},
  number  = {1},
  pages   = {100--112},
  year    = {2020},
  doi     = {10.1109/TNNLS.2019.2899649}
}

@article{GononOrtega2021,
  author  = {Gonon, Lukas and Ortega, Juan-Pablo},
  title   = {Fading Memory Echo State Networks are Universal},
  journal = {Neural Networks},
  volume  = {138},
  pages   = {10--13},
  year    = {2021},
  doi     = {10.1016/j.neunet.2021.01.025}
}

@article{ctesnGSGrigoryevaHartOrtega2021,
  author  = {Grigoryeva, Lyudmila and Hart, Allen and Ortega, Juan-Pablo},
  title   = {Chaos on Compact Manifolds: Differentiable Synchronizations beyond the {Takens} Theorem},
  journal = {Physical Review E},
  volume  = {103},
  number  = {6},
  pages   = {062204},
  year    = {2021},
  doi     = {10.1103/PhysRevE.103.062204}
}

@article{GrigoryevaHartOrtega2023,
  author  = {Grigoryeva, Lyudmila and Hart, Allen and Ortega, Juan-Pablo},
  title   = {Learning Strange Attractors with Reservoir Systems},
  journal = {Nonlinearity},
  volume  = {36},
  number  = {9},
  pages   = {4674--4708},
  year    = {2023},
  doi     = {10.1088/1361-6544/ace492}
}

@article{GrigoryevaLouwOrtega2025,
  author  = {Grigoryeva, Lyudmila and Louw, James and Ortega, Juan-Pablo},
  title   = {Forecasting causal dynamics with universal reservoirs},
  journal = {Nonlinearity},
  volume  = {38},
  number  = {5},
  pages   = {055005},
  year    = {2025},
  doi     = {10.1088/1361-6544/adc6e7}
}

@article{GrigoryevaOrtega2018,
  author  = {Grigoryeva, Lyudmila and Ortega, Juan-Pablo},
  title   = {Echo State Networks are Universal},
  journal = {Neural Networks},
  volume  = {108},
  pages   = {495--508},
  year    = {2018},
  doi     = {10.1016/j.neunet.2018.08.025}
}

@article{GrigoryevaOrtega2018SAS,
  author  = {Grigoryeva, Lyudmila and Ortega, Juan-Pablo},
  title   = {Universal Discrete-Time Reservoir Computers with Stochastic Inputs and Linear Readouts Using Non-Homogeneous State-Affine Systems},
  journal = {Journal of Machine Learning Research},
  volume  = {19},
  number  = {24},
  pages   = {1--40},
  year    = {2018},
OPTurl    = {https://www.jmlr.org/papers/v19/18-020.html}
}

@article{GrigoryevaOrtega2019,
  author  = {Grigoryeva, Lyudmila and Ortega, Juan-Pablo},
  title   = {Differentiable Reservoir Computing},
  journal = {Journal of Machine Learning Research},
  volume  = {20},
  number  = {179},
  pages   = {1--62},
  year    = {2019},
OPTurl    = {https://www.jmlr.org/papers/v20/19-150.html}
}

@inproceedings{GuDao2023Mamba,
  author    = {Gu, Albert and Dao, Tri},
  title     = {{Mamba}: Linear-Time Sequence Modeling with Selective State Spaces},
  booktitle = {The First Conference on Language Modeling},
  year      = {2024},
OPTurl      = {https://proceedings.colm.cc/paper_files/paper/2024/hash/12564fe3900e4e2cefb52d4b4ad40625-Abstract-Conference.html}
}

@inproceedings{GuGoelRe2021S4,
  author    = {Gu, Albert and Goel, Karan and R{\'e}, Christopher},
  title     = {Efficiently Modeling Long Sequences with Structured State Spaces},
  booktitle = {The Tenth International Conference on Learning Representations},
  pages     = {14323--14349},
  year      = {2022},
OPTurl      = {https://openreview.net/forum?id=uYLFoz1vlAC}
}

@inproceedings{HansonRaginsky2020,
  author    = {Hanson, Joshua and Raginsky, Maxim},
  title     = {Universal Simulation of Stable Dynamical Systems by Recurrent Neural Nets},
  booktitle = {Proceedings of the 2nd Conference on Learning for Dynamics and Control},
  series    = {Proceedings of Machine Learning Research},
  volume    = {120},
  pages     = {384--392},
  publisher = {PMLR},
  year      = {2020},
OPTurl      = {https://proceedings.mlr.press/v120/hanson20a.html}
}

@article{HaraKokubu2026,
  author  = {Hara, Masato and Kokubu, Hiroshi},
  title   = {A Mathematical Mechanism of Reservoir Computing for Dynamical Systems},
  journal = {SIAM Journal on Applied Dynamical Systems},
  volume  = {25},
  number  = {3},
  pages   = {1834--1867},
  year    = {2026},
  doi     = {10.1137/24M1714617}
}

@article{Hart2024,
  author  = {Hart, Allen G.},
  title   = {Generalised Synchronisations, Embeddings, and Approximations for Continuous Time Reservoir Computers},
  journal = {Physica D: Nonlinear Phenomena},
  volume  = {458},
  pages   = {133956},
  year    = {2024},
  doi     = {10.1016/j.physd.2023.133956}
}

@article{HartHookDawes2020,
  author  = {Hart, Allen G. and Hook, James L. and Dawes, Jonathan H. P.},
  title   = {Embedding and Approximation Theorems for Echo State Networks},
  journal = {Neural Networks},
  volume  = {128},
  pages   = {234--247},
  year    = {2020},
  doi     = {10.1016/j.neunet.2020.05.013}
}

@article{HasaniEtAl2021,
  author  = {Hasani, Ramin and Lechner, Mathias and Amini, Alexander and Rus, Daniela and Grosu, Radu},
  title   = {Liquid Time-constant Networks},
  journal = {Proceedings of the AAAI Conference on Artificial Intelligence},
  volume  = {35},
  number  = {9},
  pages   = {7657--7666},
  year    = {2021},
  doi     = {10.1609/aaai.v35i9.16936}
}

@techreport{Jaeger2001,
  author      = {Jaeger, Herbert},
  title       = {The ``{Echo State}'' Approach to Analysing and Training Recurrent Neural Networks},
  institution = {German National Research Center for Information Technology (GMD)},
  number      = {148},
  year        = {2001},
  note        = {Corrected version with an erratum, January 26, 2010},
OPTurl        = {https://www.ai.rug.nl/minds/uploads/EchoStatesTechRep.pdf}
}

@article{Jaeger2007,
  author  = {Jaeger, Herbert and Luko{\v{s}}evi{\v{c}}ius, Mantas and Popovici, Dan and Siewert, Udo},
  title   = {Optimization and Applications of Echo State Networks with Leaky-Integrator Neurons},
  journal = {Neural Networks},
  volume  = {20},
  number  = {3},
  pages   = {335--352},
  year    = {2007},
  doi     = {10.1016/j.neunet.2007.04.016}
}

@article{JiangEtAl2023,
  author  = {Jiang, Haotian and Li, Qianxiao and Li, Zhong and Wang, Shida},
  title   = {A Brief Survey on the Approximation Theory for Sequence Modelling},
  journal = {Journal of Machine Learning},
  volume  = {2},
  number  = {1},
  pages   = {1--30},
  year    = {2023},
  doi     = {10.4208/jml.221221}
}

@article{KazantzisKravaris1998,
  author  = {Kazantzis, Nikolaos and Kravaris, Costas},
  title   = {Nonlinear Observer Design Using {Lyapunov}'s Auxiliary Theorem},
  journal = {Systems \& Control Letters},
  volume  = {34},
  number  = {5},
  pages   = {241--247},
  year    = {1998},
  doi     = {10.1016/S0167-6911(98)00017-6}
}

@inproceedings{KidgerEtAl2020,
  author    = {Kidger, Patrick and Morrill, James and Foster, James and Lyons, Terry},
  title     = {Neural Controlled Differential Equations for Irregular Time Series},
  booktitle = {Advances in Neural Information Processing Systems},
  volume    = {33},
  pages     = {6696--6707},
  publisher = {Curran Associates, Inc.},
  year      = {2020},
OPTurl      = {https://proceedings.neurips.cc/paper/2020/hash/4a5876b450b45371f6cfe5047ac8cd45-Abstract.html}
}

@article{KocarevParlitz1996,
  author  = {Kocarev, Ljupco and Parlitz, Ulrich},
  title   = {Generalized Synchronization, Predictability, and Equivalence of Unidirectionally Coupled Dynamical Systems},
  journal = {Physical Review Letters},
  volume  = {76},
  number  = {11},
  pages   = {1816--1819},
  year    = {1996},
  doi     = {10.1103/PhysRevLett.76.1816}
}

@article{KomatsuYaguchiNakajima2021,
  author  = {Komatsu, Mizuka and Yaguchi, Takaharu and Nakajima, Kohei},
  title   = {Algebraic approach towards the exploitation of ``softness'': the input--output equation for morphological computation},
  journal = {The International Journal of Robotics Research},
  volume  = {40},
  number  = {1},
  pages   = {99--118},
  year    = {2021},
  doi     = {10.1177/0278364920912298}
}

@article{KreisselmeierEngel2003,
  author  = {Kreisselmeier, Gerhard and Engel, Robert},
  title   = {Nonlinear Observers for Autonomous {Lipschitz} Continuous Systems},
  journal = {IEEE Transactions on Automatic Control},
  volume  = {48},
  number  = {3},
  pages   = {451--464},
  year    = {2003},
  doi     = {10.1109/TAC.2002.808468}
}

@inproceedings{LanthalerRuschMishra2023,
  author    = {Lanthaler, Samuel and Rusch, T. Konstantin and Mishra, Siddhartha},
  title     = {Neural Oscillators Are Universal},
  booktitle = {Advances in Neural Information Processing Systems},
  volume    = {36},
  pages     = {46786--46806},
  publisher = {Neural Information Processing Systems Foundation, Inc.},
  year      = {2023},
  doi       = {10.52202/075280-2027}
}

@article{LiFongTino2024,
  author  = {Li, Boyu and Fong, Robert Simon and Tino, Peter},
  title   = {Simple Cycle Reservoirs Are Universal},
  journal = {Journal of Machine Learning Research},
  volume  = {25},
  number  = {158},
  pages   = {1--28},
  year    = {2024},
OPTurl    = {https://www.jmlr.org/papers/v25/23-1075.html}
}

@article{LiYang2025,
  author  = {Li, Zhen and Yang, Yunfei},
  title   = {Universality and Approximation Bounds for Echo State Networks with Random Weights},
  journal = {IEEE Transactions on Neural Networks and Learning Systems},
  volume  = {36},
  number  = {2},
  pages   = {2720--2732},
  year    = {2025},
  doi     = {10.1109/TNNLS.2023.3339512}
}

@article{LiHanELi2022,
  author  = {Li, Zhong and Han, Jiequn and E, Weinan and Li, Qianxiao},
  title   = {Approximation and Optimization Theory for Linear Continuous-Time Recurrent Neural Networks},
  journal = {Journal of Machine Learning Research},
  volume  = {23},
  number  = {42},
  pages   = {1--85},
  year    = {2022},
OPTurl    = {https://www.jmlr.org/papers/v23/21-0368.html}
}

@article{LouwOrtega2026,
  author  = {Louw, James and Ortega, Juan-Pablo},
  title   = {Learning the Climate of Dynamical Systems with State-Space Systems},
  journal = {Journal of Nonlinear Science},
  volume  = {36},
  number  = {4},
  pages   = {81},
  year    = {2026},
  doi     = {10.1007/s00332-026-10293-5}
}

@article{Luenberger1964,
  author  = {Luenberger, David G.},
  title   = {Observing the State of a Linear System},
  journal = {IEEE Transactions on Military Electronics},
  volume  = {8},
  number  = {2},
  pages   = {74--80},
  year    = {1964},
  doi     = {10.1109/TME.1964.4323124}
}

@article{Luenberger1966,
  author  = {Luenberger, David G.},
  title   = {Observers for Multivariable Systems},
  journal = {IEEE Transactions on Automatic Control},
  volume  = {11},
  number  = {2},
  pages   = {190--197},
  year    = {1966},
  doi     = {10.1109/TAC.1966.1098323}
}

@incollection{Lukosevicius2012,
  author    = {Luko{\v{s}}evi{\v{c}}ius, Mantas},
  title     = {A Practical Guide to Applying Echo State Networks},
  booktitle = {Neural Networks: Tricks of the Trade},
  editor    = {Montavon, Gr{\'e}goire and Orr, Genevieve B. and M{\"u}ller, Klaus-Robert},
  edition   = {2nd},
  series    = {Lecture Notes in Computer Science},
  volume    = {7700},
  pages     = {659--686},
  publisher = {Springer},
  year      = {2012},
  doi       = {10.1007/978-3-642-35289-8_36}
}

@article{MaassMarkram2004,
  author  = {Maass, Wolfgang and Markram, Henry},
  title   = {On the Computational Power of Circuits of Spiking Neurons},
  journal = {Journal of Computer and System Sciences},
  volume  = {69},
  number  = {4},
  pages   = {593--616},
  year    = {2004},
  doi     = {10.1016/j.jcss.2004.04.001}
}

@article{MaassNatschlaegerMarkram2002,
  author  = {Maass, Wolfgang and Natschl{\"a}ger, Thomas and Markram, Henry},
  title   = {Real-Time Computing without Stable States: A New Framework for Neural Computation Based on Perturbations},
  journal = {Neural Computation},
  volume  = {14},
  number  = {11},
  pages   = {2531--2560},
  year    = {2002},
  doi     = {10.1162/089976602760407955}
}

@article{MaassSontag2000,
  author  = {Maass, Wolfgang and Sontag, Eduardo D.},
  title   = {Neural Systems as Nonlinear Filters},
  journal = {Neural Computation},
  volume  = {12},
  number  = {8},
  pages   = {1743--1772},
  year    = {2000},
  doi     = {10.1162/089976600300015123}
}

@article{manjunath2020,
  author  = {Manjunath, G.},
  title   = {Stability and Memory-Loss Go Hand-in-Hand: Three Results in Dynamics and Computation},
  journal = {Proceedings of the Royal Society A: Mathematical, Physical and Engineering Sciences},
  volume  = {476},
  number  = {2242},
  pages   = {20200563},
  year    = {2020},
  doi     = {10.1098/rspa.2020.0563}
}

@article{ManjunathJaeger2013,
  author  = {Manjunath, G. and Jaeger, Herbert},
  title   = {Echo State Property Linked to an Input: Exploring a Fundamental Characteristic of Recurrent Neural Networks},
  journal = {Neural Computation},
  volume  = {25},
  number  = {3},
  pages   = {671--696},
  year    = {2013},
  doi     = {10.1162/NECO_a_00411}
}

@inproceedings{MartinelliEtAl2023,
  author    = {Martinelli, Daniele and Galimberti, Clara Luc\'ia and Manchester, Ian R. and Furieri, Luca and Ferrari-Trecate, Giancarlo},
  title     = {Unconstrained Parametrization of Dissipative and Contracting Neural Ordinary Differential Equations},
  booktitle = {2023 62nd IEEE Conference on Decision and Control (CDC)},
  pages     = {3043--3048},
  year      = {2023},
  doi       = {10.1109/CDC49753.2023.10383704}
}

@phdthesis{Matthews1992,
  author = {Matthews, Michael B.},
  title  = {On the Uniform Approximation of Nonlinear Discrete-Time Fading-Memory Systems Using Neural Network Models},
  school = {ETH Z{\"u}rich},
  type   = {{Ph.D.} thesis, {ETH} No. 9635},
  year   = {1992}
}

@article{Matthews1993,
  author  = {Matthews, Michael B.},
  title   = {Approximating Nonlinear Fading-Memory Operators Using Neural Network Models},
  journal = {Circuits, Systems, and Signal Processing},
  volume  = {12},
  number  = {2},
  pages   = {279--307},
  year    = {1993},
  doi     = {10.1007/BF01189878}
}

@inproceedings{MillerHardt2019,
  author    = {Miller, John and Hardt, Moritz},
  title     = {Stable Recurrent Models},
  booktitle = {The Seventh International Conference on Learning Representations},
  pages     = {2919--2941},
  year      = {2019},
OPTurl      = {https://openreview.net/forum?id=Hygxb2CqKm}
}

@inproceedings{MucaCironeEtAl2024,
  author    = {Mu{\c{c}}a Cirone, Nicola and Orvieto, Antonio and Walker, Benjamin and Salvi, Cristopher and Lyons, Terry},
  title     = {Theoretical Foundations of Deep Selective State-Space Models},
  booktitle = {Advances in Neural Information Processing Systems},
  volume    = {37},
  pages     = {127226--127272},
  publisher = {Neural Information Processing Systems Foundation, Inc.},
  year      = {2024},
  doi       = {10.52202/079017-4041},
OPTurl      = {https://proceedings.neurips.cc/paper_files/paper/2024/hash/e6231c5f46598cfd09ff1970524e0436-Abstract-Conference.html}
}

@article{OrtegaRossmannek2026Echoes,
  author  = {Ortega, Juan-Pablo and Rossmannek, Florian},
  title   = {Echoes of the Past: A Unified Perspective on Fading Memory and Echo States},
  journal = {Neural Computation},
  volume  = {38},
  number  = {5},
  pages   = {765--782},
  year    = {2026},
  doi     = {10.1162/NECO.a.1510}
}

@article{OrtegaRossmannek2026Stochastic,
  author  = {Ortega, Juan-Pablo and Rossmannek, Florian},
  title   = {Stochastic Dynamics Learning with State-Space Systems},
  journal = {Mathematical Models and Methods in Applied Sciences},
  volume  = {36},
  number  = {8},
  pages   = {1783--1829},
  year    = {2026},
  doi     = {10.1142/S0218202526420066}
}

@inproceedings{OrvietoEtAl2024,
  author    = {Orvieto, Antonio and De, Soham and Gulcehre, Caglar and Pascanu, Razvan and Smith, Samuel L.},
  title     = {Universality of Linear Recurrences Followed by Non-Linear Projections: Finite-Width Guarantees and Benefits of Complex Eigenvalues},
  booktitle = {Proceedings of the 41st International Conference on Machine Learning},
  series    = {Proceedings of Machine Learning Research},
  volume    = {235},
  pages     = {38837--38863},
  publisher = {PMLR},
  year      = {2024},
OPTurl      = {https://proceedings.mlr.press/v235/orvieto24a.html}
}

@article{PachyEtAl2024,
  author  = {Pachy, Victor and Andrieu, Vincent and Bernard, Pauline and Brivadis, Lucas and Praly, Laurent},
  title   = {On the Existence of {KKL} Observers with Nonlinear Contracting Dynamics},
  journal = {IFAC-PapersOnLine},
  volume  = {58},
  number  = {21},
  pages   = {262--267},
  year    = {2024},
  doi     = {10.1016/j.ifacol.2024.10.223}
}

@article{Parlitz2024,
  author  = {Parlitz, Ulrich},
  title   = {Learning from the past: reservoir computing using delayed variables},
  journal = {Frontiers in Applied Mathematics and Statistics},
  volume  = {10},
  pages   = {1221051},
  year    = {2024},
  doi     = {10.3389/fams.2024.1221051}
}

@article{PavlovEtAl2004,
  author  = {Pavlov, A. and Pogromsky, A. and van de Wouw, N. and Nijmeijer, H.},
  title   = {Convergent dynamics, a tribute to {Boris Pavlovich Demidovich}},
  journal = {Systems \& Control Letters},
  volume  = {52},
  number  = {3--4},
  pages   = {257--261},
  year    = {2004},
  doi     = {10.1016/j.sysconle.2004.02.003}
}

@article{PavlovEtAl2007,
  author  = {Pavlov, A. and Pogromsky, A. and van de Wouw, N. and Nijmeijer, H.},
  title   = {On convergence properties of piecewise affine systems},
  journal = {International Journal of Control},
  volume  = {80},
  number  = {8},
  pages   = {1233--1247},
  year    = {2007},
  doi     = {10.1080/00207170701261978}
}

@article{Pinkus1999,
  author  = {Pinkus, Allan},
  title   = {Approximation Theory of the {MLP} Model in Neural Networks},
  journal = {Acta Numerica},
  volume  = {8},
  pages   = {143--195},
  year    = {1999},
  doi     = {10.1017/S0962492900002919}
}

@inproceedings{RevayManchester2020,
  author    = {Revay, Max and Manchester, Ian},
  title     = {Contracting Implicit Recurrent Neural Networks: Stable Models with Improved Trainability},
  booktitle = {Proceedings of the 2nd Conference on Learning for Dynamics and Control},
  series    = {Proceedings of Machine Learning Research},
  volume    = {120},
  pages     = {393--403},
  publisher = {PMLR},
  year      = {2020},
OPTurl      = {https://proceedings.mlr.press/v120/revay20a.html}
}

@article{RevayWangManchester2024,
  author  = {Revay, Max and Wang, Ruigang and Manchester, Ian R.},
  title   = {Recurrent Equilibrium Networks: Flexible Dynamic Models with Guaranteed Stability and Robustness},
  journal = {IEEE Transactions on Automatic Control},
  volume  = {69},
  number  = {5},
  pages   = {2855--2870},
  year    = {2024},
  doi     = {10.1109/TAC.2023.3294101}
}

@article{RohmGauthierFischer2021,
  author  = {R{\"o}hm, Andr{\'e} and Gauthier, Daniel J. and Fischer, Ingo},
  title   = {Model-free inference of unseen attractors: Reconstructing phase space features from a single noisy trajectory using reservoir computing},
  journal = {Chaos},
  volume  = {31},
  number  = {10},
  pages   = {103127},
  year    = {2021},
  doi     = {10.1063/5.0065813}
}

@inproceedings{RubanovaEtAl2019,
  author    = {Rubanova, Yulia and Chen, Ricky T. Q. and Duvenaud, David K.},
  title     = {Latent Ordinary Differential Equations for Irregularly-Sampled Time Series},
  booktitle = {Advances in Neural Information Processing Systems},
  volume    = {32},
  pages     = {5297--5307},
  publisher = {Curran Associates, Inc.},
  year      = {2019},
OPTurl      = {https://proceedings.neurips.cc/paper/2019/hash/42a6845a557bef704ad8ac9cb4461d43-Abstract.html}
}

@article{RulkovEtAl1995,
  author  = {Rulkov, Nikolai F. and Sushchik, Mikhail M. and Tsimring, Lev S. and Abarbanel, Henry D. I.},
  title   = {Generalized Synchronization of Chaos in Directionally Coupled Chaotic Systems},
  journal = {Physical Review E},
  volume  = {51},
  number  = {2},
  pages   = {980--994},
  year    = {1995},
  doi     = {10.1103/PhysRevE.51.980}
}

@inproceedings{RuschRus2025,
  author    = {Rusch, T. Konstantin and Rus, Daniela},
  title     = {Oscillatory State-Space Models},
  booktitle = {The Thirteenth International Conference on Learning Representations},
  pages     = {39901--39920},
  year      = {2025},
OPTurl      = {https://proceedings.iclr.cc/paper_files/paper/2025/hash/3849b5861dcaeaf4758eef0979a98cc6-Abstract-Conference.html}
}

@article{Sandberg2003,
  author  = {Sandberg, Irwin W.},
  title   = {Notes on Fading-Memory Conditions},
  journal = {Circuits, Systems, and Signal Processing},
  volume  = {22},
  number  = {1},
  pages   = {43--55},
  year    = {2003},
  doi     = {10.1007/s00034-004-7012-6}
}

@misc{SaqibPadoan2026,
  author        = {Saqib, Danyal and Padoan, Alberto},
  title         = {The internal model principle in reservoir computing},
  year          = {2026},
  howpublished  = {{arXiv}:2610.08987v1},
  eprint        = {2610.08987},
  archivePrefix = {arXiv},
  primaryClass  = {eess.SY},
OPTurl          = {https://arxiv.org/abs/2610.08987}
}

@article{SongYangWang2016,
  author  = {Song, H. Francis and Yang, Guangyu R. and Wang, Xiao-Jing},
  title   = {Training Excitatory-Inhibitory Recurrent Neural Networks for Cognitive Tasks: A Simple and Flexible Framework},
  journal = {PLoS Computational Biology},
  volume  = {12},
  number  = {2},
  pages   = {e1004792},
  year    = {2016},
  doi     = {10.1371/journal.pcbi.1004792}
}

@article{Stark1997,
  author  = {Stark, Jaroslav},
  title   = {Invariant Graphs for Forced Systems},
  journal = {Physica D: Nonlinear Phenomena},
  volume  = {109},
  number  = {1--2},
  pages   = {163--179},
  year    = {1997},
  doi     = {10.1016/S0167-2789(97)00167-X}
}

@article{Stark1999,
  author  = {Stark, Jaroslav},
  title   = {Regularity of Invariant Graphs for Forced Systems},
  journal = {Ergodic Theory and Dynamical Systems},
  volume  = {19},
  number  = {1},
  pages   = {155--199},
  year    = {1999},
  doi     = {10.1017/S0143385799126555}
}

@article{SugiuraEtAl2024,
  author  = {Sugiura, Shuhei and Ariizumi, Ryo and Asai, Toru and Azuma, Shun-Ichi},
  title   = {Existence of Reservoir with Finite-Dimensional Output for Universal Reservoir Computing},
  journal = {Scientific Reports},
  volume  = {14},
  number  = {1},
  pages   = {8448},
  year    = {2024},
  doi     = {10.1038/s41598-024-56742-7}
}

@article{SugiuraEtAl2024NSP,
  author  = {Sugiura, Shuhei and Ariizumi, Ryo and Asai, Toru and Azuma, Shun-Ichi},
  title   = {Nonessentiality of Reservoir's Fading Memory for Universality of Reservoir Computing},
  journal = {IEEE Transactions on Neural Networks and Learning Systems},
  volume  = {35},
  number  = {11},
  pages   = {16801--16815},
  year    = {2024},
  doi     = {10.1109/TNNLS.2023.3298013}
}

@article{SugiuraEtAl2025,
  author  = {Sugiura, Shuhei and Ariizumi, Ryo and Asai, Toru and Azuma, Shun-Ichi},
  title   = {Necessary and Sufficient Reservoir Condition for Universal Reservoir Computing},
  journal = {Mathematics},
  volume  = {13},
  number  = {21},
  pages   = {3440},
  year    = {2025},
  doi     = {10.3390/math13213440}
}

@incollection{Takens1981,
  author    = {Takens, Floris},
  title     = {Detecting Strange Attractors in Turbulence},
  booktitle = {Dynamical Systems and Turbulence, Warwick 1980},
  editor    = {Rand, David and Young, Lai-Sang},
  series    = {Lecture Notes in Mathematics},
  volume    = {898},
  pages     = {366--381},
  publisher = {Springer},
  year      = {1981},
  doi       = {10.1007/BFb0091924}
}

@inproceedings{WangXue2023,
  author    = {Wang, Shida and Xue, Beichen},
  title     = {State-Space Models with Layer-Wise Nonlinearity Are Universal Approximators with Exponential Decaying Memory},
  booktitle = {Advances in Neural Information Processing Systems},
  volume    = {36},
  pages     = {74021--74038},
  publisher = {Neural Information Processing Systems Foundation, Inc.},
  year      = {2023},
  doi       = {10.52202/075280-3239}
}

@article{WongMartinEckhardt2024,
  author  = {Wong, Adrian S. and Martin, Robert S. and Eckhardt, Daniel Q.},
  title   = {Contraction and Synchronization in Reservoir Systems},
  journal = {Physical Review E},
  volume  = {110},
  number  = {6},
  pages   = {064219},
  year    = {2024},
  doi     = {10.1103/PhysRevE.110.064219}
}

@inproceedings{YangEtAl2022,
  author    = {Yang, Alan and Xiong, Jie and Raginsky, Maxim and Rosenbaum, Elyse},
  title     = {Input-to-State Stable Neural Ordinary Differential Equations with Applications to Transient Modeling of Circuits},
  booktitle = {Proceedings of the 4th Annual Learning for Dynamics and Control Conference},
  series    = {Proceedings of Machine Learning Research},
  volume    = {168},
  pages     = {663--675},
  publisher = {PMLR},
  year      = {2022},
OPTurl      = {https://proceedings.mlr.press/v168/yang22b.html}
}

@article{YasumotoTanaka2025,
  author  = {Yasumoto, Hiroki and Tanaka, Toshiyuki},
  title   = {Universality of Reservoir Systems with Recurrent Neural Networks},
  journal = {Neural Networks},
  volume  = {188},
  pages   = {107413},
  year    = {2025},
  doi     = {10.1016/j.neunet.2025.107413}
}

@article{YildizJaegerKiebel2012,
  author  = {Yildiz, Izzet B. and Jaeger, Herbert and Kiebel, Stefan J.},
  title   = {Re-visiting the Echo State Property},
  journal = {Neural Networks},
  volume  = {35},
  pages   = {1--9},
  year    = {2012},
  doi     = {10.1016/j.neunet.2012.07.005}
}

@unpublished{GrigoryevaLimOrtegaRKHS,
  author = {Grigoryeva, Lyudmila and Lim, Hannah and Ortega, Juan-Pablo},
  title  = {A Unified Kernel Framework for Structure-Preserving Learning with {Volterra} Series and Signatures},
  year   = {2026},
  note   = {In preparation}
}
\end{document}